\documentclass[a4paper,reqno]{amsart}

\usepackage[utf8]{inputenc}
\usepackage{amssymb}
\usepackage{mathrsfs}
\usepackage{mathtools}
\usepackage{enumerate}
\usepackage{amsmath}
\usepackage{comment}
\usepackage{xcolor}
\usepackage{hyperref}
\usepackage{enumitem}
\usepackage{graphicx}
\usepackage{enumitem}

\newtheorem{theorem}{Theorem}[section]
\newtheorem{corollary}[theorem]{Corollary}
\newtheorem{lemma}[theorem]{Lemma}
\newtheorem{proposition}[theorem]{Proposition}

\theoremstyle{definition}
\newtheorem{definition}[theorem]{Definition}
\newtheorem{remark}[theorem]{Remark}

\numberwithin{equation}{section}
\makeatletter
\renewcommand{\subsection}{\@startsection{subsection}{2}%
  {\z@}{.5\linespacing\@plus.7\linespacing}%
  {.5\linespacing}{\normalfont\bfseries}}
\makeatother
\newcommand\RR{\mathbb{R}}
\newcommand\NN{\mathbb{N}}

\newcommand\ud{\, \mathrm{d}}

\newcommand\EE{\mathcal E}
\newcommand\YY{\mathcal Y}

\allowdisplaybreaks[4]

\begin{document}
	\parindent=0pt
	\title[Classification of  pure multi-bubble solutions]{Classification of  pure multi-bubble solutions for the radial energy critical wave equation in dimensions four and five}
\author[C.Zhang]{Chencheng Zhang}
\address{School of Mathematical Sciences, Fudan University, Shanghai  200433, China.}
\email{zhangcc@fudan.edu.cn}

\begin{abstract}
 We consider the focusing energy critical wave equation in dimensions $N=4,5$ for radial initial data.  We prove the nonexistence of  pure $K$-bubble solutions for any  $K\geq 2$ and any choice of  signs. 
 Combined with the classification of pure one-bubble solutions \cite{DM,J2018}, this implies that, up to scaling, time translation and change of sign, the only nonzero radial pure multi-bubble solutions in the forward time direction are $\vec W$ and the two special solutions $\vec W^\pm$. 
 In view of the known results in dimension three and dimension six, this identifies $N=6$ as the critical dimension for the existence of radial pure multi-bubble solutions with at least two bubbles. 

Our proof relies on the modulation analysis developed by Jendrej and Lawrie \cite{JL2023a}. One of the key new ingredient of our proof is the introduction of an additional modulation parameter to control the stable component  for the $K$th bubble, using the stable manifold constructed in \cite{J2018}. In dimension four, we bound the total length of successive time intervals by an induction argument involving weighted interaction and spectral terms. In dimension five, we use a weighted sum of modulation parameters and refined estimate for the unstable component of the $K$th bubble to improve the time integral estimates.

\end{abstract}
\maketitle

    \section{Introduction}
    We consider the energy critical  focusing wave equation:
    \begin{equation}\label{NLW}
        \partial^{2}_{t}u(t,x)=\Delta u(t,x)+f(u(t,x)),\quad t\in\RR,\ x\in\RR^{N},
    \end{equation}
    where $f(u):=|u|^{\frac{4}{N-2}}u$, $N\in\{4,5\}$. Let $F(u):=\frac{N-2}{2N}|u|^{\frac{2N}{N-2}}.$ The energy functional related to this equation 
    \[
    E(\vec{u}(t)):=\int\limits_{\RR^{N}}\left(\frac{1}{2}|\partial_{t}u|^{2}+\frac{1}{2}|\nabla u|^{2}-F(u)\right){\rm{d}}x\]
    is well-defined for $\vec{u}(t):=(u(t),\partial_{t}u(t))\in\EE:=\dot{H}^{1}(\RR^{N})\times L^{2}(\RR^{N})$ by the Sobolev inequality 
    \begin{equation}\label{sobolev}
    \lVert u\rVert_{L^{\frac{2N}{N-2}}}\leq C \lVert\nabla u\rVert_{L^{2}}.
    \end{equation}
    We will write vectors with two components as $\vec{v}=(v,\dot{v})$, noting that the notation $\dot{v}$ will not, in general, refer to a time derivative of $v$ but rather just to  the second component of $\vec{v}$. With this notation (\ref{NLW}) can be rephrased as a Hamiltonian system
    \begin{equation}\label{NLW1}
		\left\{\begin{aligned}
      & \frac{d}{dt}\vec{u}(t)=J\circ {\rm{D}}E(\vec{u}(t)),\\
      & \vec{u}(t_0)=\vec{u}_{0}\in\EE.
		\end{aligned}\right.
	\end{equation}
    where
    \begin{equation*}
        J=\begin{pmatrix}
            0 &1\\
            -1 &0
        \end{pmatrix}, \quad {\rm{D}}E(\vec{u}(t))=\begin{pmatrix}
            -\Delta u(t)-f(u(t))\\
            \partial_{t}u(t)
        \end{pmatrix}.
    \end{equation*}
    We recall that this equation is locally well-posedness in the energy space $\EE$ (see for example \cite{GSV,SS,SS1} and references therein). In particular, for any initial data $\vec u_0\in\EE$, there exists a maximal interval of existence $(T_-,T_+)$, with $-\infty\leq T_{-}<t_0<T_{+}\leq +\infty$, and a unique solution $\vec u(t)$ in some linear subspace of $C((T_-,T_+);\EE)$. For such solutions, the energy $E(\vec u(t))$ is constant in time. 

    For functions $v\in\dot H^1$, $\dot{v}\in L^2$, $\vec v=(v,\dot{v})\in\EE$ and $\lambda>0$, we set
    \begin{equation*}
        v_\lambda(x):=\frac{1}{\lambda^{(N-2)/2}}v\left(\frac{x}{\lambda}\right),\quad \dot{v}_{\underline{\lambda}}(x):=\frac{1}{\lambda^{N/2}}\dot{v}\left(\frac{x}{\lambda}\right),\quad \vec v_\lambda(x):=\left( v_\lambda,\dot{v}_{\underline{\lambda}}\right).
    \end{equation*}
    A change of variables shows that $E((\vec u_0)_\lambda)=E(\vec u_0)$. Equation \eqref{NLW1} is invariant under the scaling: if $\vec u(t)=(u(t),\dot{u}(t))$ is a solution of \eqref{NLW1} and $\lambda>0$, then $t\mapsto\vec u(t/\lambda+t_0)_\lambda$ is also a solution with initial data $(\vec{u}_0)_\lambda$ at time $t=0$. This is why equation \eqref{NLW1} is called energy critical. The equation is also invariant under space and time translations, time reversal and change of sign.

    A fundamental object in the study of \eqref{NLW1} is the family of stationary solutions $\vec u(t)=\pm\vec W_\lambda=(\pm W_\lambda,0)$, where
    \begin{equation*}
        W(x)=\left(1+\frac{|x|^2}{N(N-2)}\right)^{-(N-2)/2}.
    \end{equation*}
    The function $W$ is called ground state. They are the only radially symmetric nonzero solutions and, up to translation and scaling, the only positive solutions of the critical elliptic problem
    \begin{equation*}
        -\Delta u-f(u)=0.
    \end{equation*}
    It is well-known that the ground state $W$ attains the optimal constant in the Sobolev inequality \eqref{sobolev}, see \cite{Aub1976,Tal1976}. Moreover, $W$ is characterized as the threshold element for the global existence and scattering of solutions to \eqref{NLW1}. More precisely, Kenig and Merle \cite{KenMer2008} proved that if $E(\vec u_0)<E(\vec W)$ and $\lVert\nabla u_0\rVert_{L^2}<\lVert\nabla W\rVert_{L^2}$, then the corresponding solution is global and scatters in both time directions. Beyond this critical threshold, non-scattering solutions may exhibit the concentration of one or several copies of $W$.

    The soliton resolution conjecture gives a general description of such dynamics. It predicts that, as time approaches the endpoint of the lifespan (which may be finite or infinite), a solution bounded in the energy space should decompose into a finite sum of decoupled solitons and a dispersive radiation term. For the radial energy critical wave equation, we refer to \cite{DKM2012,CKLS2018,JK,Rod2016} for soliton resolution along a sequence of times. The full soliton resolution conjecture in the radial case has been settled in a series of works \cite{DKM2013,DKM2023,DKMM2022,CDKM2024,JL2023a}. In the non-radial setting, soliton resolution along a sequence of times was established  in \cite{DJKM2017}, while the full continuous in time resolution  remains open. We recall the following soliton resolution theorem of Jendrej and Lawrie in the radial case.

    \begin{theorem}[{\cite[Theorem 1]{JL2023a}}]\label{soliton-resolution}
    Let $N\geq 4$ and let $\vec{u}(t)$ be a radial finite energy solution to \ref{NLW1} with initial data $\vec{u}(0)=\vec{u}_0\in\EE$, defined on its maximal forward interval of existence $[0,T_+)$. Suppose that,
    \[
    \limsup_{t\rightarrow T_+}\left\lVert\vec{u}(t)\right\rVert_\EE<+\infty.
    \]
    Then,
    
     \emph{({Global solution})} if $T_+=\infty$, there exist a time $T_{0}>0$, a solution $\vec{u}^*_L\in C(\RR;\EE)$ to the linear wave equation, an integer $K\geq 0$, a continuous functions $\widehat\lambda_1(t),\dots,\widehat\lambda_K(t)\in C^0([T_0,+\infty)$, signs $\iota_1,\dots,\iota_K\in\{-1,1\}$, and $\vec{g}(t)\in\EE$ defined by
     \[
     \vec u(t)=\sum_{j=1}^K\iota_{j}\vec{W}_{\widehat\lambda_{j}(t)}+\vec{u}^*_L(t)+\vec g(t),
     \]
     such that
    \begin{equation*}
        \left\rVert\vec g(t)\right\rVert_\EE+\sum_{j=1}^K\frac{\widehat\lambda_{j}(t)}{\widehat\lambda_{j+1}(t)}\rightarrow 0\ \text{as}\ t\rightarrow\infty,
    \end{equation*}
    where above we use the convention that $\widehat\lambda_{K+1}(t)=t$;

    \emph{({Blow-up solution})} if $T_+<\infty$, there exists a time $T_{0}<T_+$, a function $\vec u_0^*\in\EE$, an integer $K\geq 1$, continuous functions $\widehat\lambda_1(t),\dots, \widehat\lambda_K(t)\in C^0([T_0,T_+))$, signs $\iota_1,\dots,\iota_K\in\{-1,+1\}$, and $\vec g(t)\in\EE$ defined by
    \[
    \vec u(t)=\sum_{j=1}^K\iota_j\vec W_{\widehat\lambda_{j}(t)}+\vec u_{0}^*+\vec g(t),
    \]
    such that
    \[
    \left\lVert\vec{g}(t)\right\rVert_{\EE}+\sum_{j=1}^{K}\frac{\widehat\lambda_{j}(t)}{\widehat\lambda_{j+1}(t)}\rightarrow 0\ \text{as}\ t\rightarrow T_+,
    \]
    where we use the convention that $\widehat\lambda_{K+1}(t)=T_+-t$.

    Analogous statements hold for the backwards-in-time evolution.

\end{theorem}
Although soliton resolution gives the expected asymptotic form of a general bound solution, it usually does not determine the number of bubbles nor the precise asymptotic behavior of their geometric parameters, apart from the decoupling between the bubbles and the radiation. This leaves open a more quantitative problem: \emph{Which configurations of bubbles can be realized by solutions, and how do the corresponding parameters evolve?}

In the case of a single bubble, radial type II blow-up solutions of \eqref{NLW1} with various concentration rates have been constructed in dimensions $N=3,4,5$, see for instance \cite{DHKS2014,HR2012,Jen2017a,KS2014,KST2009,Sam2026}. In dimension three, solutions blowing up in infinite time with one bubble have also been constructed in \cite{DK2013}. These examples have a nonzero regular part or radiation term.

On the other hand, very few results of radial solutions with more than one bubble are known. In dimension six, Jendrej \cite{Jen2019} constructed a two-bubble solution with bubbles of the same signs and vanishing radiation as $t\rightarrow-\infty$. The smaller scale is of order $e^{-\sqrt{\frac{5}{4}}|t|}$. As pointed out in \cite[Remark 1.4]{Jen2019}, a similar construction is expected in dimensions $N\geq 7$, with the smaller scale of order $|t|^{-\frac{4}{N-6}}$. As for the two-bubbles with opposite signs, Jendrej \cite{J2018} proved that such a configuration cannot occur in the absence of radiation in any dimension $N\geq 3$, either in finite or in infinite time.
In dimension three, Shen \cite{Shen2026b} proved that the soliton resolution of any radial global solution or type II blowup solution contains at most one bubble, even in the presence of radiation. See also \cite{Shen2026a} for the nonexistence of radial type II blow-up solutions with vanishing regular part. However, the existence or nonexistence of radial solutions with two or more bubbles at infinite time or finite time for dimensions four and five remains open.

\subsection{Main result.}

In this paper, we settle this problem in the absence of radiation. It is known that the only radial solutions of \eqref{NLW1} with no radiation in both time directions are the stationary solutions, see \cite{CDKM2024,DKMM2022,DKM2023,JL2023a}. We are interested here in solutions with no radiation in one time direction. Before stating the result, we define pure multi-bubble in forward or backward time as in \cite{JL2023a}.
\begin{definition}[\cite{JL2023a}]
    With the notations from the statement of Theorem \ref{soliton-resolution}, we say that $\vec u$ is a \emph{pure multi-bubble} in the forward time direction if $\vec u^*_L=0$ in the case $T_+=+\infty$, and $\vec u^*_0=0$ in the case $T_+<+\infty$.

    We say that $\vec u$ is a pure multi-bubble in the backward time direction if $t\mapsto(u(-t),-\dot{u}(-t))$ is a pure multi-bubble in the forward time direction.
\end{definition}

Our first result is the following.
\begin{theorem}\label{Main theorem}
    Let $N\in\{4,5\}$ and $K\geq 2$. There exists no radial solution of \eqref{NLW1} which is a pure $K$-bubble in one time direction.
\end{theorem}
\begin{remark}
     By the time reversal symmetry of \eqref{NLW1}, it suffices to prove Theorem \ref{Main theorem} in the forward time direction.
\end{remark}
\begin{remark}
    It follows from Theorem \ref{Main theorem} and \cite{Shen2026b,Jen2019} that $N=6$ is the smallest dimension in which there exists a radial pure $K$-bubble solution for some $K\geq 2$.
\end{remark}
\begin{remark}[Finite time case]\label{finite time case}
    The pure multi-bubble solutions  at finite time case are already ruled out by the arguments in \cite[Section 6.4]{JL2023a}. Indeed, arguing as in the proof of \cite[Proposition 1.7]{JL2023a}, using Lemma B.3 for $N=4$ and Lemma A.2 for $N=5$ in place of Lemma 6.5 in the previous article, we obtain
    \begin{equation*}
        \lim_{t\rightarrow T_+}\lambda_K(t)=\lambda_\infty\in(0,+\infty).
    \end{equation*}
    where $\lambda_{K}(t)$ denotes the scale of the largest bubble. This contradicts the fact that $\lambda_{K}(t)=o(T_+-t)$ as $t\rightarrow T_+$. Moreover, using this fact, we obtain every radial type II blow-up solution has a nonzero regular part.
\end{remark}
\begin{remark}
Our approach is based on the modulation analysis developed by Jendrej and Lawrie \cite{JL2023a}, which differs from that of Shen \cite{Shen2026b} in dimension three. Indeed, a key ingredient in Shen's proof is a radiation concentration estimate obtained by analyzing the interaction of the smallest two bubbles, see \cite[Proposition 6.1]{Shen2026b}. 
\end{remark}
\begin{remark}[Method and novelties]\label{method and novelties}
Our proof is based on the modulation analysis developed in \cite{JL2023a}. One of the main difficulties in applying these estimates to the present problems comes from the stable component of the $K$th bubble. For instance, in dimension five, the bound (A.15) in \cite{JL2023a} involves the terms $\frac{\lambda_j(t)}{\lambda_{K}(t)}\tilde{a}^-_j(t)^2$. For $j<K$, we can use the smallness of $\frac{\lambda_{j}(t)}{\lambda_{K}(t)}$, but this is no longer possible for $j=K$. To overcome this difficulty, we introduce an additional modulation parameter $a$ for the $K$th bubble using the stable manifold constructed in \cite{J2018}. Using this decomposition, the corresponding coercivity energy estimate no longer involves $\tilde{a}^-_{K}(t)^2$ (see \eqref{refined estimate for d}), and the spectral component associated with the $K$th bubble can be controlled by integrating the equation for the modified unstable component $b(t)$.

In dimension five, following \cite[Lemma A.2]{JL2023a}, we construct an auxiliary function function by taking a weighed sum of the modulation parameters (see \eqref{definition of phi}). The new decomposition improves the bound on this function, but introduces an additional term in the lower bound for its derivative. The key point is to use the estimates for the refined unstable component of the $K$th bubble to absorb the spectral terms in both bounds after integrating in time. This yields a sharper bound for the time integral of $\mathbf d(t)^2$.

The analysis in dimension four is more complicated, due to the fact that some of the refined modulation inequalities are only valid on intervals where the corresponding interaction has a suitable lower bound (see Proposition \ref{refined modulation N=4}). Thus, the weighted sum trick used in dimension five does not seem to apply. In this case, we first bound the spectral components of the $K$th bubble by a function $\zeta(t)$. We then assign suitable weights to this function, the interaction terms and the spectral components of the first $K-1$ bubbles, and denote by $\mathcal U$ the maximum of these quantities. The main point is to obtain estimates on intervals where one of these quantities is comparable to $\mathcal U$ and show that the argument can be continued with a smaller index. By induction, we obtain a bound on the total length of the intervals of backward integration in terms of the $K$th scale $\lambda_K$.
\end{remark}
\begin{remark}[Radial assumption]
    Theorem \ref{Main theorem} fails without radial symmetry. In dimension five, Jendrej and Martel \cite{JM} constructed pure $K$-bubble solutions concentrating at any prescribed $K\geq 2$ distinct points, with $\lambda_j(t)\simeq t^{-2}$ as $t\rightarrow+\infty$. Jendrej, Zhang and Zhao \cite{JZZ} then proved that each scale is of order $t^{-2}$ for bubbles of the same sign with comparable sacles and distinct centers. In dimension four, Gu, Jendrej and Zhao \cite{GJZ} constructed pure multi-bubble solutions when the concentration points form one orbit under a finite group of orthogonal symmetries. For pure multi-solitons with distinct velocities, see \cite{MM2016,MM2018,MM2025,MM2026,Yuan} in dimension five and \cite{Kad2024} in dimension three.
\end{remark}
\begin{remark}[Multi-bubble solutions for other equations]
    Solutions with at least two bubbles have also been constructed for a number of other energy critical equations. For the equivariant wave maps, multi-bubble solutions have been constructed both in finite time \cite{JenKri2025,KP} and in infinite time \cite{Jen2019,HK2026}. We also refer to \cite{Jen2019} for the radial Yang-Mills equation,  \cite{Yin} for equivariant Schr\"odinger maps, and  \cite{Jen2017,JLX} for the energy critical Schr\"odinger equation. In the parabolic setting, infinite time bubble towers have been constructed for the radial energy critical heat equation \cite{DMW,JK2026}.
\end{remark}
We now return to the classification of radial pure multi-bubble solutions for \eqref{NLW1} in dimensions four and five. By Theorem \ref{Main theorem}, every nonzero radial pure multi-bubble solutions in these dimensions is a pure one-bubble.

Let $\vec u(t)$ be a radial pure one-bubble solution in the forward time direction. By Remark \ref{finite time case}, $T_+=+\infty$ and the scale of the bubble converges to some $\lambda_\infty\in(0,+\infty)$. Thus, for some $\iota\in\{-1,1\}$,
\begin{equation}\label{one bubble}
    \lim_{t\rightarrow+\infty}\left\lVert\vec u(t)-\iota\vec W_{\lambda_\infty}\right\rVert_\EE=0.
\end{equation}
In particular, by the conservation of enrergy,
\begin{equation*}
    E(\vec u(t))=E(\vec W).
\end{equation*}
Duyckaerts and Merle \cite{DM} studied the dynamics of solutions of \eqref{NLW1} at this threshold energy in dimensions $N\in\{3,4,5\}$. They constructed two radial  solutions $\vec W^-(t)$ and $\vec W^+(t)$ which converge exponentially to $\vec W$ as  $t\rightarrow+\infty$. In the nagative time direction,  $\vec W^-(t)$ scatters, whereas $\vec W^+(t)$ blows up in finite time.

Furthermore, they \cite{DM} obtained a classification result of solutions with threshold energy. In particular, any such radial solution which is global in the forward time direction and does not scatter in this direction coincides, up to scaling, time translation and change of sign, with one of the three solutions $\vec W$, $\vec W^-(t)$ and $\vec W^+(t)$. In the case $\left\lVert\nabla u_0\right\rVert_{L^2}>\left\lVert\nabla W\right\rVert_{L^2}$, their result requires the additional assumption $u_0\in L^2$.

In our case, however, this assumption is not needed. Indeed, it follows from Proposition 2.10 and the proof of Corollary 2.16 in \cite{J2018} that, up to scaling, time translation and change of sign, the only radial solutions  satisfying \eqref{one bubble} are $\vec W$ and $\vec W^\pm(t)$.

Combining this classification result of pure one-bubble solutions with Theorem \ref{Main theorem}, we obtain our second result.
\begin{theorem}\label{clssification of pure multi-bubbles}
    Let $N\in\{4,5\}$ and $\vec u(t):[0,T_+)\rightarrow\EE$ be a nonzero radial solution of \eqref{NLW1} on its maximal forward interval of existence. Assume that $\vec u(t)$ is a pure multi-bubble solution in the forward time direction. Then $T_+=+\infty$ and up to scaling, time translation and change of sign, $\vec u(t)$ is one of the three solutions
    \begin{equation*}
        \vec W,\qquad \vec W^+(t),\qquad \vec W^-(t).
    \end{equation*}
\end{theorem}
\begin{remark}
    By time reversal, the analogous statement holds in the backward time direction. In particular, stationary solutions are the only radial solutions which are pure multi-bubble in both time directions, see also \cite{CDKM2024,DKMM2022,DKM2023,JL2023a}.
\end{remark}
\begin{remark}[Related results]
    Related problems have also been studied in other critical models. For equivariant wave maps into $\mathbb S^2$, the nonexistence of pure $K$-bubble solutions with $K\geq 2$ in one time direction was proved in the 1-equivariant case in \cite{JL2025}. We also refer to \cite{JL2018,Rod2021} for the dynamics of the threshold solutions,  \cite{JL2023b} for the uniqueness of two-bubble solutions in high equivariant classes, and  \cite{JLR2022,JYZ} for the role of radiation in finite time blow-up dynamics. For scalar field models in dimension 1+1, strongly interacting kink-antikink pairs and more general kink clusters were studied in \cite{JKL2022,JL2024}. For the generalized KdV equations, see \cite{Combet2011,M} for the classification of multi-solitons with distinct speeds and \cite{Jen2025} for the dynamics of strongly interacting two-solitons. For the mass critical Schr\"odinger equation, uniqueness results for multi-bubble blow-up solutions and multi-solitons were proved in \cite{CSZ2023}.

    We also mention some recent results for parabolic equations. For the energy critical heat equation and the equivariant harmonic map heat flow, we refer to \cite{K2026} for the nonexistence of bubble trees in low dimensions and low equivariant classes, and \cite{KM2025,KM2026,JK2026} for classification and rigidity results for multi-bubble dynamics.
\end{remark}
\subsection{Strategy of the proof.}
In view of the preceding discussion, it suffices to prove Theorem \ref{Main theorem}.
We argue by contradiction. Suppose that $\vec{u}$ is a pure $K$-bubble solution at one endpoint of its lifespan for some $K\geq 2$. By remark \ref{finite time case} this endpoint is infinite, and by time reversal we may take it to be $+\infty$. Theorem \ref{soliton-resolution} then gives some fixed signs $\iota_{1},\dots,\iota_{K}\in\{-1,1\}$, and continuous functions $\widehat\lambda_{1}(t),\dots,\widehat\lambda_{K}(t):[T_{0},\infty)\rightarrow(0,+\infty)$ such that
\begin{equation*}
    \left\lVert\vec u(t)-\sum_{j=1}^{K}\iota_{j}\vec W_{\widehat\lambda_{j}(t)}\right\rVert_\EE+\sum_{j=1}^{K}\frac{\widehat\lambda_{j}(t)}{\widehat\lambda_{j+1}(t)}\rightarrow0\quad \text{as}\quad t\rightarrow\infty,
\end{equation*}
where $\widehat\lambda_{K+1}(t)=t$. Replacing $u$ by $-u$ if necessary, we may assume $\iota_{K}=1$. For simplicity, set
\begin{equation}\label{distance of initial data}
   \mathbf d_{0}(t)^2:=  \left\lVert\vec u(t)-\sum_{j=1}^{K}\iota_{j}\vec W_{\widehat\lambda_{j}(t)}\right\rVert_\EE^2+\sum_{j=1}^{K}\left(\frac{\widehat\lambda_{j}(t)}{\widehat\lambda_{j+1}(t)}\right)^{\frac{N-2}{2}}.
\end{equation}
Then we have
\begin{equation}\label{vanish of initial distance}
  \mathbf  d_{0}(t)\rightarrow 0\quad \text{as}\quad t\rightarrow\infty.
\end{equation}
\textbf{1. Refined modulation of the $K$th bubble.} As discussed in Remark \ref{method and novelties}, we need a more precise description of dynamics along the stable direction of the $K$th bubble. The idea is to include this part into the multi-bubble profile rather than in the remainder. We thus introduce an additional modulation parameter $a$ for the $K$th bubble, using the stable manifold $\vec U^a$ constructed in \cite[Proposition 2.10]{J2018}, and write
\begin{equation}
\begin{aligned}
    \vec u(t)=&\sum_{j<K}\iota_j\vec W_{\lambda_j(t)}+\vec U^{a(t)}_{\mu(t)}+\vec g(t),\qquad \lambda_K(t):=\mu(t),\\
    &\mathbf d(t)^2:=\left\lVert\vec g(t)\right\rVert_\EE^2+\sum_{j<K}\left(\frac{\lambda_j(t)}{\lambda_{j+1}(t)}\right)^\frac{N-2}{2}.
    \end{aligned}
\end{equation}
Under the orthogonality conditions  (see \eqref{orthg}), the  modulation parameters are locally unique and of class $C^1$. Moreover,
\begin{equation*}
    \mathbf d(t)+\left|a(t)\right|\lesssim\mathbf d_0(t)\rightarrow 0,\qquad \mu(t)=o(t),\quad \text{as}\ t\rightarrow+\infty.
\end{equation*}
We next expand the energy using the above decomposition. In view of the identity $E\left(\vec U_\mu^a\right)=E\left(\vec W\right)$ and the separation of scales, the leading order interaction terms are the same as in the usual decomposition. The main difference comes from the first order term in the energy expansion, which is now given by $-2ab+o(\mathbf d^2)$, where $b$ denotes the modified unstable component with respect to the $K$th bubble. Using the energy conservation and coercivity, we obtain
\begin{equation}\label{energy expand intro}
      \mathbf d^2\lesssim\sum_{j\in\mathcal S}\left(\frac{\lambda_{j}}{\lambda_{j+1}}\right)^{\frac{N-2}{2}}+\sum_{j<K}\left((\tilde{a}_{j}^-)^2+(\tilde{a}_{j}^+)^2\right)+b^2+|ab|.
\end{equation}
where $\mathcal S:=\{1\leq j<K:\iota_j=\iota_{j+1}\}$ and $\tilde{a}^\pm_j$ are the modified unstable and stable components related to the first $K-1$ bubbles. Note that, in contrast to the usual coercivity estimate, the right side of \eqref{energy expand intro} does not involve the square of the stable parameters associated with the $K$th bubble. To control the last two terms in \eqref{energy expand intro}, we study the evolution of $b$ and prove that
\begin{equation}\label{equation for b intro}
     \left|\frac{\ud }{\ud t}b(t)-\frac{\nu}{\mu(t)}b(t)\right|\lesssim\frac{\mathbf d(t)^2}{\mu(t)}.
\end{equation}
where $-\nu^2\ (\nu>0)$ is the negative eigenvalue of the operator $\mathcal L:=-\Delta-f'(W)$. Since $|b(t)|\lesssim\mathbf d(t)\rightarrow 0$ as $t\rightarrow+\infty$, integrating \eqref{equation for b intro} backwards from $+\infty$ yields
\begin{equation}\label{estimate for b intro}
     \left|b(t)\right|\lesssim\int_t^\infty e^{-\nu\int^s_t\frac{1}{\mu(\tau)}\ud \tau}\frac{\mathbf d(s)^2}{\mu(s)}\ud s.
\end{equation}
We will use this estimate in different ways in dimension four and dimension five.\\

\textbf{2. The case $N=5$.} Let $C_1>0$ be a large constant and consider the following modification of the auxiliary function used in the proof of \cite[Lemma A.2]{JL2023a}:
 \begin{align*}
      \phi(t):=\sum_{j\in\mathcal S}2^{-j}\xi_j(t)\beta_j(t)-C_1\sum_{j<K}\lambda_j(t)\left(\tilde{a}_j^-(t)\right)^2\\
      +C_1\sum_{j<K}\lambda_j(t)\left(\tilde{a}^+_{j}(t)\right)^2+C_1 \mu(t)b(t)^2
  \end{align*}
  where $\xi_j(t)$ and $\beta_j(t)$ are the refined modulation parameters. The two terms corresponding to the stable and unstable components of the $K$th bubble in the original auxiliary function are replaced by $C_1\mu b^2$. The refined modulation estimates, together with the energy estimate \eqref{energy expand intro}, yield for all $t$ sufficiently large,
   \begin{equation}\label{dervative for phi intro}
          \phi'(t)\geq c \mathbf d(t)^2-C|a(t)b(t)|,\qquad 
          |\phi (t)|\leq C\mu(t)\left(\mathbf d(t)^\frac{7}{3}+b(t)^2\right).
      \end{equation}
      Note that, since $\lambda_{K-1}/\mu\leq \mathbf d^\frac{4}{3}$, all the terms in $\phi$ except $C_1\mu b^2$ are bounded by $C\mu \mathbf d^\frac{7}{3}$. It remains to control $\mu b^2$ and the time integral of $|ab|$ using \eqref{estimate for b intro}.

      To this end, combining \eqref{dervative for phi intro} with the modulation estimates for $\mu$ and $a$, we first prove that $ \mu(t)\rightarrow\mu_\infty\in(0,+\infty)$ as $t\rightarrow+\infty$ and 
      \begin{equation*}
         \int_T^{+\infty}\mathbf d(s)\ud s<+\infty,
      \end{equation*}
      for some sufficiently large $T>0$. In particular, the function
      \[
      H(t):=\int_t^{+\infty}\mathbf d(s)^2\ud s
      \]
      is well-defined for $t\geq T$ and tends to zero as $t\rightarrow+\infty$. In view of the convergence of $\mu$, we deduce from the estimate for $b$ \eqref{estimate for b intro} that
      \[
      \mu_\infty |b(t)|+\int_t^{+\infty}|b(s)|\ud s\lesssim H(t).
      \]
      It follows that
      \begin{equation*}
          \int_t^{+\infty}\left|a(s)b(s)\right|\ud s+\mu(t) b(t)^2=o(H(t)).
      \end{equation*}
      Integrating the first inequality in \eqref{dervative for phi intro} from $t$ to $+\infty$ and using the bound on $\phi$, we obtain
      \begin{equation*}
          H(t)\lesssim\mu_\infty\mathbf d(t)^\frac{7}{3}.
      \end{equation*}
      This implies that $H(t)$ must vanish in finite time, which is impossible since $H(t)>0$ for all $t\geq T$.\\

      \textbf{3. The case $N=4$.} We will argue by induction to bound the length of certain time intervals. More precisely, we will prove that, for some fixed $T>0$ and a sequence $t_n\rightarrow+\infty$,
      \begin{equation}\label{tn-Tlemu(t_n)}
          t_n-T\lesssim\mu(t_n),
      \end{equation}
      which contradicts the fact that $\mu(t)=o(t)$.
      
      To control the spectral terms associated with the $K$th bubble in this argument, we introduce the positive function 
      \[\zeta(t):=\alpha\int_t^{+\infty}\exp \left(-\nu\int_t^s\frac{\ud \tau}{\mu(\tau)}\right)\frac{\mathbf d(s)^2}{\mu(s)}\ud s\]
      where $\alpha>0$ is to be chosen below. Using the estimate for $b$ \eqref{estimate for b intro}, we obtain, for each fixed $\alpha>0$ and all sufficiently large $t$,
      \begin{equation}\label{properties of zeta intro}
          b(t)^2+|a(t)b(t)|\leq \zeta(t),\quad \zeta'(t)=\frac{\nu}{\mu(t)}\zeta(t)-\frac{\alpha}{\mu(t)}\mathbf d(t)^2,\quad \zeta(t)\rightarrow0.
      \end{equation}
      Set 
      \[
      \mathbf d_{par}(t)^2:=\sum_{j\in\mathcal S}\frac{\lambda_j(t)}{\lambda_{j+1}(t)}+\sum_{j<K}\left((\tilde{a}_{j}^-(t))^2+(\tilde{a}_{j}^+(t))^2\right)+\zeta(t).
      \]
      For a large constant $C_1\geq 2$, we define
      \begin{align*}
      &\mathcal U_{2j-1}(t):=C_1^{-(2j-1)}\left((\tilde{a}_{j}^-(t))^2+(\tilde{a}_{j}^+(t))^2\right),\\
      &\mathcal U_{2j}(t):=\left\{
      \begin{aligned}
          &C_1^{-2j}\frac{\xi_j(t)}{\lambda_{j+1}(t)},\quad j\in \mathcal S,\\
          &0,\qquad\qquad\quad j\notin \mathcal S.
      \end{aligned}
      \right.\\
      &\mathcal U_{2K-1}(t):=C_{1}^{-(2K-1)}\zeta(t),\quad \mathcal U(t):=\max_{1\leq \ell\leq 2K-1}\mathcal U_{\ell}(t).
      \end{align*}
      By the energy estimate \eqref{energy expand intro}, \eqref{properties of zeta intro} and the estimates for $\xi_j(t)$,
      \begin{equation}\label{properties of u intro}
          \mathbf d(t)^2\leq C_E\mathbf d_{\mathrm{par}}(t)^2,\qquad \mathcal U(t)\simeq \mathbf d_{\mathrm{par}}(t)^2,\qquad 0<\mathcal U(t)\rightarrow 0,
      \end{equation}
      with constants independent of $\alpha$. Note that $\mathcal U(t)=\mathcal U_{2K-1}(t)$ implies $\mathbf d_{\mathrm{par}}(t)^2\leq 4\zeta(t)$. Hence, we fix $0<\alpha\leq \nu/(8C_E)$ in the following argument, so that
      \[
       \mathcal U_{2K-1}(t)=\mathcal U(t)\quad \implies\quad \mathcal U_{2K-1}'(t)>0.
      \]
      \emph{Estimates on time intervals.} 
      
      We first establish estimates on intervals $[s,t_0]$ under suitable conditions at $t_0$. We distinguish two types of ignition conditions (see Definition \ref{definition of ignition conditions}), corresponding to the spectral components $\mathcal U_{2j-1}$ for $1\leq j<K$ and the interaction terms $\mathcal U_{2j}$ with $j\in\mathcal S$ respectively.

      Let $\eta>0$ be sufficiently small and take $T>0$ large enough so that
      \[
      \mathbf d_{\mathrm{par}}(t)\leq \eta,\qquad \text{for all}\ t\geq T.
      \]
      Let $T\leq s<t_0$, $1\leq \ell\leq 2K-2$ and $1\leq B\leq 4^{2K}$. Suppose that the ignition condition for $\ell$ holds at $t_0$ and 
      \[
      \mathcal U(t_0)\leq B\mathcal U_\ell(t_0),\qquad \mathcal U_i(t)\leq \mathcal U_\ell(t),\quad \text{for all}\ i<\ell,\quad t\in[s,t_0].
      \]
      We show that, for all $t\in[s,t_0]$,
      \begin{align}\label{uleq 4buell}
          \mathcal U(t)\leq 4B\mathcal U_\ell(t),\qquad \mathcal U_\ell(t)\geq \frac{1}{3}\mathcal U_\ell(t_0),
          \end{align}
          \begin{align}\label{mut0simmut intro}
          \frac{3}{4}\mu(t_0)\leq \mu(t)\leq \frac{4}{3}\mu(t_0),
          \end{align}
          and
          \begin{align}\label{t0-sles muto intro}
          t_0-s\lesssim\mu(t_0)\eta\sqrt{-\log \eta}.
      \end{align}
      The proof is given by a bootstrap argument. For $\ell=2j-1$, the key observation is that the bootstrap assumptions yield
      \begin{equation*}
          \mathbf d_{\mathrm{par}}(t)\lesssim\sqrt{\mathcal{U}_{2j-1}(t)}\lesssim\left|\tilde{a}_j^-(t)\right|.
      \end{equation*}
      This allows us to use the exponential growth of $\left|\tilde{a}_j^-(t)\right|$ backwards in time to bound the length of the time interval. For $\ell=2j$, the bootstrap assumption $\mathcal U(t)\lesssim\mathcal U_{2j}(t)$ yields
      \begin{equation*}
          \frac{\lambda_j(t)}{\lambda_{j+1}(t)}\simeq \mathbf d_{\mathrm{par}}(t)^2\gtrsim \mathbf d(t)^2,
      \end{equation*}
      so that Proposition \ref{refined modulation N=4} apply for some fixed $c_1>0$. By the choice of the weights and the bounds for the terms of smaller index, we have
\begin{equation*}
    \beta_j'(t)\gtrsim\frac{1}{\lambda_{j+1}(t)}.
\end{equation*}
Combining this with the ignition condition \eqref{interaction ignition}, \eqref{estimate for xi' N=4} and \eqref{refined estimate for xi' N=4}, we obtain the desired bound on the length of the interval.

In both cases, we also obtain the integral estimates 
\begin{equation*}
    \int_t^{t_0}\mathbf d_{\mathrm{par}}(\tau)\ud \tau\lesssim\mu(t_0)\eta^2\sqrt{-\log\eta},
\end{equation*}
\begin{equation*}
    \int_t^{t_0}\mathbf d_\mathrm{par}(\tau)^2\ud \tau\lesssim\mu(t_0)\eta\sqrt{-\log \eta}\mathbf d_{\mathrm{par}}(t)^2.
\end{equation*}
Since $|\mu'(t)|\lesssim\mathbf d_{\mathrm{par}}(t)$, the first estimate above yields
\begin{equation*}
    \left|\frac{\mu(t)}{\mu(t_0)}-1\right|\lesssim\eta^2\sqrt{-\log \eta},
\end{equation*}
which improves the bootstrap estimate on $\mu(t)$. Integrating \eqref{properties of zeta intro} from $t$ to $t_0$ and using the second integral estimate, we obtain
\begin{equation*}
    \mathcal U_{2K-1}(t)\leq \mathcal U_{2K-1}(t_0)+C\eta\sqrt{-\log \eta}\mathbf d_{\mathrm{par}}(t)^2\leq B\left(3+C\eta\sqrt{-\log \eta}\right)\mathcal U_\ell(t),
\end{equation*}
where the second inequality follows from \eqref{properties of u intro} and \eqref{uleq 4buell}. Combining this with the estimates for the remaining terms with larger index completes the bootstrap argument.

\emph{Ignition at a contact point.}

To apply the preceding estimates successively, we show that the ignition condition for $i$ holds at $s\geq T$ if $1\leq i<\ell\leq 2K-2$ and 
\begin{equation}\label{contace ignition intro}
    0<\mathcal U_i(s)=\mathcal U_\ell(s),\quad \mathcal U(s)\leq B\mathcal U_i(s),\quad \mathcal U_i'(s)\leq \mathcal U_\ell'(s),
\end{equation}
where $1\leq B\leq 4^{2K}$. Under these assumptions, we have
\begin{equation*}
    \mathcal U_i(s)=\mathcal U_\ell(s)\simeq \mathbf d_{\mathrm{par}}(s)^2.
\end{equation*}
It follows by the modulation estimates that
\begin{equation*}
    \left|\mathcal U_\ell'(s)\right|\lesssim\left\{\begin{aligned}
        &\frac{\mathbf d_{\mathrm{par}}(s)^2}{\lambda_k(s)},\qquad\qquad\qquad\quad \ell=2k-1,\\
        &\frac{\mathbf d_{\mathrm{par}}(s)}{\lambda_{k+1}(s)\sqrt{-\log \mathbf d_{\mathrm{par}}(s)}},\quad \ell=2k.
    \end{aligned}\right.
\end{equation*}
Since $i<\ell$, by separation of scales and the above estimates, we deduce from \eqref{contace ignition intro} that
\begin{equation*}
    \mathcal U_i'(s)\leq \left|\mathcal U_\ell'(s)\right|\ll\left\{\begin{aligned}
        &\frac{\mathbf d_{\mathrm{par}}(s)^2}{\lambda_j(s)},\qquad\qquad\qquad\quad i=2j-1,\\
        &\frac{\mathbf d_{\mathrm{par}}(s)}{\lambda_{j+1}(s)\sqrt{-\log \mathbf d_{\mathrm{par}}(s)}},\quad i=2j.
    \end{aligned}\right.
\end{equation*}
Using the modulation estimates for $\tilde{a}^\pm_j(s)$, $\xi_j(s)$ and $\beta_j(s)$ respectively, we obtain
\begin{equation*}
    \left(\tilde{a}^-_j(s)\right)^2\geq\left(\frac{1}{2}-o(1)\right)\left(\left(\tilde{a}^+_{j}(s)\right)^2+\left(\tilde{a}^-_j(s)\right)^2\right),\quad\ \text{for}\ i=2j-1,
\end{equation*}
\begin{equation*}
    \beta_j(s)\leq o(1)\sqrt{\frac{\xi_j(s)}{\lambda_{j+1}(s)}\log \frac{\lambda_{j+1}(s)}{\xi_j(s)}},\quad \text{for}\ i=2j.
\end{equation*}
Hence, for $T$ sufficiently large, the ignition condition for $i$ holds at $s$.

\emph{Conclusion of the proof.}

Let $t_*>T$ be a local minimum point of $\mathcal U$ from the left. Then there exists at least one index $\ell$ such that $\mathcal U_\ell(t_*)=\mathcal U(t_*)$ and $\mathcal U_\ell'(t_*)\leq 0$. Set
\begin{equation*}
      \ell_0:=\min\left\{\ell:1\leq \ell\leq 2K-1,\ \mathcal U_\ell(t_*)=\mathcal U(t_*),\ \mathcal U_\ell'(t_*)\leq 0\right\}.
\end{equation*}
Since $\mathcal U_{2K-1}'(t)>0$ whenever $\mathcal U_{2K-1}(t)=\mathcal U(t)$, we have $\ell_0\leq 2K-2$. Arguing as in the proof of ignition at contact point, we obtain the ignition condition for $\ell_0$ at $t_*$. Moreover, by the definition of $\ell_0$, we have
\begin{equation*}
    \mathcal U_i(t)<\mathcal U_{\ell_0}(t),\qquad i<\ell_0,
\end{equation*}
for $t<t_*$ sufficiently close to $t_*$.

Set $s_0:=t_*$. Suppose that the ignition condition corresponding to $\ell_r$ holds at $s_r>T$ and 
\begin{equation*}
    \mathcal U(s_r)\leq 4^r\mathcal U_{\ell_r}(s_r).
\end{equation*}
Suppose also that $\mathcal U_i(t)<\mathcal U_{\ell_{r}}(t)$ for all $i<\ell_r$ in a left neighborhood of $s_r$. All these properties hold for $r=0$. Set
\begin{equation*}
     s_{r+1}:=\inf \left\{a\in[T,s_r):\mathcal U_i(t)<\mathcal U_{\ell_r}(t)\quad \text{for all}\ 1\leq i<\ell_r\ \text{and}\ t\in(a,s_r)\right\}.
\end{equation*}
Then $s_{r+1}<s_r$ and by the previous argument, \eqref{uleq 4buell}, \eqref{mut0simmut intro} and \eqref{t0-sles muto intro} holds on $[s_{r+1},s_r]$ with $B=4^r$ and $\ell=\ell_r$. If $s_{r+1}=T$, we stop the induction. Otherwise, by the definition of $s_{r+1}$, we may set
\begin{equation*}
    \ell_{r+1}:=\min\left\{i:1\leq i<\ell_r,\quad \mathcal U_i(s_{r+1})=\mathcal U_{\ell_r}(s_{r+1})\right\}.
\end{equation*}
By \eqref{uleq 4buell}, \eqref{mut0simmut intro} and the definition of $s_{r+1}$, we have
\begin{equation*}
    0<\mathcal U(s_{r+1})\leq 4^{r+1}\mathcal U_{\ell_{r+1}}(s_{r+1}),\quad  \mathcal U_{\ell_{r+1}}'(s_{r+1})\leq \mathcal U_{\ell_r}'(s_{r+1}).
\end{equation*}
Hence, \eqref{contace ignition intro} holds with $B=4^{r+1}$ and then the ignition condition for $\ell_{r+1}$ holds at $s_{r+1}$. By the definition of $\ell_{r+1}$, we have $\mathcal U_i(t)<\mathcal U_{\ell_{r+1}}(t)$ for $i<\ell_{r+1}$ in a left neighborhood of $s_{r+1}$. Thus we can proceed by induction. At each step, either $s_{r+1}=T$ or $\ell_{r+1}<\ell_r$. Since the construction stops whenever $\ell_r=1$ (see Lemma \ref{spectral ignition for j=1}), it yields at most $\ell_0\leq 2K-2$ intervals. We have thus constructed sequences
\begin{equation*}
    T=s_m<s_{m-1}<\cdots<s_0=t_*,\qquad \ell_{m-1}<\cdots<\ell_1<\ell_0,\qquad 1\leq m\leq 2K-2.
\end{equation*}
By \eqref{mut0simmut intro} and \eqref{t0-sles muto intro}, for $0\leq r<m$,
\begin{equation*}
    s_r-s_{r+1}\lesssim \mu(s_r),\qquad \mu(s_r)\leq \left(\frac{4}{3}\right)^r\mu(t_*),
\end{equation*}
Hence, 
\begin{equation*}
    t_*-T\lesssim\sum_{r=0}^{m-1}\mu(s_r)\lesssim\mu(t_{*}).
\end{equation*}
Since $\mathcal U$ is positive, continuous and tends to zero as $t\rightarrow+\infty$, such points $t_*$ can be chosen arbitrarily large. We then complete the proof of \eqref{tn-Tlemu(t_n)}.
\subsection{Notation} 
From now on, we restrict ourselves to radially symmetric functions. We identify radial functions on $\RR^N$ with functions of $r=|x|$ and omit the spherical constant $|\mathbb S^{N-1}|$ in the integrals defining the norms, inner products and the energy functional. In particular, we write
\begin{equation*}
         \left\langle f,g\right\rangle:=\int_0^\infty f(r)g(r)r^{N-1}\ud r,\qquad \left\lVert h\right\rVert_{L^p}:=\left(\int_0^\infty\left|h(r)\right|^p r^{N-1}\ud r\right)^\frac{1}{p}.
     \end{equation*}
     for $1\leq p<\infty$.  We will also use the following notations in this paper.
 \begin{itemize}
     \item Let $K\geq 1$ denote the number of bubbles. Given $\vec{\iota}=(\iota_{1},\dots,\iota_{K})\in\{-1,1\}^{K}$ and an increasing sequence $\vec{\lambda}=(\lambda_{1},\dots,\lambda_K)\in(0,+\infty)^K$, a multi-bubble configuration is defined by the formula
     \[
     \vec{\mathcal{W}}(\vec{\iota},\vec{\lambda};r):=\sum_{j=1}^K\iota_{j}\vec{W}_{\lambda_j}(r),\quad \mathcal{W}(\vec{\iota},\vec{\lambda};r):=\sum_{j=1}^K\iota_{j}W_{\lambda_j}(r)
     \]
     \item We introduce the infinitesimal generators of scale change:
     \[
     \Lambda v:=-\frac{\partial}{\partial\lambda}v_\lambda\Bigg|_{\lambda=1}=\left[\left(\frac{N}{2}-1\right)+x\cdot \nabla\right]v\quad (\dot{H}^1\ \text{scaling}),
     \]
     \[
     \underline{\Lambda}v:=-\frac{\partial}{\partial\lambda}v_{\underline{\lambda}}\Bigg|_{\lambda=1}=\left(\frac{N}{2}+x\cdot \nabla\right)v\quad (L^2\ \text{scaling}),
     \]
     \[
     \Lambda_{-1}v:=-\frac{\partial}{\partial\lambda}\left(\frac{1}{\lambda}v_{\underline{\lambda}}\right)\Bigg|_{\lambda=1}=\left[\left(\frac{N}{2}+1\right)+x\cdot \nabla\right]v\quad (\dot{H}^{-1}\ \text{scaling}),
     \]
     and set
     \[
     \Lambda_\EE =\left(\Lambda,\underline{\Lambda}\right),\qquad \Lambda_{\EE^*}=\left(\Lambda_{-1},\underline{\Lambda}\right).
     \]
     \item For $k\in\NN$, we set $Y^k:=H^{k}(1+|x|^{k})$, where $H^k $ denotes standard Sobolev space.
     \item We let $\chi$ be a smooth cut-off function, supported in $r\leq 2$ and equal to 1 for $r\leq 1$. For $R>0$, we write $\chi_R(r)=\chi(r/R)$.
     \item We denote by
     \[
     \kappa_{N}:=\frac{(N(N-2))^\frac{N}{2}}{N}>0.
     \]
     \item If $A$ is a set, then $\mathbf 1_{A}$ denotes its indicator function.
     \item For $A\in\RR$ and $B\geq 0$, we write $A\lesssim B$ or $A=O(B)$ if $|A|\leq CB$ for some universal constant $C>0$. If $A,B\geq 0$, we denote $A\simeq B$ if both $A\lesssim B$ and $B\lesssim A$ hold. For time dependent quantities $A$ and $B$ with $B>0$, we write $A=o(B)$ or $A\ll B$ if $\displaystyle \lim_{t\rightarrow+\infty}\frac{A}{B}=0$ in the global case, or $\displaystyle\lim_{t\rightarrow T_+}\frac{A}{B}=0$ in the finite-time blow-up case.
 \end{itemize}
 
	\subsection{Acknowledgments.}The author would like to thank his PHD advisor, Prof. Lifeng Zhao, for his valuable advice on this work. C. Zhang was supported by the China Postdoctoral Science Foundation (Grant No. 2026M800551).

\section{Preliminaries}
\subsection{Properties of the linearized operator.}

 Linearizing the system \eqref{NLW1} around $\vec{W}=(W,0)$, one obtains
\begin{equation*}
\partial_{t}\vec{g}=J\circ{{\rm{D}}}^{2}E(\vec{W})\vec{g}=\begin{pmatrix}
        0\ &{\rm{Id}}\\
        -\mathcal L\ &0
    \end{pmatrix}\vec{g}
\end{equation*}
  where $\mathcal L$ is given by
    \begin{equation*}
        \mathcal L g:=-\Delta g-f'(W)g=-\Delta g-\frac{N+2}{N-2}W^{\frac{4}{N-2}}g.
    \end{equation*}
    Notice that $\mathcal L(\Lambda W)=-\frac{\ud}{\ud\lambda}\big|_{\lambda=1}\left(-\Delta W_{\lambda}-f\left(W_{\lambda}\right)\right)=0$. By direct computation,
    both $W$ and $\Lambda W$ satisfy,
    \begin{equation*}
        |W(r)|,|\Lambda W(r)|\simeq 1\ \text{if}\ r\leq 1,\ \text{and}\ |W(r)|,|\Lambda W(r)|\simeq r^{-N+2}\ \text{as}\ r\rightarrow\infty.
    \end{equation*}
    Then for $N=5$,  $\Lambda W\in L^{2}$ and for $N=4$, $\Lambda W\notin L^2$, in this case, we have the expansion,
    \begin{equation}
        \int_{0}^{R}(\Lambda W(r))^{2}r^3\ud r=64\log R+O(1)\ \text{as}\ R\rightarrow\infty.
    \end{equation}
    When $N=4$ we will use the extra decay 
    \begin{equation}
        \underline{\Lambda}\Lambda W(r)=(r\partial r+2)\Lambda W(r)=\frac{1}{4}\frac{8-3r^2}{(1+\frac{1}{8}r^{2})^{3}}= -384r^{-4}+O(r^{-6})\ \text{as}\ r\rightarrow\infty\ \text{if}\ N=4.
    \end{equation}
    We note that if $N=5$ then $\left\langle\underline{\Lambda}\Lambda W,\Lambda W\right\rangle=0$. If $N=4$ then $\left\langle\underline{\Lambda}\Lambda W,\Lambda W\right\rangle=32$.\\
    The operator $\mathcal L$ has exactly one strictly negative simple eigenvalue, which we denote $-\nu^{2}(\nu>0)$ (see for instance \cite{DM}). We denote the corresponding positive eigenfunction by $\mathcal{Y}$, normalized so that $\lVert\mathcal{Y}\rVert_{L^{2}}=1$. By elliptic regularity $\mathcal{Y}$ is smooth, and by Agmon estimates, it decays exponentially. Self-adjointness of $\mathcal L$ implies that $\left\langle\mathcal{Y},\Lambda W\right\rangle=0$.\\
   Following \cite[Section 2.1]{J2018}, define
    \begin{equation*}
        \mathcal{Y}^{-}:=\left(\frac{1}{\nu}\mathcal{Y},-\mathcal{Y}\right),\quad \mathcal{Y}^{+}:=\left(\frac{1}{\nu}\mathcal{Y},\YY\right)
    \end{equation*}
    and,
    \begin{equation*}
        \alpha^-:=\frac{\nu}{2}J\YY^+=\frac{1}{2}(\nu \YY,-\YY),\quad \alpha^+:=-\frac{\nu}{2}J\YY^-=\frac{1}{2}(\nu\YY,\YY).
    \end{equation*}
    A short computation shows that
    \begin{equation*}
         J\circ{\rm{D}}^{2}E(\vec{W})\mathcal{Y}^{-}=-\nu \mathcal{Y}^{-},\quad J\circ{\rm{D}}^{2}E(\vec{W})\mathcal{Y}^{+}=\nu \mathcal{Y}^{+}
     \end{equation*}
     and for any $\vec{g}\in\EE$
      \begin{equation}
         \langle \alpha^{-},J\circ{\rm{D}^2}E(\vec{W})\vec{g}\rangle=-\nu\langle\alpha^{-},\vec{g}\rangle,\quad \langle\alpha^{+},J\circ{\rm{D}^2}E(\vec{W})\vec{g}\rangle=\nu\langle\alpha^{+},\vec{g}\rangle.
     \end{equation}
     Note that $\langle \alpha^{-},\mathcal{Y}^{-}\rangle=\langle \alpha^{+},\mathcal{Y}^{+}\rangle=1$ and $\langle \alpha^{-},\mathcal{Y}^{+}\rangle=\langle\alpha^{+},\mathcal{Y^{-}}\rangle=0$.\\
     For $\lambda>0$, the rescaled versions of these objects are defined as,
     \begin{equation*}
         \YY^-_\lambda:=\left(\frac{1}{\nu}\YY_{\lambda},-\YY_{\underline{\lambda}}\right),\quad \YY^+_{\lambda}:=\left(\frac{1}{\nu}\YY_\lambda,\YY_{\underline{\lambda}}\right)
     \end{equation*}
     and,
     \begin{equation*}
         \alpha^{-}_{\lambda}:=\frac{\nu}{2\lambda}J\mathcal{Y}^{+}_{\lambda}=\frac{1}{2}\left(\frac{\nu}{\lambda}\mathcal{Y}_{\underline{\lambda}},-\mathcal{Y}_{\underline{\lambda}}\right),\quad \alpha^{+}_{\lambda}:=-\frac{\nu}{2\lambda}J\mathcal{Y}^{-}_{\lambda}=\frac{1}{2}\left(\frac{\nu}{\lambda}\mathcal{Y}_{\underline{\lambda}},\mathcal{Y}_{\underline{\lambda}}\right).
     \end{equation*}
     These choices of scalings ensure that $\langle \alpha^{-}_{\lambda},\mathcal{Y}^{-}_{\lambda}\rangle=\langle \alpha^{+}_{\lambda},\mathcal{Y}^{+}_{\lambda}\rangle=1$. We have,
      \begin{equation*}
       J\circ{\rm{D}}^{2}E(\vec{W}_{\lambda})\mathcal{Y}^{-}_{\lambda}=-\frac{\nu}{\lambda} \mathcal{Y}^{-}_{\lambda},\quad J\circ{\rm{D}}^{2}E(\vec{W}_{\lambda})\mathcal{Y}^{+}_{\lambda}=\frac{\nu}{\lambda}\mathcal{Y}^{+}_{\lambda}
     \end{equation*}
     and for any $\vec{h}\in\EE $,
     \begin{equation}\label{negative inner}
         \langle \alpha^{-}_{\lambda},J\circ{\rm{D}}^{2}E(\vec{W}_{\lambda})\vec{h}\rangle=-\frac{\nu}{\lambda}\langle\alpha^{-}_{\lambda},\vec{h}\rangle,\quad \langle\alpha^{+}_{\lambda},J\circ{\rm{D}}^{2}E(\vec{W}_{\lambda})\vec{h}\rangle=\frac{\nu}{\lambda}\langle\alpha^{+}_{\lambda},\vec{h}\rangle.
     \end{equation}
     Fix a radial function $\mathcal{Z}\in C^\infty_c$ such that
     \begin{equation*}
         \langle \mathcal{Z},\Lambda W\rangle>0,\quad \langle \mathcal{Z},\mathcal{Y}\rangle=0.
     \end{equation*}
     \subsection{The stable manifolds $\vec U^a_\lambda$.}\label{stable family}
     In this subsection, we recall some properties of the local stable manifold $\vec U^a$ constructed by Jendrej \cite[Proposition 2.10]{J2018}. This manifold is given by a one-dimensional analytic invariant curve $a\mapsto \vec U^a$ passing through $\vec W$ and tangent to $\mathcal Y^-$ at $\vec W$.
     \begin{proposition}[{\cite[Proposition 2.10]{J2018}}]\label{construction of stable manifold}
         For any $k\in\NN$, there exists $a_{*}>0$ and an analytic function
         \[
         (-a_*,a_*)\ni a\mapsto\vec U^a-\vec W\in Y^{k+1}\times Y^{k}
         \]
         such that
         \begin{equation}\label{stable manifold}
             \vec U^0=\vec W,\quad \partial_{a}\vec U^a\big|_{a=0}=\mathcal{Y}^-,\quad -\nu a\partial_{a}\vec U^a=J\circ{\rm{D}}E(\vec U^a).
         \end{equation}
     \end{proposition}
     \begin{remark}
         We set $\vec U^a_\mu:=(\vec U^a)_\mu$. Rescaling \eqref{stable manifold}, we obtain
     \begin{equation}\label{rescaled stable manifold}
         \vec U^0_{\mu}=\vec W_{\mu},\quad \partial_{a}\vec U^a_{\mu}\big|_{a=0}=\mathcal{Y}^-_\mu,\quad -\frac{\nu a}{\mu}\partial_a\vec U^a_\mu=J\circ{\rm{D}}E(\vec{U}^a_\mu).
     \end{equation}
     In particular, for each fixed $\mu>0$, the curve  $\vec u(t)=\vec U_\mu^{\pm{\rm{exp}}(-\frac{\nu}{\mu}t)}$ is a solution of
     \eqref{NLW1} for all sufficiently large $t$.
     \end{remark}
     For given parameters $\mu$ and $|a|<a_*$, we define as in \cite[(2.51)]{J2018},
     \begin{equation}\label{defintion of beta mu a}
         \beta^a_{\mu}:=-\frac{\nu}{2\mu}J\partial_{a}\vec{U}^a_\mu.
     \end{equation}
     We see that $\beta^0_{\mu}=-\frac{\nu}{2\mu}J\mathcal{Y}^-_\mu=\alpha^+_\mu$, and indeed it turns out that $\beta^a_\mu$ is a refined version of $\alpha^+_\mu$. We now collect the following properties of the stable manifold, which will be used throughout the paper. Most  follow from the construction  in \cite{J2018}.
     \begin{lemma}\label{properties of Ua}
        Let $N=4,5$. There exists $a_*>0$ such that the following hold uniformly for all $|a|<a_*$ and $\mu>0$:
         \begin{equation}\label{Ua 1}
             E(\vec{U}^a_\mu)=E(\vec W),\quad {\rm{D}}E(\vec U^a_{\mu})=-2a\beta^a_{\mu},
         \end{equation}
         \begin{equation}\label{Ua 2}
             \langle\beta_{\mu}^a,\partial_a \vec U^a_{\mu}\rangle=\langle \beta^a_\mu,\Lambda_\EE \vec U^a_\mu\rangle=0,
         \end{equation}
         \begin{equation}\label{Ua 3}
             (J\circ{{\rm{D}}^2}E(\vec U^a_\mu))^*\beta^a_\mu=\frac{\nu}{\mu}\beta^a_{\mu}+\frac{\nu a}{\mu}\partial_a\beta^a_{\mu}.
         \end{equation}
         Moreover, for all $0\leq k\leq 3$,
         \begin{equation}\label{Ua 4}
         \sup_{x\in\RR^N}  \left(1+|x|\right)^{100}\left|\nabla^k\left(\vec U^a-\vec W\right)(x)\right|\lesssim |a|,
         \end{equation}
         \begin{equation}\label{Ua 5}
             \sup_{x\in\RR^N}\left(1+|x|\right)^{100}\sum_{0\leq m\leq 1}\left|\partial_a^m\left[\nabla^k\left(\partial_a\vec U^a-\mathcal Y^-\right)\right](x)\right|\lesssim1,
         \end{equation}
         with constants independent of $a$.
     \end{lemma}
     \begin{proof}
   See Appendix \ref{proof of lemma properties of Ua}.
\end{proof}
     \subsection{Estimates on integrals in the space variable.}
     We gather several integral estimates in the following technical lemma.
     \begin{lemma}\label{estimates on integrals in the spave variable}
         Assume $N=4,5$ and let $0<\lambda\leq \mu$. Let $\varphi\in  C^\infty(\RR^N)$ with 
         \[
         \left|\varphi(x)\right|\lesssim(1+|x|)^{-N-1}.
         \]
         Then
         \begin{equation}\label{interaction estimate 1}
             \frac{1}{\lambda}\int\left|\varphi_{\underline{\lambda}}\right|W_\mu \ud x+\frac{1}{\mu}\int \left|\varphi_{\underline{\mu}}\right|W_\lambda \ud x\lesssim\left(\frac{\lambda}{\mu}\right)^\frac{N-2}{2},
         \end{equation}
         \begin{equation}\label{interaction estimate 2}
             \left\lVert W_\lambda^\frac{4}{N-2}W_\mu\right\rVert_{L^\frac{2N}{N+2}}+\left\lVert W_\lambda W_\mu^\frac{4}{N-2}\right\rVert_{L^\frac{2N}{N+2}}\lesssim\left(\frac{\lambda}{\mu}\right)^\frac{N-2}{2},
         \end{equation}
         \begin{equation}\label{interaction estimate 3}
             \int \left(W_\mu^{\frac{4}{N-2}}W_\lambda^2+W_\mu W_\lambda^{\frac{N+2}{N-2}}\right)\ud x\lesssim \left(\frac{\lambda}{\mu}\right)^\frac{N-2}{2}.
         \end{equation}
     \end{lemma}
     \begin{proof}
         See Appendix \ref{integrals}.
     \end{proof}
     \subsection{Multi-bubble Configurations}
     In this subsection, we recall some estimates for well-separated multi-bubble configurations from \cite{JL2023a}, which will be used repeatedly in the sequel. The operator $\mathcal L_\mathcal{W}$ obtained by linearization of \eqref{NLW1} near a $K$-bubble configuration $\vec{\mathcal{W}}(\vec \iota,\vec \lambda)$ is given by,
     \[
     \mathcal L_\mathcal{W} g:=-\Delta g-f'(\mathcal{ W}(\vec \iota,\vec \lambda))g.
     \]
     Given $\vec g=(g,\dot{g})\in\EE$,
     \[
     \left\langle {\rm{D}}^2 E(\mathcal{W}(\vec\iota,\vec \lambda))\vec g,\vec g\right\rangle=\int_0^\infty \left(\dot{g}(r)^2+(\partial_r g(r))^2-f'(\mathcal{W(\vec{\iota}},\vec\lambda))g(r)^2\right)r^{N-1}dr.
     \]
     We begin with the following coercivity property of $L_\mathcal{W}$.
       \begin{lemma}[{\cite[Lemma 2.14]{JL2023a}}]\label{coer for K bubble}
         Fix $N\geq 4$, $K\in\NN$. There exist $\eta$,$c_{0}>0$ with the following properties. Consider the subset of $K$-bubble configurations $\vec{\mathcal{W}}(\vec \iota,\vec \lambda) $ for $\vec \iota\in\{-1,1\}^K$, $\vec \lambda\in(0,\infty)^K$ such that,
         \begin{equation}\label{separate scales 1}
         \sum_{j=1}^{K-1}\left(\frac{\lambda_{j}}{\lambda_{j+1}}\right)^\frac{N-2}{2}\leq \eta^2.
         \end{equation}
         Let $\vec g\in \EE$ be such that 
         \[
0=\left\langle\mathcal{Z}_{\underline{\lambda_j}},g\right\rangle\ \text{for}\ j=1,\dots,K
         \]
         for $\vec \lambda$ as in \eqref{separate scales 1}. Then, 
         \begin{equation}
             \frac{1}{2}\left\langle{\rm{D}}^2 E(\mathcal{W}(\vec\iota,\vec\lambda))\vec g,\vec g\right\rangle+2\sum_{j=1}^{K}\left(\left\langle\alpha^-_{\lambda_j},\vec{g}\right\rangle^2+\left\langle\alpha^+_{\lambda_j},\vec g\right\rangle^2\right)\geq c_{0}\lVert\vec g\rVert^2_\EE.
         \end{equation}
   \end{lemma}
   As a corollary, we have
     \begin{corollary}\label{coer estiamte for per K bubble}
         Let $N\in\{4,5\}$, $K\in\NN$. There exist $\eta$,$c_{0}$,$\delta>0$ with the following properties. Consider the subset of $K$-bubble configurations $\vec{\mathcal{W}}(\vec \iota,\vec \lambda) $ for $\vec \iota\in\{-1,1\}^K$, $\vec \lambda\in(0,\infty)^K$ and $\vec V\in\EE$ such that,
         \begin{equation}\label{separate scales}
         \sum_{j=1}^{K-1}\left(\frac{\lambda_{j}}{\lambda_{j+1}}\right)^\frac{N-2}{2}\leq \eta^2.
         \end{equation}
         \begin{equation*}
             \left\lVert\vec V-\vec{\mathcal{W}}(\vec \iota,\vec \lambda)\right\rVert_\EE\leq \delta.
         \end{equation*}
         Let $\vec g\in \EE$ be such that 
         \[
0=\left\langle\mathcal{Z}_{\underline{\lambda_j}},g\right\rangle\ \text{for}\ j=1,\dots,K
         \]
         for $\vec \lambda$ as in \eqref{separate scales}. Then, 
         \begin{equation}\label{per coer estimate}
             \frac{1}{2}\left\langle{\rm{D}}^2 E(V)\vec g,\vec g\right\rangle+2\sum_{j=1}^{K}\left(\left\langle\alpha^-_{\lambda_j},\vec{g}\right\rangle^2+\left\langle\alpha^+_{\lambda_j},\vec g\right\rangle^2\right)\geq c_{0}\lVert\vec g\rVert^2_\EE.
         \end{equation}
     \end{corollary}
 \begin{proof}
     By \eqref{non1}, we have
     \begin{align*}
         \left|\left\langle{\rm{D}}^2 E(\mathcal{W}(\vec\iota,\vec\lambda))\vec g,\vec g\right\rangle-\left\langle{\rm{D}}^2 E(V)\vec g,\vec g\right\rangle\right|\lesssim \left\lVert\vec V-\vec{\mathcal{W}}(\vec \iota,\vec \lambda)\right\rVert_\EE\lVert\vec g\rVert^2_\EE,
     \end{align*}
     The conclusion then follows from Lemma \ref{coer for K bubble} provided that $\delta>0$ is sufficiently small.
 \end{proof}
     The next lemma gives an expansion of the energy.
     \begin{lemma}[{\cite[Lemma 2.15]{JL2023a}}]\label{energy for K-bubble}
         Fix $N\geq 4$, $K\in\NN$. For any $\theta>0$, there exists $\eta>0$ with the following property. Consider the subset of $K$-bubble configurations $\vec{\mathcal{W}}(\vec\iota,\vec \lambda)$ such that
         \[
          \sum_{j=1}^{K-1}\left(\frac{\lambda_{j}}{\lambda_{j+1}}\right)^\frac{N-2}{2}\leq \eta^2.
         \]
         Then,
         \begin{align}
             &\left|E(\vec {\mathcal{W}}(\vec \iota,\vec \lambda))-KE(\vec W)+\frac{(N(N-2))^{\frac{N}{2}}}{N}\sum_{j=1}^{K-1}\iota_{j}\iota_{j+1}\left(\frac{\lambda_j}{\lambda_{j+1}}\right)^{\frac{N-2}{2}}\right|\notag\\
             \leq &\theta\sum_{j=1}^{K-1}\left(\frac{\lambda_j}{\lambda_{j+1}}\right)^{\frac{N-2}{2}}.
         \end{align}
     \end{lemma}
     We will also require the following lemma, which gives the nonlinear interaction force between bubbles. Given a $K$-bubble configuration $\mathcal{W}(\vec\iota,\vec\lambda)$, we set
     \begin{equation*}
         f_{\mathbf{i}}(\vec\iota,\vec \lambda):=f(\mathcal{W}(\vec \iota,\vec \lambda))-\sum_{j=1}^K\iota_{j}f(W_{\lambda_{j}}).
     \end{equation*}
     \begin{lemma}[{\cite[Lemma 2.21]{JL2023a}}]
         Let $N\geq 4$, $K\in\NN$. For any $\theta>0$, there exists $\eta>0$ with the following property. Let $\vec{\mathcal{W}}(\vec \iota,\vec \lambda)$ be a $K$-bubble configuration with
         \[
         \sum_{j=0}^K\left(\frac{\lambda_j}{\lambda_{j+1}}\right)^{\frac{N-2}{2}}\leq \eta^2,
         \]
         under the convention that $\lambda_0=0$, $\lambda_{K+1}=\infty$. Then, we have,
         \begin{align}
             &\Biggl|\left\langle\Lambda W_{\lambda_j},f_{\mathbf{i}}(\vec \iota,\vec \lambda)\right\rangle-\iota_{j-1}\frac{N-2}{2N}(N(N-2))^{\frac{N}{2}}\left(\frac{\lambda_{j-1}}{\lambda_{j}}\right)^{\frac{N-2}{2}}\notag\\
             &+\iota_{j+1}\frac{N-2}{2N}(N(N-2))^{\frac{N}{2}}\left(\frac{\lambda_j}{\lambda_{j+1}}\right)^{\frac{N-2}{2}}\Biggl|\notag\\
             \leq&\theta \left(\left(\frac{\lambda_{j-1}}{\lambda_{j}}\right)^{\frac{N-2}{2}}+\left(\frac{\lambda_j}{\lambda_{j+1}}\right)^{\frac{N-2}{2}}\right).
         \end{align}
     \end{lemma}
     Finally, we recall the following uniqueness property of well-separated multi-bubble configurations, which will be used in the modulation argument below.
     \begin{lemma}[{\cite[Lemma 2.20]{JL2023a}}]\label{uniqueness}
         Let $N\geq 4$. There exists $\eta>0$ sufficiently small with the following property. Let $M,L\in\NN$, $\vec \iota\in\{-1,1\}^{M}$, $\vec \sigma\in\{-1,1\}^{L}$, $\vec{\lambda}\in(0,\infty)^{M}$, $\vec \mu\in (0,\infty)^L$, and $\vec{\omega}=(\omega,0)$ be such that $\lVert\vec \omega\rVert_\EE<\infty$ and,
         \[
         \lVert\vec \omega-\vec{\mathcal{W}}(\vec \iota,\vec \lambda)\rVert^{2}_\EE+\sum_{j=1}^{M-1}\left(\frac{\lambda_{j}}{\lambda_{j+1}}\right)^{\frac{N-2}{2}}\leq \eta^2,
         \]
         \[
         \lVert\vec \omega-\vec{\mathcal{W}}(\vec \sigma,\vec \mu)\rVert^{2}_\EE+\sum_{j=1}^{L-1}\left(\frac{\mu_{j}}{\mu_{j+1}}\right)^{\frac{N-2}{2}}\leq \eta^2,
         \]
         Then, $M=L$, $\vec \iota=\vec \sigma$. Moreover, for every $\theta>0$ the number $\eta>0$ above can be chosen small enough so that 
         \begin{equation*}
             \max_{1\leq j\leq M}\left|\frac{\lambda_{j}}{\mu_{j}}-1\right|\leq \theta.
         \end{equation*}
     \end{lemma}
     \subsection{Pointwise estimates.} We present some pointwise inequalities in the next elementary lemma, which will be used in various places in the rest of the manuscript.
     \begin{lemma}
         Let $N=4,5$, $f(u)=|u|^\frac{4}{N-2}u$ and $F(u)=\frac{N-2}{2N}|u|^\frac{2N}{N-2}$, then for all $x,y,z\in\RR$,
         \begin{equation}\label{non1}
             \left|f'(x+y)-f'(x)\right|\lesssim|x|^\frac{6-N}{N-2}|y|+|y|^\frac{4}{N-2},
         \end{equation}
         \begin{equation}\label{non2}
             \left|f(x+y)-f(x)-f'(x)y\right|\lesssim|x|^\frac{6-N}{N-2}|y|^2+|y|^\frac{N+2}{N-2},
         \end{equation}
         \begin{equation}\label{non3}
             \left|F(x+y)-F(x)-f(x)y-\frac{1}{2}f'(x)y^2\right|\lesssim|x|^\frac{6-N}{N-2}|y|^3+|y|^\frac{2N}{N-2},
         \end{equation}
   \begin{equation}\label{non4}
       \left|f(x+y+z)-f(x+y)-f(x+z)+f(x)\right|\lesssim|zy|\left(|x|^\frac{6-N}{N-2}+|y|^\frac{6-N}{N-2}+|z|^\frac{6-N}{N-2}\right).
   \end{equation}
   Moreover, for all $z_{1},\dots,z_{K}\in\RR$,
   \begin{equation}\label{non5}
       \left|f\left(\sum_{i=1}^Kz_{i}\right)-\sum_{i=1}^Kf(z_i)\right|\lesssim\sum_{i\neq j}|z_{i}|^\frac{4}{N-2}|z_{j}|.
   \end{equation}
     \end{lemma}
     \begin{proof}
         For the proofs of \eqref{non1}, \eqref{non2} and \eqref{non5}, we refer to \cite[Lemma 2.4]{K2026}, see also \cite[Section 3]{JM}, \cite[Lemma 2.5]{JZZ} and \cite[Lemma 2.3]{KM2025}. The estimate \eqref{non3} is precisely \cite[(A.3)]{J2018}. It remains to prove \eqref{non4}. By the fundamental theorem of calculus and \eqref{non1}, we have
         \begin{align*}
              &\left|f(x+y+z)-f(x+y)-f(x+z)+f(x)\right|\\
              =&\left|z\int_0^1\left(f'(x+y+sz)-f'(x+sz)\right)\ud s\right|\\
              \lesssim&\left|yz\right|\int_0^1\left(\left|x+sz\right|^\frac{6-N}{N-2}+\left|y\right|^\frac{6-N}{N-2}\right)\ud s\\
              \lesssim&\left|yz\right|\left(|x|^\frac{6-N}{N-2}+|y|^\frac{6-N}{N-2}+|z|^\frac{6-N}{N-2}\right).
         \end{align*}
     \end{proof}
     \section{Modulation and energy estimates}
   Throughout the remainder of the paper, we argue by contradiction and assume that $\vec{u}(t)$ is a radial pure $K$-bubble solution at $+\infty$, for some $K\geq 2$. We fix the signs $\iota_1,\dots,\iota_K$ and the continuous scales $\widehat \lambda_1(t),\dots,\widehat\lambda_{K}(t) $ given by Theorem \ref{soliton-resolution}, with $\iota_K=1$, so that $\mathbf d_{0}(t)\rightarrow 0$ as $t\rightarrow+\infty$, where $\mathbf d_{0}(t)$ is defined in \eqref{distance of initial data}.

\subsection{Modulation around the multi-bubble configurations}
   We now establish a modulation decomposition in which the bubble corresponding to $\widehat \lambda_K(t)$ is described by the stable manifold introduced in Section \ref{stable family}. 
     \begin{proposition}\label{Modulation}
         Let $\vec u(t)\in C([T_{0},\infty);\EE)$ be a radial solution of \eqref{NLW1} satisfying \eqref{vanish of initial distance}, with the signs and scales fixed above. For $T\geq T_0$ sufficiently large, there exist unique   modulation parameters $\lambda_1(t),\dots, \lambda_{K-1}(t),\mu(t)\in C^1((T,+\infty);(0,+\infty))$, $a(t)\in C^{1}((T,+\infty);\RR)$ satisfying
         \begin{equation*}
             0<\lambda_{1}(t)<\cdots<\lambda_{K-1}(t)<\mu(t),\quad |a(t)|<a_{*},
         \end{equation*}
         such that $\vec u(t)$ admits the decomposition
         \begin{equation}\label{decomposition}
             \begin{aligned}
&\vec u(t)=\vec U(t)+\vec g(t),\\
&\vec U(t)=\sum_{j<K}\iota_{j}\vec{W}_{\lambda_{j}(t)}+\vec U^{a(t)}_{\mu(t)},
             \end{aligned}
         \end{equation}
        and the parameters are chosen so that, for all $t>T$, the following orthogonality conditions hold:
        \begin{equation}\label{orthg}
            \left\langle\lambda_{j}^{-1}\mathcal Z_{\underline{\lambda_j}},g\right\rangle=0\ (j<K),\quad \left\langle\mu^{-1}\mathcal{Z}_{\underline{\mu}},h\right\rangle=0,\quad \left\langle\alpha^-_\mu,\vec h\right\rangle=0,
        \end{equation}
        where $\vec h(t):=\vec u(t)-\vec U^{a(t)}_{\mu(t)}$. We define the distance after modulation by
        \begin{equation}\label{d(t)}
            \mathbf d(t)^2:=\lVert\vec g(t)\rVert^2_\EE+\sum_{j<K}\left(\frac{\lambda_{j}(t)}{\lambda_{j+1}(t)}\right)^{\frac{N-2}{2}}, 
        \end{equation}
        where above we use the convention that $\lambda_K(t)=\mu(t)$. Moreover, for all $t>T$, we have
\begin{equation}\label{estimate for d a}
   \mathbf  d(t)+|a(t)|+\left(\frac{\mu(t)}{t}\right)^{\frac{N-2}{4}}\lesssim \mathbf d_{0}(t)\rightarrow 0\quad \text{as}\quad t\rightarrow+\infty,
\end{equation}
\begin{equation}\label{estimate for mu1}
    |\mu'(t)|+\sum_{j<K}|\lambda_j'(t)|\lesssim \mathbf d(t),
\end{equation}
\begin{equation}\label{estimate for a1}
    \left|\frac{\ud }{\ud t}a(t)+\frac{\nu}{\mu(t)}a(t)\right|\lesssim\frac{1}{\mu(t)}\left(|a(t)|\mathbf d(t)+\mathbf d(t)^2\right).
\end{equation}
     \end{proposition}
       \begin{remark}\label{implicit function theorem}
         We will use the following, less-standard version of the implicit function theorem in the proof of Proposition \ref{Modulation}.\\
         Let $X, Y, Z$ be Banach spaces and let $(x_0, y_0) \in X \times Y$, and $\delta_1, \delta_2 > 0$. Consider a mapping $G : B(x_0, \delta_1) \times B(y_0, \delta_2) \to Z$, continuous in $x$ and $C^1$ in $y$. Suppose that $G(x_0, y_0) = 0$ and $(D_y G)(x_0, y_0) =: L_0$ has bounded inverse $L_0^{-1}$. Suppose in addition that
\begin{align}\label{implicit function}
\|L_0 - D_y G(x, y)\|_{\mathcal{L}(Y,Z)} &\leq \frac{1}{3\|L_0^{-1}\|_{\mathcal{L}(Z,Y)}}, \\
\|G(x, y_0)\|_Z &\leq \frac{\delta_2}{3\|L_0^{-1}\|_{\mathcal{L}(Z,Y)}} \notag
\end{align}
for all $\|x - x_0\|_X \leq \delta_1$ and $\|y - y_0\|_Y \leq \delta_2$. Then there exists a continuous function $\varsigma : B(x_0, \delta_1) \to B(y_0, \delta_2)$ such that for all $x \in B(x_0, \delta_1)$, $y = \varsigma(x)$ is the unique solution of $G(x, y) = 0$ in $B(y_0, \delta_2)$.\\
This statement is proved in the same fashion as the usual implicit function theorem; see, e.g., \cite{CH}. The key point is that the bounds \eqref{implicit function} give uniform control on the size of the open set on which the Banach contraction mapping theorem can be applied.
     \end{remark}
     \begin{proof}
         \textbf{Step 1:}
        Fix $t_{0}>0$ sufficiently large and, for simplicity, we write $\widehat\lambda_j=\widehat\lambda_{j}(t_0)$ and $\lambda_j=\lambda_j(t_0)$. For $\lambda_k>0\ (1\leq k<K)$ and $\mu>0$, set
        \begin{equation*}
            \ell_{k}:=\log \lambda_{k}\ (1\leq k<K),\quad \ell_K:= \log \mu,\quad \widehat\ell_{k}:=\log\widehat\lambda_{k}\ (1\leq k\leq K),
        \end{equation*}
        and 
        \begin{equation*}
              y:=\left(\ell_1,\dots,\ell_K,a\right),\qquad y_{0}:=\left(\widehat\ell_1,\dots,\widehat\ell_K,0\right).
        \end{equation*}
        Next, define $\Phi:\EE\times \RR^{K}\times (-a_*,a_*)\rightarrow\RR^{K+1}$ by, 
        \begin{align} 
            &\Phi_{j}(\vec{v},y):=\left\langle\lambda_j^{-1}\mathcal{Z}_{\underline{\lambda_j}},v-\sum_{i<K}\iota_iW_{\lambda_i}-U^a_\mu\right\rangle,\ j<K,\notag\\
            &\Phi_{K}(\vec v,y):=\left\langle\mu^{-1}\mathcal{Z}_{\underline{\mu}},v-U^a_\mu\right\rangle,\\
            &\Phi_{K+1}(\vec v,y):=\left\langle\alpha^-_\mu,\vec v-\vec U^a_\mu\right\rangle.\notag
        \end{align}
        Let $\displaystyle\vec v_{0}:=\sum_{j=1}^{K}\iota_j\vec W_{\widehat\lambda_{j}}$ and define the $(K+1)\times (K+1)$ matrix $M_0$ by
        \begin{align*}
    &(M_{0})_{ij}:=\left\langle\widehat\lambda_i^{-1}\mathcal Z_{\underline{\widehat\lambda_i}},(\Lambda W)_{\widehat\lambda_j}\right\rangle,\quad 1\leq i,j\leq K,\\
    &(M_0)_{iK+1}:=\frac{1}{\nu}\left\langle\widehat\lambda_i^{-1}\mathcal{Z}_{\underline{\widehat\lambda_i}},\mathcal Y_{\widehat\lambda_K}\right\rangle,\quad 1\leq i\leq K,\\
    &(M_0)_{K+1j}:=\left\langle\alpha^-_{\widehat\lambda_{K}},\Lambda_\EE\vec W_{\widehat \lambda_{j}}\right\rangle,\quad 1\leq j\leq K,\\
    &(M_0)_{K+1K+1}:=1.
        \end{align*}
        By \eqref{interaction estimate 1}, for $t_{0}$ sufficiently large, $M_{0}$ is invertible and
        \begin{equation*}
            M_{0}={\rm{diag}}\left(\langle \mathcal{Z},\Lambda W\rangle,\dots,\langle\mathcal Z,\Lambda W\rangle,1\right)+O\left(\sum_{j<K}\left(\frac{\widehat\lambda_{j}}{\widehat\lambda_{j+1}}\right)^\frac{N-2}{2}\right),\quad \left\lVert M_{0}^{-1}\right\rVert\lesssim 1.
        \end{equation*}
        Let $(c_1,\dots,c_{K+1})^{T}=M^{-1}_0\Phi(\vec v_0,y_0)$ and set
        \begin{equation*}
            x_{0}:=\vec v_0-\sum_{j=1}^Kc_{j}\Lambda_\EE\vec W_{\widehat \lambda_{j}}-c_{K+1}\mathcal{Y}^-_{\widehat\lambda_{K}}.
        \end{equation*}
        By the definition of  $x_{0}$, we have 
        \[\Phi(x_{0},y_{0})=\Phi(\vec v_{0},y_{0})-M_0(c_1,\dots,c_{K+1})^{T}=0.\]
        Moreover,  \eqref{distance of initial data} and \eqref{interaction estimate 1} imply
        \begin{align}\label{ut0 x0}
            \left\lVert\vec u(t_{0})-x_{0}\right\rVert_\EE&\lesssim\left\lVert\vec u(t_{0})-\vec v_{0}\right\rVert_\EE+|\Phi(\vec v_{0},y_{0})|\notag\\
            &\lesssim \mathbf d_{0}(t_0)+\sum_{i<K}\left(\frac{\widehat\lambda_i}{\widehat\lambda_K}\right)^\frac{N-2}{2}\lesssim \mathbf d_{0}(t_0).
        \end{align}
        Using $\langle\mathcal Z,\mathcal Y\rangle=\langle\mathcal Y,\Lambda W\rangle=0$ and \eqref{interaction estimate 1}, we obtain
        \begin{equation}
            L_0:=D_{y}\Phi(x_{0},y_0)={\rm{diag}}\left(\iota_1 \langle\mathcal Z,\Lambda W\rangle,\dots, \iota_{K-1}\langle\mathcal{Z},\Lambda W\rangle,\langle\mathcal{Z},\Lambda W\rangle,-1\right)+O(\mathbf d_{0}(t_0)).
        \end{equation}
        Hence, for $t_{0}$ sufficiently large, $L_{0}$ is invertible and $\left\lVert L_{0}^{-1}\right\rVert\simeq 1$.  By \eqref{Ua 4}, \eqref{Ua 5} and the mean value theorem,
        \begin{equation*}
            \lVert D_y\Phi(\vec v,y)-L_{0}\rVert\lesssim\lVert\vec v-x_{0}\rVert_\EE+|y-y_{0}|,\quad |\Phi(\vec v,y_{0})|\lesssim\lVert\vec v-x_{0}\rVert_\EE.
        \end{equation*}
        with constants depending only on $K$, uniformly for $t_{0}$ sufficiently large. 
      Now, we choose $\delta_2>0$ sufficiently small and then $\delta_{1}>0$ sufficiently small relative to $\delta_{2}$, so that the hypotheses of Remark \ref{implicit function theorem} are satisfied on $B_\EE(x_{0},\delta_1)\times B_{\RR^{K+1}}(y_{0},\delta_2)$. By \eqref{vanish of initial distance} and \eqref{ut0 x0}, $\vec u(t_0)\in B_\EE(x_0,\delta_1)$ for $t_0$ sufficiently large. Thus the implicit function theorem yields a  unique $y\in B_{\RR^{K+1}}(y_0,\delta_2)$ satisfying $\Phi(\vec u(t_0),y)=0$. Using the mean value theorem once more and the uniform invertibility of $L_0$, we obtain
        \begin{equation*}
            |y-y_{0}|\lesssim \mathbf d_0(t_0).
        \end{equation*}
        Consequently, 
        \begin{equation*}
            \lVert\vec g(t_0)\rVert_\EE+\sum_{j<K}\left|\log\frac{\lambda_j(t_0)}{\widehat\lambda_{j}(t_0)}\right|+\left|\log \frac{\mu(t_{0})}{\widehat\lambda_{K}(t_0)}\right|+|a(t_{0})|\lesssim \mathbf d_{0}(t_{0}),
        \end{equation*}
        which implies \eqref{estimate for d a}. Uniqueness among all modulation parameters satisfying \eqref{decomposition}-\eqref{estimate for d a} follows from Lemma \ref{uniqueness}. The $C^1$ regularity of the modulation parameters can be obtained by the same method as in \cite[Remark 3.13]{JL2018}, and we therefore omit the details here.

        \textbf{Step 2:} From \eqref{decomposition} and \eqref{rescaled stable manifold}, we obtain the following differential equation for $\vec h(t)$:
        \begin{equation}\label{equation for vec h}
            \partial_t \vec h=J\circ[\mathrm{D}E(\vec U^a_\mu+\vec h)-\mathrm{D}E(\vec U^a_\mu)]+\frac{\mu'}{\mu}\Lambda_\EE \vec U^a_{\mu}-\left(a'+\frac{\nu}{\mu}a\right)\partial_a\vec{U}^a_{\mu}.
        \end{equation}
        Differentiating the second and third orthogonality conditions in \eqref{orthg}, we have
        \begin{equation}
            \begin{pmatrix}
                M_{KK} & M_{KK+1}\\
                M_{K+1K}& M_{K+1K+1}
            \end{pmatrix}\begin{pmatrix}
                \mu'\\
                \mu a'+\nu a
            \end{pmatrix}=-\begin{pmatrix}
                \langle\mathcal{ Z}_{\underline{\mu}},\dot{g}\rangle\\
                \mu\langle\alpha^-_\mu,J\circ{[\mathrm{D}E(\vec U^a_\mu+\vec h)-\mathrm{D}E(\vec U^a_\mu)]}\rangle
            \end{pmatrix}
        \end{equation}
        where
        \begin{align*}
            &M_{KK}:=-\left\langle\frac{1}{\mu}\left(\Lambda_{-1}\mathcal{Z}\right)_{\underline{\mu}},h\right\rangle+\left\langle\frac{1}{\mu}\mathcal{Z_{\underline{\mu}}},\Lambda U^a_\mu\right\rangle,\\
            &M_{KK+1}:=-\left\langle\frac{1}{\mu}\mathcal{Z}_{\underline{\mu}},\partial_a U^a_\mu\right\rangle,\\
            &M_{K+1K}:=-\left\langle\Lambda_{\EE^*}\alpha^-_\mu,\vec h\right\rangle+\left\langle\alpha^-_\mu,\Lambda_\EE \vec U^a_\mu\right\rangle,\\
            &M_{K+1K+1}:=-\left\langle\alpha^-_\mu,\partial_a\vec{U}^a_\mu\right\rangle.
        \end{align*}
        By Proposition \ref{construction of stable manifold}, Lemma \ref{properties of Ua} and \eqref{interaction estimate 1},
        \begin{align*}
            &M_{KK}=\langle\mathcal{Z},\Lambda W\rangle+O\left(|a|+\lVert\vec g\rVert_\EE+\sum_{i<K}\left(\frac{\lambda_i}{\mu}\right)^\frac{N-2}{2}\right),\\
            &M_{KK+1}=O(|a|),\\
            &M_{K+1K}=O\left(|a|+\lVert\vec g\rVert_\EE+\sum_{i<K}\left(\frac{\lambda_i}{\mu}\right)^\frac{N-2}{2}\right),\\
            &M_{K+1K+1}=-1+O(|a|).
        \end{align*}
        Hence, for $t$ sufficiently large, $\left|\mathrm{det}\begin{pmatrix}
                M_{KK} & M_{KK+1}\\
                M_{K+1K}& M_{K+1K+1}
            \end{pmatrix}\right|\gtrsim 1$ and we obtain
            \begin{align}\label{inverting modulation}
|\mu'|\lesssim|M_{K+1K+1}|\cdot|\langle\mathcal{Z}_{\underline{\mu}},\dot{g}\rangle|+|M_{KK+1}|\cdot|\mu\langle\alpha^-_\mu,J\circ{[\mathrm{D}E(\vec U^a_\mu+\vec h)-\mathrm{D}E(\vec U^a_\mu)]}\rangle|,\notag\\
\left|a+\frac{\mu a'}{\nu}\right|\lesssim|M_{K+1K}|\cdot|\langle\mathcal{ Z}_{\underline{\mu}},\dot{g}\rangle|+|M_{KK}|\cdot|\mu\langle\alpha^-_\mu,J\circ{[\mathrm{D}E(\vec U^a_\mu+\vec h)-\mathrm{D}E(\vec U^a_\mu)]}\rangle|.
            \end{align}
            We will check that
            \begin{equation}\label{right term of modulation}
                |\mu\langle\alpha^-_\mu,J\circ{[\mathrm{D}E(\vec U^a_\mu+\vec h)-\mathrm{D}E(\vec U^a_\mu)]}\rangle|\lesssim\lVert\vec g\rVert^2_\EE+\sum_{i<K}\left(\frac{\lambda_i}{\mu}\right)^\frac{N-2}{2}+|a|\lVert\vec g\rVert_\EE.
            \end{equation}
             Using the fact that $\langle \alpha^{-}_{\mu},J\circ{\rm{D}}^{2}E(\vec{W}_{\mu})\vec{h}\rangle=-\frac{\nu}{\mu}\langle\alpha^{-}_{\mu},\vec{h}\rangle=0$, it suffices to show that
      \begin{equation}\label{right term estimate of modulation}
          \left|\left\langle\mathcal{Y}_\mu,f(U^a_\mu+h)-f(U^a_\mu)-f'(W_\mu)h\right\rangle\right|\lesssim\lVert\vec g\rVert^2_\EE+\sum_{i<K}\left(\frac{\lambda_i}{\mu}\right)^\frac{N-2}{2}+|a|\lVert\vec g\rVert_\EE.
      \end{equation}
      To prove \eqref{right term estimate of modulation}, we decompose the inner product as follows:
      \begin{align*}
         &\left\langle\mathcal{Y}_\mu,f(U^a_\mu+h)-f(U^a_\mu)-f'(W_\mu)h\right\rangle\\
         =&\left\langle\mathcal{Y}_\mu,f(U+g)-f(U)-f'(U)g\right\rangle\\
         &+\left\langle\mathcal{Y}_\mu,\left[f'(U)-f'(U^a_\mu)\right]g\right\rangle\\
         &+\left\langle \mathcal Y_\mu,f(U)-f(U^a_{\mu})-f'(U^a_\mu)\sum_{i<K}\iota_i W_{\lambda_{i}}\right\rangle\\
         &+\left\langle\mathcal Y_\mu,\left[f'(U^a_\mu)-f'(W_\mu)\right]g\right\rangle\\
         &+\sum_{i<K}\iota_i\left\langle\mathcal Y_\mu,\left[f'(U^a_\mu)-f'(W_\mu)\right]W_{\lambda_i}\right\rangle.
      \end{align*}
      We then estimate the five terms on the right side respectively. For the first term, using \eqref{non2}, we have
      \begin{align*}
          \left|\left\langle\mathcal{Y}_\mu,f(U+g)-f(U)-f'(U)g\right\rangle\right|\lesssim\int\mathcal{Y}_\mu\left(|U|^\frac{6-N}{N-2}|g|^2+|g|^\frac{N+2}{N-2}\ud x\right)\lesssim \lVert\vec g\rVert^2_\EE.
      \end{align*}
      For the second term, by \eqref{non1} and \eqref{interaction estimate 2}, 
      \begin{align*}
          \left|\left\langle\mathcal{Y}_\mu,\left[f'(U)-f'(U^a_\mu)\right]g\right\rangle\right|&\lesssim \sum_{i<K}\int\left(\mathcal Y_\mu\left|U^a_\mu\right|^\frac{6-N}{N-2}W_{\lambda_i}+\mathcal{Y}_\mu W^\frac{4}{N-2}_{\lambda_i}\right)|g|\ud x\\
          &\lesssim\sum_{i<K}\left(\left\lVert\mathcal Y_\mu\left|U^a_\mu\right|^\frac{6-N}{N-2}W_{\lambda_i}\right\rVert_{L^\frac{2N}{N+2}}+\left\lVert\mathcal{Y}_\mu W^\frac{4}{N-2}_{\lambda_i}\right\rVert_{L^{\frac{2N}{N+2}}}\right)\lVert\vec g\rVert_{\EE}\\
          &\lesssim\left(\sum_{i<K}\left(\frac{\lambda_i}{\mu}\right)^\frac{N-2}{2}\right)\cdot\lVert\vec g\rVert_\EE.
      \end{align*}
      For the third term, from \eqref{non2} and \eqref{interaction estimate 3}, we obtain
      \begin{align*}
          &\left|\left\langle \mathcal Y_\mu,f(U)-f(U^a_{\mu})-f'(U^a_\mu)\sum_{i<K}\iota_i W_{\lambda_{i}}\right\rangle\right|\\
          \lesssim&\sum_{i<K}\int\left(\mathcal Y_{\mu}\left|U^a_\mu\right|^\frac{6-N}{N-2}W_{\lambda_i}^2+\mathcal{Y}_\mu W_{\lambda_i}^\frac{N+2}{N-2}\right)\ud x\lesssim \sum_{i<K}\left(\frac{\lambda_i}{\mu}\right)^\frac{N-2}{2}.
          \end{align*}
      For the fourth term, note that from \eqref{non1} and \eqref{Ua 4}, we have
      \begin{equation}\label{pointwise estimate for uaW}
          \left|f'(U^a_\mu)-f'(W_\mu)\right|\lesssim \frac{1}{\mu^2}|a|,
      \end{equation}
      hence,
      \begin{align*}
          \left|\left\langle\mathcal Y_\mu,\left[f'(U^a_\mu)-f'(W_\mu)\right]g\right\rangle\right|\lesssim\frac{1}{\mu^2}|a|\left\lVert\mathcal Y_\mu\right\rVert_{\frac{2N}{N+2}}\lVert\vec g\rVert_{\EE}\lesssim|a|\lVert\vec g\rVert_\EE.
      \end{align*}
      For the last term, using \eqref{pointwise estimate for uaW} and \eqref{interaction estimate 1},
      \begin{align*}
          \left|\sum_{i<K}\iota_i\left\langle\mathcal Y_\mu,\left[f'(U^a_\mu)-f'(W_\mu)\right]W_{\lambda_i}\right\rangle\right|\lesssim \frac{1}{\mu^2}|a|\sum_{i<K}\langle\mathcal{Y}_\mu,W_{\lambda_{i}}\rangle\lesssim|a|\sum_{i<K}\left(\frac{\lambda_i}{\mu}\right)^{\frac{N-2}{2}}.
      \end{align*}
      Combining these estimates gives \eqref{right term estimate of modulation}. Then, injecting \eqref{right term of modulation} into  \eqref{inverting modulation}, we obtain
      \begin{equation}\label{estimate for mu}
          |\mu'(t)|\lesssim\lVert\vec g(t)\rVert_\EE+\sum_{i<K}\left(\frac{\lambda_i(t)}{\mu(t)}\right)^\frac{N-2}{2}\lesssim \mathbf d(t),
      \end{equation}
      \begin{align}\label{estimate for a}
          \left|a'(t)+\frac{\nu}{\mu(t)}a(t)\right|&\lesssim\frac{1}{\mu(t)}\left(|a(t)|\cdot\lVert\vec g(t)\rVert_\EE+\lVert\vec g(t)\rVert^2_{\EE}+\sum_{i<K}\left(\frac{\lambda_i(t)}{\mu(t)}\right)^{\frac{N-2}{2}}\right)\notag\\
          &\lesssim\frac{1}{\mu(t)}\left(|a(t)|\mathbf d(t)+\mathbf d(t)^2\right).
      \end{align}
      \textbf{Step 3:} From \eqref{equation for vec h}, we also obtain the  equation for the reminder term $\vec g$:
      \begin{equation}\label{equation for vec g}
          \partial_t \vec g=J\circ{\left[\mathrm{D}E(\vec U+\vec g)-\mathrm{D}E(\vec U^a_\mu)\right]}+\sum_{i<K}\iota_i\frac{\lambda'_i}{\lambda_i}\Lambda_\EE\vec W_{\lambda_i}+\frac{\mu'}{\mu}\Lambda_\EE \vec U^a_{\mu}-\left(a'+\frac{\nu}{\mu}a\right)\partial_a\vec{U}^a_{\mu}
      \end{equation}
      The first component reads:
      \begin{equation}
          \partial_t g=\dot{g}+\sum_{i<K}\iota_i\lambda'_i(\Lambda W)_{\underline{\lambda_i}}+\frac{\mu'}{\mu}\Lambda U^a_{\mu}-\left(a'+\frac{\nu}{\mu}a\right)\partial_aU^a_\mu,
      \end{equation}
      hence differentiating in time the first orthogonality condition in \eqref{orthg} and rearranging, we get
      \begin{equation}
          \sum_{i<K}M_{ji}\lambda_{i}'=-\left\langle\mathcal{Z}_{\underline{\lambda_j}},\dot{g}\right\rangle-\frac{\mu'}{\mu}\left\langle\mathcal{Z}_{\underline{\lambda_j}},\Lambda U^a_\mu\right\rangle+\left(a'+\frac{\nu}{\mu}a\right)\left\langle\mathcal{Z}_{\underline{\lambda_j}},\partial_a U^a_\mu\right\rangle,
      \end{equation}
      where 
      \begin{equation*}
M_{ji}:=\iota_i\left\langle\mathcal{Z}_{\underline{\lambda_{j}}},(\Lambda W)_{\underline{\lambda_{i}}}\right\rangle-\delta_{ij}\left\langle\frac{1}{\lambda_{j}}(\Lambda_{-1}\mathcal{Z})_{\underline{\lambda_{j}}},g\right\rangle\qquad (1\leq i,j<K).
      \end{equation*}
      By Proposition \ref{construction of stable manifold}, Lemma \ref{properties of Ua} and \eqref{interaction estimate 1} again,
      \begin{equation*}
          M_{jj}=\iota_{j}\langle\mathcal{Z},\Lambda W\rangle+O(\lVert\vec g\rVert_\EE),
      \end{equation*}
      \begin{equation*}
		|M_{ji}|\lesssim\left\{\begin{aligned}
      &\left(\frac{\lambda_i}{\lambda_j}\right)^\frac{N-4}{2}, i<j,\\
      &\left(\frac{\lambda_j}{\lambda_i}\right)^\frac{N}{2},\ i>j,
		\end{aligned}\right.
      \end{equation*}
      \begin{equation*}
          \frac{1}{\mu}\left(\left|\left\langle\mathcal{Z}_{\underline{\lambda_j}},\Lambda U^a_\mu\right\rangle\right|+\left|\left\langle\mathcal{Z}_{\underline{\lambda_j}},\partial_a U^a_\mu\right\rangle\right|\right)\lesssim\left(\frac{\lambda_j}{\mu}\right)^\frac{N}{2}
      \end{equation*}
      Hence, for $t$ sufficiently large, the matrix $M:=(M_{ij})_{1\leq i,j<K}$ is invertible, with $\lVert M^{-1}\rVert\lesssim 1$. Combining this with \eqref{estimate for mu} and \eqref{estimate for a}, we obtain
      \begin{equation*}
          \sum_{j<K}|\lambda_{j}'(t)|\lesssim \mathbf d(t).
      \end{equation*}
      This completes the proof.
      \end{proof}
     
     \subsection{Energy expansion}
     In this subsection, using energy conservation, we derive additional estimates for the modulation parameters and the remainder term $\vec g(t)$. First,  for $j<K$ we define the unstable/stable components of $\vec g(t)$ by
     \begin{equation*}
         a_j^{\pm}(t):=\left\langle\alpha^\pm_{\lambda_j(t)}, \vec g(t)\right\rangle,
     \end{equation*}
     and the modified stable/unstable components,
     \begin{equation}\label{modified stable and unstable}
     \tilde{a}^\pm_{j}(t):=\left\langle\alpha^\pm_{\lambda_j(t)},\vec g(t)+\sum_{i<j}\iota_i\vec W_{\lambda_i(t)}\right\rangle,\quad  b(t):=\left\langle\beta^{a(t)}_{\mu(t)},\vec h(t)\right\rangle.
     \end{equation}
     By Lemma \ref{properties of Ua}, \eqref{interaction estimate 1} and \eqref{d(t)}, we get
     \begin{equation}\label{distance between a and tilde a}
         |a_{j}^\pm(t)|\lesssim \lVert\vec g(t)\rVert_\EE\lesssim \mathbf d(t),\quad |\tilde{a}^\pm_j(t)-a^\pm_{j}(t)|\lesssim\sum_{i<j}\left(\frac{\lambda_i(t)}{\lambda_{j}(t)}\right)^\frac{N-2}{2}\lesssim \mathbf d(t)^2,
     \end{equation}
     \begin{equation}
         |b(t)|\lesssim\lVert\vec g(t)\rVert_{\EE}+\left(\frac{\lambda_{K-1}(t)}{\mu(t)}\right)^\frac{N-2}{2}\lesssim \mathbf d(t).
     \end{equation}
     First, for the remainder term $\vec g(t)$ as in Proposition \ref{Modulation}, we have the coercivity result:
     \begin{lemma}
         Under the hypotheses of Proposition \ref{Modulation},  there exist some fixed constants $c>0$ and $C>0$, such that for all sufficiently large $t$, there holds
         \begin{align}\label{coer estimate for g}
    \frac{1}{2}\left\langle\mathrm{D^2}E(\vec U(t))\vec g(t),\vec g(t)\right\rangle\geq& c\lVert\vec g(t)\rVert^2_\EE\notag\\
    &-C\cdot\left(\sum_{j<K}\left((\tilde{a}_{j}^-(t))^2+(\tilde{a}_{j}^+(t))^2\right)+b(t)^2\right)+o(\mathbf d(t)^2).
\end{align}
     \end{lemma}
     \begin{proof}
         Set 
\[
\vec g_{\perp}=\vec g-\sum_{j=1}^{K}c_{j}\left(\Lambda_\EE\vec W\right)_{\lambda_j},
\]
where the constants $c_j\ (1\leq j\leq K)$ are chosen so that
\[
\left\langle\frac{1}{\lambda_j}\mathcal{Z}_{\underline{\lambda_j}}, g_\perp\right\rangle=0,\quad \text{for all}\ 1\leq j\leq K,
\]
which is equivalent  to 
\[
\sum_{i=1}^Kc_i\left\langle\frac{1}{\lambda_j}\mathcal{Z}_{\underline{\lambda_j}},(\Lambda W)_{\lambda_i}\right\rangle=\left\langle\frac{1}{\lambda_j}\mathcal Z_{\underline{\lambda_j}},g\right\rangle,\quad \text{for all }\ 1\leq j\leq K.
\]
By the orthogonality conditions \eqref{orthg}, the right side vanishes when $j<K$ and for $j=K$, we have
\[
\left\langle\frac{1}{\mu}\mathcal{Z}_{\underline{\mu}}, g\right\rangle=-\sum_{i=1}^{K-1}\iota_i\left\langle\frac{1}{\mu}\mathcal{Z}_{\underline{\mu}},W_{\lambda_i}\right\rangle.
\]
Hence, from \eqref{interaction estimate 1}, we obtain
\begin{equation*}
    \sum_{j=1}^K\left|c_{j}\right|\lesssim\sum_{i<K}\left(\frac{\lambda_i}{\mu}\right)^\frac{N-2}{2}\lesssim \mathbf d^2,
\end{equation*}
which in turn gives 
\begin{equation}\label{distance between g and gperp}
    \left\lVert\vec g_\perp(t)-\vec g(t)\right\rVert_\EE\lesssim \mathbf d(t)^2.
\end{equation}
Using the coercivity estimate \eqref{per coer estimate}, we obtain
\begin{align}\label{coer estimate for perp}
    \frac{1}{2}\left\langle\mathrm{D}^2E\left(\vec U\right)\vec g_{\perp},\vec g_{\perp}\right\rangle+2\sum_{j=1}^K\left(\left\langle\alpha^-_{\lambda_{j}},\vec g_\perp\right\rangle^2+\left\langle\alpha^+_{\lambda_j},\vec g_\perp\right\rangle^2\right)\geq c_{0}\left\lVert\vec g_\perp\right\rVert^2_\EE.
\end{align}
For  $j<K$, from \eqref{distance between a and tilde a} and \eqref{distance between g and gperp},
\begin{equation*}
    \left|\left\langle\alpha^{\pm}_{\lambda_j},\vec g_\perp\right\rangle\right|\lesssim \left|\tilde{a}_{j}^\pm\right|+\mathbf d^2.
\end{equation*}
For $j=K$, by the orthogonal condition \eqref{orthg},
\begin{equation*}
    \left|\left\langle\alpha_{\mu}^-,\vec g_\perp\right\rangle\right|\leq \left|\left\langle\alpha_\mu^-,\vec g-\vec g_{\perp}\right\rangle\right|+\sum_{j<K}\left|\left\langle\alpha^-_\mu,\vec W_{\lambda_j}\right\rangle\right|\lesssim \mathbf d^2,
\end{equation*}
Moreover, using $\lVert \beta^a_{\mu}-\alpha^+_{\mu}\rVert_{\EE^*}\lesssim |a|$ and  the definition of $b(t)$ (see \eqref{modified stable and unstable}), we have
\begin{align*}
    \left|\left\langle\alpha^+_{\mu},\vec g^\perp\right\rangle\right|&\leq |b|+\sum_{j<K}\left|\left\langle\beta_\mu^a,\vec W_{\lambda_j}\right\rangle\right|+\left|\left\langle\alpha^+_\mu-\beta^a_{\mu},\vec g\right\rangle\right|+\left|\left\langle\alpha^+_\mu,\vec g-\vec g_\perp\right\rangle\right|\\
    &\lesssim|b|+|a|\cdot\lVert\vec g\rVert_\EE+ \mathbf d^2.
\end{align*}
Finally, \eqref{distance between g and gperp} and the uniform boundedness of $\mathrm{D}^2E(\vec U)$ give
\begin{align*}
    \left|\left\langle\mathrm{D}^2E\left(\vec U\right)\vec g_{\perp},\vec g_{\perp}\right\rangle-   \left\langle\mathrm{D}^2E\left(\vec U\right)\vec g,\vec g\right\rangle\right|\lesssim   \left(\left\lVert\vec g\right\rVert_\EE+\left\lVert\vec g_\perp\right\rVert_\EE\right)\left\lVert\vec g_\perp-\vec g\right\rVert_\EE\ll \mathbf d^2.
\end{align*}
Since $\lVert\vec g_\perp\rVert^2_\EE=\lVert\vec g\rVert^2_\EE+o(\mathbf d^2)$ and $a(t)\rightarrow0$, combining the above estimates with \eqref{coer estimate for perp} completes the proof.
     \end{proof}
     Then by expanding the energy, we have the following estimates:
     \begin{proposition}[Energy estimates]
         Under the hypotheses of Proposition \ref{Modulation},  for some fixed constant $C_E>0$ and all sufficiently large $t$, there holds
         \begin{equation}\label{refined estimate for d}
             \mathbf d(t)^2\leq C_E\left[\sum_{j\in\mathcal S}\left(\frac{\lambda_{j}(t)}{\lambda_{j+1}(t)}\right)^{\frac{N-2}{2}}+\sum_{j<K}\left((\tilde{a}_{j}^-(t))^2+(\tilde{a}_{j}^+(t))^2\right)+b^2(t)+|a(t)b(t)|\right].
         \end{equation}
         where $\mathcal S:=\{j\in\{1,\dots,K-1\}:\iota_{j}=\iota_{j+1}\}$. 
      \end{proposition}
    \begin{proof}
    Recall from \eqref{decomposition},
    \begin{equation*}
        \vec u(t)=\vec U(t)+\vec g(t).
    \end{equation*}
    We then expand the energy as follows:
    \begin{equation}\label{expand Energy}
        E(\vec u(t))=E(\vec U(t))+\left\langle\mathrm{D}E(\vec U(t)),\vec g(t)\right\rangle+\frac{1}{2}\left\langle\mathrm{D}^2E(\vec U(t))\vec g(t),\vec g(t)\right\rangle+O\left(\lVert\vec g(t)\rVert^3_\EE\right).
    \end{equation}
    We first claim that
    \begin{equation}\label{expansion for the main term}
        E(\vec U(t))=KE(W)-\kappa_{N}\sum_{j<K}\iota_j\iota_{j+1}\left(\frac{\lambda_j(t)}{\lambda_{j+1}(t)}\right)^\frac{N-2}{2}+o(\mathbf d(t)^2).
    \end{equation}
    Using Proposition \ref{construction of stable manifold} and \eqref{Ua 2}, we have
    \begin{align}
        E(\vec U(t))=&E\left(\vec W_{\mu(t)}+\sum_{j<K}\iota_{j}\vec W_{\lambda_{j}(t)}\right)+\int_{0}^a\frac{\ud }{\ud s}E\left(\vec U^s_{\mu(t)}+\sum_{j<K}\iota_j\vec W_{\lambda_j(t)}\right)\ud s\notag\\
        =&E\left(\vec W_{\mu(t)}+\sum_{j<K}\iota_{j}\vec W_{\lambda_{j}(t)}\right)\notag\\
        &+\int_{0}^a\left\langle\mathrm{D}E\left(\vec U^s_{\mu(t)}+\sum_{j<K}\iota_j\vec W_{\lambda_{j}(t)}\right)-\mathrm{D}E\left(\vec U^s_{\mu(t)}\right),\partial_{s}\vec U^s_{\mu(t)}\right\rangle\ud s
    \end{align}
    For the first term, from Lemma \ref{energy for K-bubble} and \eqref{estimate for d a}, we have
    \begin{align}\label{energy expansion for bubbles}
        &E\left(\vec W_{\mu(t)}+\sum_{j<K}\iota_{j}\vec W_{\lambda_{j}(t)}\right)\notag\\
        =&KE(W)-\kappa_{N}\sum_{j<K}\iota_j\iota_{j+1}\left(\frac{\lambda_j(t)}{\lambda_{j+1}(t)}\right)^\frac{N-2}{2}+o\left(\sum_{j<K}\left(\frac{\lambda_{j}(t)}{\lambda_{j+1}(t)}\right)^\frac{N-2}{2}\right)\notag\\
        =&KE(W)-\kappa_{N}\sum_{j<K}\iota_j\iota_{j+1}\left(\frac{\lambda_j(t)}{\lambda_{j+1}(t)}\right)^\frac{N-2}{2}+o\left(d(t)^2\right).
    \end{align}
    For the second term, note for $t$ sufficiently large, for all $|s|\leq |a|$, $\left\lVert\partial_s \vec U^s_{\mu(t)} \right\rVert_\EE$ is uniformly bounded. Hence,
 \begin{align}\label{nonlinear}
     &\left|\int_{0}^a\left\langle\mathrm{D}E\left(\vec U^s_{\mu(t)}+\sum_{j<K}\iota_j\vec W_{\lambda_{j}(t)}\right)-\mathrm{D}E\left(\vec U^s_{\mu(t)}\right),\partial_{s}\vec U^s_{\mu(t)}\right\rangle\ud s\right|\notag\\
     \lesssim&\left|\int_0^a \left\lVert\mathrm{D}E\left(\vec U^s_{\mu(t)}+\sum_{j<K}\iota_j\vec W_{\lambda_{j}(t)}\right)-\mathrm{D}E\left(\vec U^s_{\mu(t)}\right)\right\rVert_{\EE^*}\ud s\right|
 \end{align}
 We will check that
 \begin{equation}\label{nonlinear estimate}
     \left\lVert\mathrm{D}E\left(\vec U^s_{\mu(t)}+\sum_{j<K}\iota_j\vec W_{\lambda_{j}(t)}\right)-\mathrm{D}E\left(\vec U^s_{\mu(t)}\right)\right\rVert_{\EE^*}\lesssim\sum_{j<K}\left(\frac{\lambda_{j}(t)}{\lambda_{j+1}(t)}\right)^\frac{N-2}{2}.
 \end{equation}
 By the definition and the fact that $\Delta(\iota_j W_{\lambda_j})+f\left(\iota_{j}W_{\lambda_j}\right)=0$, it suffices to show that
 \begin{equation}\label{interaction estimate}
     \left\lVert\sum_{j<K}f\left(\iota_{j}W_{\lambda_{j}(t)}\right)+f\left(U^s_{\mu(t)}\right)-f\left(U^s_{\mu(t)}+\sum_{j<K}\iota_{j}W_{\lambda_j(t)}\right)\right\rVert_{L^\frac{2N}{N+2}}\lesssim\sum_{j<K}\left(\frac{\lambda_j(t)}{\lambda_{j+1}(t)}\right)^\frac{N-2}{2}.
 \end{equation}
 Notice that from \eqref{Ua 4} $|U^s_\mu|\lesssim W_\mu$, and using \eqref{non5}, we have
 \begin{equation*}
\left|\sum_{j<K}f\left(\iota_{j}W_{\lambda_{j}}\right)+f\left(U^s_{\mu}\right)-f\left(U^s_{\mu}+\sum_{j<K}\iota_{j}W_{\lambda_j(t)}\right)\right|\lesssim\sum_{1\leq i<j\leq K}\left(W_{\lambda_i}^\frac{4}{N-2}W_{\lambda_{j}}+W_{\lambda_i}W_{\lambda_j}^\frac{4}{N-2}\right),
 \end{equation*}
 which together with \eqref{interaction estimate 2} gives that
 \begin{align*}
      &\left\lVert\sum_{j<K}f\left(\iota_{j}W_{\lambda_{j}(t)}\right)+f\left(U^s_{\mu(t)}\right)-f\left(U^s_{\mu(t)}+\sum_{j<K}\iota_{j}W_{\lambda_j(t)}\right)\right\rVert_{L^\frac{2N}{N+2}}\\
      \lesssim&\sum_{1\leq i<j\leq K}\left(\left\lVert W_{\lambda_i(t)}^\frac{4}{N-2}W_{\lambda_{j}(t)}\right\rVert_{L^\frac{2N}{N+2}}+\left\lVert W_{\lambda_i(t)}W_{\lambda_{j}(t)}^\frac{4}{N-2}\right\rVert_{L^\frac{2N}{N+2}}\right)\lesssim\sum_{j<K}\left(\frac{\lambda_j(t)}{\lambda_{j+1}(t)}\right)^\frac{N-2}{2},
 \end{align*}
 and \eqref{nonlinear estimate} follows. Then injecting \eqref{nonlinear estimate} into \eqref{nonlinear}, we obtain
 \begin{align}\label{nonlinear 1}
     &\left|\int_{0}^a\left\langle\mathrm{D}E\left(\vec U^s_{\mu(t)}+\sum_{j<K}\iota_j\vec W_{\lambda_{j}(t)}\right)-\mathrm{D}E\left(\vec U^s_{\mu(t)}\right),\partial_{s}\vec U^s_{\mu(t)}\right\rangle\ud s\right|\notag\\
     \lesssim& |a(t)|\cdot \sum_{j<K}\left(\frac{\lambda_{j}(t)}{\lambda_{j+1}(t)}\right)^\frac{N-2}{2}\lesssim |a(t)|\cdot \mathbf d(t)^2.
 \end{align}
 Combining \eqref{energy expansion for bubbles} and \eqref{nonlinear 1} yields
 \eqref{expansion for the main term}.\\
 Next, we show that
 \begin{equation}\label{the first order term}
     \left\langle\mathrm{D}E(\vec U(t)),\vec g(t)\right\rangle=-2a(t)b(t)+o(\mathbf d(t)^2).
 \end{equation}
 From \eqref{rescaled stable manifold} and \eqref{defintion of beta mu a},
 \begin{equation*}
     \mathrm{D}E\left(\vec U^a_\mu\right)=-2a\beta^a_\mu.
 \end{equation*}
  Then by the definition of $b(t)$ (see \eqref{modified stable and unstable}), 
 \begin{align}\label{expansion for the derviative term}
     \left\langle\mathrm{D}E(\vec{U}(t)),\vec g(t)\right\rangle
     =&-2a(t)b(t)\notag\\
     &+\left\langle\mathrm{D}E(\vec{U}(t))-\mathrm{D}E\left(\vec U^{a(t)}_{\mu(t)}\right),\vec g(t)\right\rangle\\
     &+2a(t)\left\langle\beta^{a(t)}_{\mu(t)},\sum_{j<K}\iota_j\vec W_{\lambda_j(t)}\right\rangle\notag
 \end{align}
 For the second line, using \eqref{nonlinear estimate}, we have
 \begin{align*}
     \left|\left\langle\mathrm{D}E(\vec{U}(t))-\mathrm{D}E\left(\vec U^{a(t)}_{\mu(t)}\right),\vec g(t)\right\rangle\right|&\lesssim\left\lVert\mathrm{D}E(\vec{U}(t))-\mathrm{D}E\left(\vec U^{a(t)}_{\mu(t)}\right)\right\rVert_{\EE^*}\left\lVert\vec g(t)\right\rVert_\EE\\
     &\lesssim \left\lVert\vec g(t)\right\rVert_\EE\cdot\sum_{j<K}\left(\frac{\lambda_j(t)}{\lambda_{j+1}(t)}\right)^\frac{N-2}{2}.
 \end{align*}
 For the third line, by \eqref{interaction estimate 1}, we obtain
 \begin{equation*}
     \left|2a(t)\left\langle\beta^{a(t)}_{\mu(t)},\sum_{j<K}\iota_j\vec W_{\lambda_j(t)}\right\rangle\right|\lesssim |a(t)|\cdot\sum_{j<K}\left(\frac{\lambda_{j}(t)}{\mu(t)}\right)^\frac{N-2}{2}.
 \end{equation*}
 Combining the above estimates yields \eqref{the first order term}.

 Substituting \eqref{expansion for the main term} and \eqref{the first order term} into the energy expansion \eqref{expand Energy}, we have
 \begin{align}\label{explict energy expandsion}
     E(\vec u(t))=&K E(W)-\kappa_N\sum_{j<K}\iota_j\iota_{j+1}\left(\frac{\lambda_{j}(t)}{\lambda_{j+1}(t)}\right)^\frac{N-2}{2}-2a(t)b(t)\notag\\
     &+\frac{1}{2}\left\langle\mathrm{D}^2E(\vec U(t))\vec g(t),\vec g(t)\right\rangle+o(\mathbf d(t)^2),
 \end{align}
 which together with \eqref{estimate for d a} and the conservation of energy gives that
\begin{equation*}
    E(\vec u(t))=KE(W).
\end{equation*}
Plugging this into \eqref{explict energy expandsion} and combining it with the coercivity estimate \eqref{coer estimate for g}, we obtain
\begin{align*}
    KE(W)\geq& KE(W)-\kappa_N\sum_{j<K}\iota_j\iota_{j+1}\left(\frac{\lambda_j(t)}{\lambda_{j+1}(t)}\right)^\frac{N-2}{2}-2a(t)b(t)\\
    &+c\lVert\vec g(t)\rVert^2_\EE
    -C\cdot\left(\sum_{j<K}\left((\tilde{a}_{j}^-(t))^2+(\tilde{a}_{j}^+(t))^2\right)+b(t)^2\right)+o(\mathbf d(t)^2).
\end{align*}
This yields \eqref{refined estimate for d} for $t$ sufficiently large.
    \end{proof}
      \subsection{Estimates for the stable and unstable components} In this subsection, we analyze the modified stable/unstable components for each scale. 
  \begin{lemma}
      Under the hypotheses  of Proposition \ref{Modulation}, let $\tilde{a}^\pm_{j}(t)$ and $b(t)$ be defined by \eqref{modified stable and unstable}. Then, we have
      \begin{equation}\label{equation for b}
          \left|\frac{\ud }{\ud t}b(t)-\frac{\nu}{\mu(t)}b(t)\right|\lesssim\frac{\mathbf d(t)^2}{\mu(t)}.
      \end{equation}
      \begin{equation}\label{equation for tilde a}
          \left|\frac{\ud}{\ud t}\tilde{a}^\pm_j(t)\mp\frac{\nu}{\lambda_j(t)}\tilde{a}^\pm_j(t)\right|\lesssim\frac{\mathbf d(t)^2}{\lambda_{j}(t)},\qquad \forall j<K,
      \end{equation}
  \end{lemma}
  \begin{proof}
      \textbf{Step 1.} Directly from the definition of $b(t)$, we obtain
      \begin{equation}\label{dervative of b}
          \frac{\ud}{\ud t}b(t)=a'(t)\left\langle\partial_a\beta^{a(t)}_{\mu(t)},\vec h(t)\right\rangle+\frac{\mu'(t)}{\mu(t)}\left\langle\mu\partial_\mu\beta^{a(t)}_{\mu(t)},\vec h(t)\right\rangle+\left\langle\beta^{a(t)}_{\mu(t)},\partial_t \vec h(t)\right\rangle
      \end{equation}
      For the third term on the right side, from \eqref{equation for vec h}, we have
      \begin{align}\label{expansion for the third term}
          \left\langle\beta^a_\mu,\partial_t \vec h\right\rangle=&\frac{\mu'}{\mu}\left\langle\beta^a_\mu,\Lambda_\EE \vec U^a_\mu\right\rangle-\left(a'+\frac{\nu }{\mu}a\right)\left\langle\beta^a_{\mu},\partial_a\vec U^a_\mu\right\rangle\notag\\
          &+\left\langle\beta^a_\mu,J\circ{\mathrm{D^2 }E\left(\vec U^a_\mu\right)}\vec h\right\rangle\\
          &+\left\langle\beta^a_\mu,J\circ{\left[\mathrm{D}E\left(\vec h+\vec U^a_\mu\right)-\mathrm{D}E\left(\vec U^a_\mu\right)-\mathrm{D}^2E\left(\vec U^a_\mu\right)\vec h\right]}\right\rangle\notag
      \end{align}
      Then, from \eqref{Ua 2}, the term on the first line above vanishes. For the term on the second line above, using \eqref{Ua 3}, we have
      \begin{equation}\label{adjoint}
          \left\langle\beta^a_\mu,J\circ \mathrm{D}^2E\left(\vec U^a_\mu\right)\vec h\right\rangle=\left\langle\frac{\nu}{\mu}\beta^a_\mu+\frac{\nu}{\mu}a\partial_a\beta^a_\mu,\vec h\right\rangle=\frac{\nu}{\mu}b+\frac{\nu}{\mu}a\left\langle\partial _a\beta^a_\mu,\vec h\right\rangle
      \end{equation}
      Substituting \eqref{expansion for the third term} and \eqref{adjoint} into \eqref{dervative of b} gives
      \begin{align}\label{dervative of b expand}
          \frac{\ud }{\ud t}b-\frac{\nu}{\mu}b=&\frac{\mu'}{\mu}\left\langle\mu\partial_{\mu}\beta^a_\mu, \vec h\right\rangle+\left(a'+\frac{\nu}{\mu}a\right)\left\langle\partial_a\beta^a_{\mu},\vec h\right\rangle\notag\\
          &+\left\langle\beta^a_\mu,J\circ{\left[\mathrm{D}E\left(\vec h+\vec U^a_\mu\right)-\mathrm{D}E\left(\vec U^a_\mu\right)-\mathrm{D}^2E\left(\vec U^a_\mu\right)\vec h\right]}\right\rangle
      \end{align}
      For the first term on the right side of \eqref{dervative of b expand}, using \eqref{estimate for mu} and \eqref{interaction estimate 1}, we have
      \begin{align*}
      \left|\frac{\mu'}{\mu}\left\langle\mu\partial_{\mu}\beta^a_\mu, \vec h\right\rangle\right|&\leq\frac{|\mu'|}{\mu}\cdot\left(\left|\left\langle\mu\partial_\mu\beta^a_\mu,\vec g\right\rangle\right|+\sum_{j<K}\left|\left\langle\mu\partial_\mu\beta^a_\mu,\vec W_{\lambda_j}\right\rangle\right|\right)\\
      &\lesssim\frac{\mathbf d}{\mu}\cdot\left(\lVert\vec g\rVert_\EE+\sum_{j<K}\left(\frac{\lambda_j}{\mu}\right)^\frac{N-2}{2}\right)\lesssim\frac{\mathbf d^2}{\mu}.
      \end{align*}
      For the second term, from \eqref{estimate for a}, we get
      \begin{equation*}
          \left|\left(a'+\frac{\nu}{\mu}a\right)\left\langle\partial_a\beta^a_{\mu},\vec h\right\rangle\right|\lesssim\frac{1}{\mu}(|a|\mathbf d+\mathbf d^2)\cdot\left(\lVert\vec g\rVert_\EE+\sum_{j<K}\left(\frac{\lambda_j}{\mu}\right)^\frac{N-2}{2}\right)\lesssim\frac{\mathbf d^2}{\mu}
      \end{equation*}
      For the third term, same computations as in the proof of \eqref{right term estimate of modulation} give
      \begin{align*}
          &\left|\left\langle\beta^a_\mu,J\circ{\left[\mathrm{D}E\left(\vec h+\vec U^a_\mu\right)-\mathrm{D}E\left(\vec U^a_\mu\right)-\mathrm{D}^2E\left(\vec U^a_\mu\right)\vec h\right]}\right\rangle\right|\\
          \lesssim& \frac{1}{\mu}\left(\lVert\vec g\rVert^2_\EE+\sum_{j<K}\left(\frac{\lambda_j}{\mu}\right)^\frac{N-2}{2}\right)\lesssim\frac{\mathbf d^2}{\mu}.
      \end{align*}
      Plugging the above estimates into \eqref{dervative of b expand} yields \eqref{equation for b}.

      \textbf{Step 2.} Next, we prove \eqref{equation for tilde a}. By \eqref{distance between a and tilde a}, it suffices to show that
      \begin{equation}
          \left|\frac{\ud}{\ud t}\tilde{a}^\pm_j(t)\mp\frac{\nu}{\lambda_j(t)}a^\pm_j(t)\right|\lesssim\frac{\mathbf d(t)^2}{\lambda_j(t)}
      \end{equation}
      We compute,
      \begin{equation}\label{dervative of tilde a}
          \frac{\ud }{\ud t}\tilde{a}^\pm_j=\frac{\lambda_j'}{\lambda_j}\left\langle\lambda_j\partial_{\lambda_j}\alpha^\pm_{\lambda_j},\vec g+\sum_{i<j}\iota_i \vec W_{\lambda_i}\right\rangle+\left\langle\alpha^\pm_{\lambda_j},\partial_t \vec g-\sum_{i<j}\iota_i\frac{\lambda_i'}{\lambda_i}\Lambda_\EE \vec W_{\lambda_i}\right\rangle
      \end{equation}
    For the first term on the right side, from \eqref{estimate for mu1} and \eqref{interaction estimate 1},
    \begin{equation*}
        \left|\frac{\lambda_j'}{\lambda_j}\left\langle\lambda_j\partial_{\lambda_j}\alpha^\pm_{\lambda_j},\vec g+\sum_{i<j}\iota_i \vec W_{\lambda_i}\right\rangle\right|\lesssim\frac{\mathbf d}{\lambda_j}\cdot\left(\lVert\vec g\rVert_\EE+\sum_{i<j}\left(\frac{\lambda_i}{\lambda_j}\right)^\frac{N-2}{2}\right)\lesssim\frac{\mathbf d^2}{\lambda_j}
    \end{equation*}
    We use \eqref{equation for vec g} to expand the second term,
    \begin{align*}
        \left\langle\alpha^\pm_{\lambda_j},\partial_t \vec g-\sum_{i<j}\iota_i\frac{\lambda_i'}{\lambda_i}\Lambda_\EE \vec W_{\lambda_i}\right\rangle=&\left\langle\alpha^\pm_{\lambda_j},J\circ{\mathrm{D}^2E\left(\vec W_{\lambda_j}\right)\vec g}\right\rangle\notag\\
        &+\frac{1}{2}\frac{\nu}{\lambda_j}\left\langle\mathcal Y_{\underline{\lambda_j}},\sum_{i\geq j}\iota_i\frac{\lambda_i'}{\lambda_i}(\Lambda W)_{\lambda_i}\right\rangle\notag\\
        &+\left\langle\alpha^\pm_{\lambda_j},\frac{\mu'}{\mu}\Lambda_\EE\left(\vec U^a_\mu-\vec W_{\mu}\right)-\left(a'+\frac{\nu}{\mu}a\right)\partial_a\vec U^a_\mu\right\rangle\notag\\
        &\pm\frac{1}{2}\left\langle\mathcal{Y}_{\underline{\lambda_j}},f(U)-f(U^a_\mu)-\sum_{i<K}\iota_i f(W_{\lambda_i})\right\rangle\notag\\
        &\pm\frac{1}{2}\left\langle\mathcal Y_{\underline{\lambda_j}},\left(f'(U)-f'(W_{\lambda_j})\right)g\right\rangle\notag\\ 
        &\pm\frac{1}{2}\left\langle\mathcal{Y}_{\underline{\lambda_j}},f(U+g)-f(U)-f'(U)g\right\rangle
    \end{align*}
    By \eqref{negative inner}, the first term on the right gives the leading order,
    \begin{equation*}
        \left\langle\alpha^\pm_{\lambda_j},J\circ{\mathrm{D}^2E\left(\vec W_{\lambda_j}\right)\vec g} \right\rangle=\pm \frac{\nu}{\lambda_j}a^\pm_j
    \end{equation*}
    For the second term, from \eqref{estimate for mu1}, \eqref{interaction estimate 1} and using the fact $\langle \mathcal Y,\Lambda W\rangle=0$, we have
    \begin{equation*}
        \left|\frac{\nu}{\lambda_j}\left\langle\mathcal Y_{\underline{\lambda_j}},\sum_{i\geq j}\iota_i\frac{\lambda_i'}{\lambda_i}(\Lambda W)_{\lambda_i}\right\rangle\right|\lesssim\frac{\mathbf d}{\lambda_j}\sum_{i>j}\left(\frac{\lambda_j}{\lambda_i}\right)^\frac{N}{2}\ll\frac{\mathbf d^2}{\lambda_j}
    \end{equation*}
    For the third term, from \eqref{estimate for mu1}, \eqref{estimate for a1}, \eqref{Ua 4} and \eqref{Ua 5},
    \begin{equation*}
        \left|\left\langle\alpha^\pm_{\lambda_j},\frac{\mu'}{\mu}\Lambda_\EE\left(\vec U^a_\mu-\vec W_{\mu}\right)-\left(a'+\frac{\nu}{\mu}a\right)\partial_a\vec U^a_\mu\right\rangle\right|\lesssim\frac{1}{\lambda_j}\left(\frac{\lambda_j}{\mu}\right)^\frac{N}{2}(|a|\mathbf d+\mathbf d^2)\ll\frac{\mathbf d^2}{\lambda_j}
    \end{equation*}
    For the fourth term, by \eqref{interaction estimate}, we have
    \begin{align*}
        \left|\left\langle\mathcal{Y}_{\underline{\lambda_j}},f(U)-f(U^a_\mu)-\sum_{i<K}\iota_i f(W_{\lambda_i})\right\rangle\right|&\lesssim\frac{1}{\lambda_j}\left\lVert f(U)-f(U^a_\mu)-\sum_{i<K}\iota_i f(W_{\lambda_i})\right\rVert_{L^\frac{2N}{N+2}}\\
        &\lesssim\frac{1}{\lambda_j}\sum_{i<K}\left(\frac{\lambda_i}{\lambda_{i+1}}\right)^\frac{N-2}{2}\lesssim\frac{\mathbf d^2}{\lambda_j}.
\end{align*}
For the last two terms,  same computations as in the proof of \eqref{right term estimate of modulation} give
\begin{equation*}
    \left|\left\langle\mathcal Y_{\underline{\lambda_j}},\left(f'(U)-f'(W_{\lambda_j})\right)g\right\rangle\right|+\left|\left\langle\mathcal{Y}_{\underline{\lambda_j}},f(U+g)-f(U)-f'(U)g\right\rangle\right|\lesssim\frac{\mathbf d^2}{\lambda_j}
\end{equation*}
Substituting the above estimates into \eqref{dervative of tilde a} completes the proof.
  \end{proof}
  \section{Refined modulation}
  In this section, we introduce refined modulation parameters to obtain more precise dynamical control. The use of refined modulation parameters to obtain dynamical control of interacting bubbles for energy critical equations was introduced by Jendrej in the context of a two-bubble construction for NLS in \cite{Jen2017}, while localized virial corrections were first introduced by Rapha\"el and Szeftel \cite[Proposition 4.3]{RS2011} in a different context.

  We follow the approach of \cite[Section 5.3]{JL2023a}. The properties established in \cite[Lemma 5.14 and 5.16]{JL2023a} are sufficient in dimension five, whereas in dimension four we require one additional smallness estimate. 
  \subsection{Localized virial operators}
  In this subsection, we recall the properties of the localized virial operators from \cite[Lemma 5.14 and 5.16]{JL2023a}, together with the additional estimate needed in dimension four. The following lemma is a slight refinement of \cite[Lemma 5.14]{JL2023a}.
\begin{lemma}\label{q(x)}
    Let $N=4,5$, for any $c>0$ and $R>1$ there exists a function $q=q_{c,R}\in C^4((0,\infty))$ having the following properties:\\
    $\mathrm{(P 1)}$ $\displaystyle q(r)=\frac{1}{2}r^2$ for all $x\in\RR^N$ such that $r\in[R^{-1},R]$,\\
    $\mathrm{(P 2)}$ there exists $\tilde{R}>0$ (depending on $c$ and $R$) such that $q(r)=\mathrm{const}$ for $r\geq \tilde{R}$ and $q(r)=\mathrm{const}$ for $r\leq \tilde{R}^{-1}$,\\
    $\mathrm{(P 3)}$ $|q'(r)|\lesssim r$ and $|q''(r)|\lesssim1$ for all $r\in (0,\infty)$, with constants independent of $c$ and $R$,\\
    $\mathrm{(P 4)}$ $\displaystyle q''(r)+\frac{N-1}{r}q'(r)\geq -c$ for all $r\in (0,\infty)$,\\
    $\mathrm{(P 5)}$ $\displaystyle |\Delta^2 q(r)|\leq cr^{-2}$,\\
    $\mathrm{(P 6)}$ $\displaystyle \left|\left(\frac{q'(r)}{r}\right)'\right|\leq c r^{-1}$ for all $r>0$,\\
    $\mathrm{(P 7)}$ $\displaystyle\int_{0}^\infty r\left|\left(\frac{q'(r)}{r}\right)'\right|^2\ud r\leq c$.
\end{lemma}
\begin{remark}
    The additional property $\mathrm{(P 7)}$, which is not stated in \cite[Lemma 5.14]{JL2023a}, is needed to establish the smallness estimate for \eqref{extra estimate} in dimension four in the next lemma.
\end{remark}
\begin{proof}
    See Appendix \ref{addtional properties of q and A}.
\end{proof}
\begin{definition}[Localized virial operator] For each $\lambda>0$ we set
\begin{align}
    &A(\lambda)g(r):=q'\left(\frac{r}{\lambda}\right)\cdot \partial_r g(r)+\frac{N-2}{2N}\frac{1}{\lambda}\Delta q\left(\frac{r}{\lambda}\right)g(r),\label{A}\\
    &\underline{A}(\lambda)g(r):=q'\left(\frac{r}{\lambda}\right)\cdot \partial_r g(r)+\frac{1}{2}\frac{1}{\lambda}\Delta q\left(\frac{r}{\lambda}\right)g(r)\label{underline A}
\end{align}
    where we use the notation $\Delta=\partial^2_{r}+\frac{N-1}{r}\partial_r$ in the remainder of the paper. These operators depend on $c$ and $R$ as in Lemma \ref{q(x)}.
\end{definition}

Note the similarity between $A$ and $\frac{1}{\lambda}\Lambda$ and between $\underline{A}$ and $\frac{1}{\lambda}\underline{\Lambda}$. For technical reasons we introduce the space
\[
X:=\{\vec g\in\EE\ |\ g\in\dot{H}^2\}
\]
We shall use the following estimates for the localized virial operators. Except for the last one, they follow from \cite[Lemma 5.16]{JL2023a}.
\begin{lemma}[Localized virial estimates]\label{localized virial estimates}
For any $c_{0}>0$, there exist $c_{1}>0$, $R_{1}>0$, so that for all $c,R$ as Lemma \ref{q(x)} with $c<c_1$, $R>R_1$ the operators $A(\lambda)$ and $\underline{A}(\lambda)$ defined in \eqref{A} and \eqref{underline A} have the following properties.\\
$\mathrm{(i)}$ The families $\{A(\lambda):\lambda>0\}$, $\{\underline{A}(\lambda):\lambda>0\}$, $\{\lambda\partial_{\lambda} A(\lambda):\lambda>0\}$ and $\{\lambda\partial_{\lambda}\underline{A}(\lambda):\lambda>0\}$ are bounded in $\mathscr{L}(\dot{H}^1;L^2)$, with the bound depending only on the choice of the function $q(r)$.\\
$\mathrm{(ii)}$    Let $\vec g_{1}=\mathcal{W}(\vec \iota,\vec \lambda)$ be an $K$-bubble configuration and let $\vec g_{2}\in X$. Then, for each $\lambda_{j}$, $j\in\{1,\dots,K\}$ we have
    \begin{align}
        \left\langle A(\lambda_{j})g_{1},f(g_{1}+g_{2})-f(g_{1})-f'(g_{1})g_{2}\right\rangle
        =-\left\langle A(\lambda_{j})g_2,f(g_{1}+g_{2})-f(g_1)\right\rangle
    \end{align}
$\mathrm{(iii)}$ For all $\vec g\in X$, we have
\begin{equation}
    \left\langle\underline{A}(\lambda)g,-\left(\partial^2_r+\frac{N-1}{r}\partial_r\right)g\right\rangle\geq -\frac{c_{0}}{\lambda}\lVert\vec g\rVert^2_\EE+\frac{1}{\lambda}\int_{R^{-1}\lambda}^{R\lambda}\left(\partial_{r}g\right)^2r^{N-1}dr.
\end{equation}
$\mathrm{(iv)}$ For $\lambda,\mu>0$ with either $\lambda/\mu\ll 1$ or $\mu/\lambda\ll 1$,
\begin{equation}
    \lVert \underline{\Lambda}\Lambda W_{\underline{\lambda}}-\underline{A}(\lambda)\Lambda W_{\lambda}\rVert_{L^2}\leq c_{0},
\end{equation}
\begin{equation}
    \left\lVert\left(\frac{1}{\lambda}\Lambda-A(\lambda)\right)W_{\lambda}\right\rVert_{L^\frac{2N}{N-2}}\leq \frac{c_{0}}{\lambda},
\end{equation}
\begin{equation}
    \lVert A(\lambda)W_{\mu}\rVert_{L^\frac{2N}{N-2}}+\lVert\underline{A}(\lambda)W_\mu\rVert_{L^\frac{2N}{N-2}}\lesssim\frac{1}{\lambda}\min \{(\lambda/\mu)^\frac{N-2}{2},(\mu/\lambda)^\frac{N-2}{2}\}
\end{equation}
\begin{equation}
    \lVert A(\lambda)\Lambda W_{\mu}\rVert_{L^2}+\lVert\underline{A}(\lambda)\Lambda W_\mu\rVert_{L^2}\lesssim\min \{(\lambda/\mu)^{\frac{N-2}{2}},(\mu/\lambda)^\frac{N-2}{2}\}.
\end{equation}
$\mathrm{(v)}$ The following localized coercivity estimate holds.  For any $\vec g\in\EE$, $\lambda>0$ with $\langle g,\mathcal{Z}_{\underline{\lambda}}\rangle=0$,
\begin{align}
    \frac{1}{\lambda}&\int_{R^{-1}\lambda}^{R\lambda}(\partial_r g)^2 r^{N-1}\ud r-\frac{1}{\lambda}\int_{0}^\infty \frac{1}{N}\Delta q\left(\frac{r}{\lambda}\right)f'(W_{\lambda})g^2r^{N-1}\ud r\notag\\
    &\geq -\frac{c_{0}}{\lambda}\lVert\vec g\rVert^2_\EE-\frac{C_{0}}{\lambda}\left\langle\frac{1}{\lambda}\mathcal{Y}_{\underline{\lambda}},g\right\rangle^2.
\end{align}
$\mathrm{(vi)}$ In dimension four, for all $0<\mu\leq \lambda$,
\begin{equation}\label{extra estimate}
    \lambda\lVert\underline{A}(\lambda)(\Lambda W)_{\underline{\mu}}\rVert_{L^2}\leq c_{0}+C_{q}\left(\frac{\mu}{\lambda}\right)^2,
\end{equation}
here the constant $C_{q}$ depends only on $q$.
\end{lemma}
\begin{proof}
    All the estimates except the last one follow from \cite[Lemma 5.16]{JL2023a}. The proof of the additional estimate \eqref{extra estimate} is given in Appendix \ref{addtional properties of q and A}.
\end{proof}
  \subsection{Refined modulation in dimension five}
  We first consider the case $N=5$. Following \cite[Appendix A]{JL2023a}, we introduce the refined modulation parameters as follows:\\
  Let $L>0$ be a large constant to be chosen below and for each $j\in\{1,\dots,K-1\}$, we set
  \begin{equation}
      \xi_{j}(t):=\lambda_{j}(t)-\frac{\iota_j}{\lVert\Lambda W\rVert^2_{L^2}}\left\langle\chi\left(\frac{r}{L\lambda_{j}(t)}\right)(\Lambda W)_{\underline{\lambda_{j}(t)}},g(t)+\sum_{i<j}\iota_{i} W_{\lambda_{i}(t)}\right\rangle,
  \end{equation}
  and 
  \begin{equation}
      \beta_{j}(t):=-\frac{\iota_{j}}{\lVert \Lambda W\rVert^2_{L^2}}\left\langle(\Lambda W)_{\underline{\lambda_{j}(t)}},\dot{g}(t)\right\rangle-\frac{1}{\lVert\Lambda W\rVert^2_{L^2}}\left\langle\underline{A}(\lambda_{j}(t))g(t),\dot{g}(t)\right\rangle.
  \end{equation}
  With these definitions, we have the following  analogue of \cite[Proposition A.1]{JL2023a}.
  \begin{proposition}[Refined modulation, $N=5$]\label{refined modulation N=5}
      Let $c_0\in(0,1)$. There exist constants $L_{0}=L_{0}(c_{0})>0$, as well as $c=c(c_0)$ and $R=R(c_{0})>1$ as in Lemma \ref{q(x)}, a constant $C_{0}>0$ with the following properties. For each fixed $L>L_0$, there exist $T>0$ such that, for all $t>T$ and $j\in\{1,\dots,K-1\}$,
      \begin{equation}\label{xi lammda}
          \left|\frac{\xi_{j}(t)}{\lambda_{j}(t)}-1\right|\leq C_{0}L^\frac{1}{2} \mathbf d(t).
      \end{equation}
      Moreover, 
      \begin{equation}\label{dervative of xi}
          \left|\xi'_{j}(t)\right|\leq C_{0}\mathbf d(t),
      \end{equation}
      \begin{equation}\label{xi beta}
          \left|\xi_j'(t)-\beta_j(t)\right|\leq c_{0}\mathbf d(t),
      \end{equation}
      and,
      \begin{align}\label{dervative of beta 5}
          \beta'_{j}(t)\geq \frac{\omega^2}{\lambda_{j}(t)}\left[\iota_j\iota_{j+1}\left(\frac{\lambda_{j}(t)}{\lambda_{j+1}(t)}\right)^\frac{3}{2}-\iota_j\iota_{j-1}\left(\frac{\lambda_{j-1}(t)}{\lambda_{j}(t)}\right)^\frac{3}{2}\right]\notag\\
          -\frac{c_{0}}{\lambda_j(t)}\mathbf d^2(t)-\frac{C_{0}}{\lambda_j(t)}\left((\tilde{a}^+_j(t))^2+(\tilde{a}^-_j(t))^2\right),
      \end{align}
      where by convention, $\lambda_0(t)=0$ for all $t>T$, and $\omega^2>0$ is defined by
      \begin{equation*}
          \omega^2:=\frac{3\cdot 15^\frac{5}{2}}{10\lVert\Lambda W\rVert^2_{L^2}}>0.
      \end{equation*}
  \end{proposition}
  Before proving Proposition \ref{refined modulation N=5}, we rewrite the equation satisfied by $\vec g(t)$ in \eqref{equation for vec g} in components as follows,
  \begin{align}\label{expansion of equation for vec g}
      \partial_t g=&\dot{g}+\sum_{j=1}^K\iota_j\lambda_{j}'(\Lambda W)_{\underline{\lambda_j}}+\frac{\mu'}{\mu}\Lambda(U^a_\mu-W_\mu)-\left(a'+\frac{\nu}{\mu}a\right)\partial_a U^a_\mu,\notag\\
      \partial_t \dot{g}=&-\mathcal{L}_{\mathcal{W}}g+f_{\mathbf{i}}(\vec \iota,\vec \lambda)+f_{\mathbf{q}}(\vec \iota,\vec \lambda,g)+\frac{\mu'}{\mu}\underline{\Lambda}\dot{U}^a_{\underline{\mu}}-\left(a'+\frac{\nu}{\mu}a\right)\partial_a \dot U^a_{\underline{\mu}}\\
      &+f(U+g)-f(\mathcal{W}+g)-f(U^a_\mu)+f(W_\mu),\notag
  \end{align}
  where 
  \begin{align*}
      &f_\mathbf{i}(\vec \iota,\vec \lambda):=f\left(\sum_{i=1}^K\iota_i W_{\lambda_i}\right)-\sum_{i=1}^{K}\iota_i f(W_{\lambda_i}),\\
      &f_\mathbf{q}(\vec \iota,\vec \lambda,g):=f\left(\sum_{i=1}^K\iota_i W_{\lambda_i}+g\right)-f\left(\sum_{i=1}^K\iota_i W_{\lambda_i}\right)-f'\left(\sum_{i=1}^K\iota_i W_{\lambda_i}\right)g.
  \end{align*}
  By \cite[(5.60)]{JL2023a},  we have
  \begin{equation}
      \left\lVert f_\mathbf{q}(\vec \iota,\vec \lambda,g)\right\rVert_{L^\frac{2N}{N+2}}\lesssim \left\rVert\vec g\right\rVert^2_\EE+\left\lVert\vec g\right\rVert^\frac{N+2}{N-2}_\EE.
  \end{equation}
  In one instance it will be convenient to write the equation for $\dot g$ as follows,
  \begin{align}
      \partial_t \dot g=&\Delta g+f_\mathbf{i}(\vec \iota,\vec \lambda)+\tilde{f}_\mathbf{q}(\vec \iota,\vec \lambda,g)+\frac{\mu'}{\mu}\underline{\Lambda}\dot{U}^a_{\underline{\mu}}-\left(a'+\frac{\nu}{\mu}a\right)\partial_a \dot U^a_{\underline{\mu}}\notag\\
      &+f(U+g)-f(\mathcal{W}+g)-f(U^a_\mu)+f(W_\mu),
  \end{align}
  with,
  \begin{equation}
      \tilde{f}_\mathbf{q}(\vec \iota,\vec \lambda,g):=f\left(\sum_{i=1}^K\iota_i W_{\lambda_i}+g\right)-f\left(\sum_{i=1}^K\iota_i W_{\lambda_i}\right).
  \end{equation}
  \begin{proof}
      The argument is similar to that of \cite[Proposition A.1]{JL2023a}. The main difference is the presence of the stable profile $\vec U^a_\mu$ in place of the last bubble. We only give a brief sketch, focusing on the additional terms arising from this modification. 

      The estimate \eqref{xi lammda} is proved exactly as in the proof of \cite[(A.3)]{JL2023a}. Next, we compute $\xi_j'(t)$. From \eqref{expansion of equation for vec g}, we have, 
      \begin{align}
          \xi_j'=&\lambda_j'-\frac{\iota_j}{\lVert\Lambda W\rVert^2_{L^2}}\left\langle\chi(\cdot/L\lambda_j)(\Lambda W)_{\underline{\lambda_j}},\dot g\right\rangle\notag\\
          &-\frac{\iota_j}{\lVert\Lambda W\rVert^2_{L^2}}\sum_{i=j}^K\iota_i\lambda_i'\left\langle\chi(\cdot/L\lambda_j)(\Lambda W)_{\underline{\lambda_j}},(\Lambda W)_{\underline{\lambda_i}}\right\rangle\notag\\
          &+\frac{\iota_j}{\lVert\Lambda W\rVert^2_{L^2}}\frac{\lambda_j'}{\lambda_j}\left\langle(r\partial_r\chi)(\cdot/L\lambda_j)(\Lambda W)_{\underline{\lambda_j}},g+\sum_{i<j}\iota_i W_{\lambda_i}\right\rangle\notag\\
          &+\frac{\iota_j}{\lVert\Lambda W\rVert^2_{L^2}}\frac{\lambda_j'}{\lambda_j}\left\langle\chi(\cdot/L\lambda_j)(\underline{\Lambda}\Lambda W)_{\underline{\lambda_j}},g+\sum_{i<j}\iota_i W_{\lambda_i}\right\rangle\notag\\
          &-\frac{\iota_j}{\lVert\Lambda W\rVert^2_{L^2}}\left\langle\chi(\cdot/L\lambda_j)(\Lambda W)_{\underline{\lambda_j}},\frac{\mu'}{\mu}\Lambda(U^a_\mu-W_{\mu})-\left(a'+\frac{\nu}{\mu}a\right)\partial_a U^a_\mu\right\rangle
      \end{align}
      All but the last term on the right side can be estimated as in the proof of \cite[(A.9)]{JL2023a}. For the last term, using \eqref{Ua 4}, \eqref{Ua 5} and Proposition \ref{Modulation}, we obtain
      \begin{align*}
          &\left|\left\langle\chi(\cdot/L\lambda_j)(\Lambda W)_{\underline{\lambda_j}},\frac{\mu'}{\mu}\Lambda(U^a_\mu-W_{\mu})-\left(a'+\frac{\nu}{\mu}a\right)\partial_a U^a_\mu\right\rangle\right|\\
          \lesssim&\left\lVert\chi(\cdot/L\lambda_j)(\Lambda W)_{\underline{\lambda_j}}\right\rVert_{L^1}\left(\frac{|\mu'|}{\mu}\left\lVert\Lambda(U^a_\mu-W_\mu)\right\rVert_{L^\infty}+\left|a'+\frac{\nu}{\mu}a\right|\left\lVert\partial_aU^a_\mu\right\rVert_{L^\infty}\right)\\
          \lesssim&L^2\left(\frac{\lambda_j}{\mu}\right)^\frac{5}{2}(|a|\mathbf d+\mathbf d^2)\ll \mathbf d.
      \end{align*}
      Combining this with the estimates following \cite[(A.9)]{JL2023a}, we get
      \begin{equation*}
          \left|\xi'_j+\frac{\iota_j}{\lVert\Lambda W\rVert^2_{L^2}}\left\langle(\Lambda W)_{\underline{\lambda_j}},\dot{g}\right\rangle\right|\leq c_0 \mathbf d(t)
      \end{equation*}
      after first choosing $L$ sufficiently large, and then $T$ sufficiently large. The estimate \eqref{dervative of xi} is immediate, and \eqref{xi beta} now follows by the definition of $\beta_j$ and the boundedness of $\underline{A}(\lambda_j)$.

      We prove \eqref{dervative of beta 5}. Differentiating $\beta_j$ gives
      \begin{align}\label{beta'}
          \lVert\Lambda W\rVert^2_{L^2}\beta_j'=&\iota_j\frac{\lambda_j'}{\lambda_j}\left\langle(\underline{\Lambda }\Lambda W)_{\underline{\lambda_j}},\dot g\right\rangle-\iota_j\left\langle(\Lambda W)_{\underline{\lambda_j}},\partial_t \dot g\right\rangle\notag\\
          &-\frac{\lambda_{j}'}{\lambda_j}\left\langle\lambda_j\partial_{\lambda_j}\underline{A}(\lambda_j)g,\dot g\right\rangle-\left\langle\underline{A}(\lambda_j)\partial_t g,\dot g\right\rangle-\left\langle\underline{A}(\lambda_j)g,\partial_t\dot{g}\right\rangle.
      \end{align}
      Plugging \eqref{expansion of equation for vec g} into \eqref{beta'}, using the fact that $\mathcal{L}_{\lambda_j}(\Lambda W)_{\underline{\lambda_j}}=0$ and $\langle\underline{A}(\lambda_j)\dot g,\dot g\rangle=0$ and rearranging,  we have,
\begin{align*}
    \lVert\Lambda W\rVert^2_{L^2}\beta_j'=&-\frac{\iota_j}{\lambda_j}\left\langle(\Lambda W)_{\lambda_j},f_\mathbf{i}(\vec \iota,\vec \lambda)\right\rangle-\left\langle\underline{A}(\lambda_j)g,\Delta g\right\rangle\notag\\
    &+\left\langle\left(A(\lambda_j)-\underline{A}(\lambda_j)\right)g,\tilde{f}_\mathbf{q}(\vec \iota,\vec \lambda,g)\right\rangle\notag\\
    &-\left\langle A(\lambda_j)g,\tilde{f}_\mathbf{q}(\vec \iota,\vec \lambda,g)\right\rangle-\left\langle A(\lambda_j)\sum_{i=1}^{K}\iota_i W_{\lambda_i},f_\mathbf{q}(\vec \iota,\vec \lambda,g)\right\rangle\notag\\
    &+\iota_j\left\langle(\Lambda W)_{\underline{\lambda_j}},(\mathcal{L}_{\mathcal W}-\mathcal L_{\lambda_j})g\right\rangle+\iota_j\frac{\lambda_j'}{\lambda_j}\left\langle\left(\frac{1}{\lambda_j}\underline{\Lambda}-\underline{A}(\lambda_j)\right)(\Lambda W)_{\lambda_j},\dot g\right\rangle\notag\\
    &+\iota_j\left\langle \left(A(\lambda_j)-\frac{1}{\lambda_j}\Lambda\right)W_{\lambda_j},f_\mathbf{q}(\vec \iota,\vec \lambda, g)\right\rangle-\frac{\lambda_{j}'}{\lambda_j}\left\langle\lambda_j\partial_{\lambda_j}\underline{A}(\lambda_j)g,\dot g\right\rangle\notag\\
    &+\sum_{i\neq j}\iota_i\left\langle A(\lambda_j) W_{\lambda_i},f_\mathbf{q}(\vec \iota,\vec \lambda,g)\right\rangle\notag\\
    &-\sum_{i\neq j}\iota_i\lambda'_i\left\langle\underline{A}(\lambda_j)(\Lambda W)_{\underline{\lambda_i}},\dot g\right\rangle-\left\langle\underline{A}(\lambda_j)g,f_\mathbf{i}(\vec \iota,\vec \lambda)\right\rangle\notag\\
    &-\iota_j\left\langle(\Lambda W)_{\underline{\lambda_j}},\frac{\mu'}{\mu}\underline{\Lambda}\dot U^a_{\underline{\mu}}-\left(a'+\frac{\nu}{\mu}a\right)\partial_a\dot U^a_{\underline{\mu}}\right\rangle\notag\\
    &-\iota_j\left\langle(\Lambda W)_{\underline{\lambda_j}},f(U+g)-f(\mathcal{W}+g)-f(U^a_\mu)+f(W_\mu)\right\rangle\notag\\
    &-\left\langle\underline{A}(\lambda_j)\left[\frac{\mu'}{\mu}\Lambda(U^a_\mu-W_\mu)-\left(a'+\frac{\nu}{\mu}a\right)\partial_a U^a_{\mu}\right],\dot g\right\rangle\notag\\
    &-\left\langle\underline{A}(\lambda_j)g,\frac{\mu'}{\mu}\underline{\Lambda}\dot U^a_{\underline{\mu}}-\left(a'+\frac{\nu}{\mu}a\right)\partial_a\dot U^a_{\underline{\mu}}\right\rangle\notag\\
    &-\left\langle\underline{A}(\lambda_j)g,f(U+g)-f(\mathcal{W}+g)-f(U^a_\mu)+f(W_\mu)\right\rangle
\end{align*}
The terms in the first seven lines are the same as those in \cite[(5.68)]{JL2023a} and can be estimated exactly as in the proof of \cite[Lemma 5.17]{JL2023a}. We now estimate the five additional terms.

For the fifth-to-last term, by \eqref{Ua 4}, \eqref{Ua 5} and Proposition \ref{Modulation},
\begin{align*}
    \left|\left\langle(\Lambda W)_{\underline{\lambda_j}},\frac{\mu'}{\mu}\underline{\Lambda}\dot U^a_{\underline{\mu}}-\left(a'+\frac{\nu}{\mu}a\right)\partial_a\dot U^a_{\underline{\mu}}\right\rangle\right|\lesssim\frac{|\mu'|}{\mu}\lVert\underline{\Lambda}\dot U^a_{\underline{\mu}}\rVert_{L^2}+\left|a'+\frac{\nu}{\mu}a\right|\lVert\partial_a\dot{U}^a_{\underline{\mu}}\rVert_{L^2}\\
    \lesssim\frac{1}{\lambda_j}\frac{\lambda_j}{\mu}\mathbf d+\frac{1}{\lambda_j}\frac{\lambda_j}{\mu}(|a|\mathbf d+\mathbf d^2)\ll\frac{\mathbf d^2}{\lambda_j}.
\end{align*}
Similar computations as above applying to the second-to-last term , together with the boundedness of the operator $\underline{A}(\lambda_j)$ give
\begin{equation*}
    \left|\left\langle\underline{A}(\lambda_j)g,\frac{\mu'}{\mu}\underline{\Lambda}\dot U^a_{\underline{\mu}}-\left(a'+\frac{\nu}{\mu}a\right)\partial_a\dot U^a_{\underline{\mu}}\right\rangle\right|\ll \frac{\mathbf d^2}{\lambda_j}.
\end{equation*}
For the fourth and first-to-last term, we first note from \eqref{non4},
\begin{align*}
    &\left|f(U+g)-f(\mathcal{W}+g)-f(U^a_\mu)+f(W_\mu)\right|\\
    \lesssim&\left|U^a_\mu-W_\mu\right|\cdot\left|\sum_{i<K}\iota_i W_{\lambda_i}+g\right|\cdot\left(W_\mu^\frac{1}{3}+\left|U^a_\mu-W_\mu\right|^\frac{1}{3}+\left|\sum_{i<K}\iota_i W_{\lambda_i}+g\right|^\frac{1}{3}\right)\\
    \lesssim&|a|W_\mu \left(|g|^\frac{4}{3}+\sum_{i<K}W_{\lambda_i}^\frac{4}{3}+W_\mu^\frac{1}{3}|g|+\sum_{i<K}W_{\lambda_i}W_{\mu}^\frac{1}{3}\right),
\end{align*}
which  combines with Proposition \ref{Modulation} gives
\begin{align*}
    &\left\lVert f(U+g)-f(\mathcal{W}+g)-f(U^a_\mu)+f(W_\mu)\right\rVert_{L^2}\\
    \lesssim&|a|\bigg(\lVert W_\mu\rVert_{L^{10}}\lVert |g|^\frac{4}{3}\rVert_{L^\frac{5}{2}}+\sum_{i<K}\lVert W_\mu\rVert_{L^\infty}\lVert W^\frac{4}{3}_{\lambda_i}\rVert_{L^2}\\
    &+\lVert W_\mu^\frac{4}{3}\rVert_{L^5}\lVert g\rVert_{L^\frac{10}{3}}+\sum_{i<K}\lVert W_\mu^\frac{4}{3}\rVert_{L^\infty}\lVert W_{\lambda_i}\rVert_{L^2}\bigg)\\
    \lesssim&|a|\left(\frac{1}{\lambda_j}\frac{\lambda_j}{\mu}\lVert\vec g\rVert^\frac{4}{3}_\EE+\frac{1}{\lambda_j}\frac{\lambda_j}{\mu}\sum_{i<K}\left(\frac{\lambda_i}{\mu}\right)^\frac{1}{2}+\frac{1}{\lambda_j}\frac{\lambda_j}{\mu}\lVert\vec g\rVert_\EE+\sum_{i<K}\frac{1}{\lambda_j}\frac{\lambda_j}{\mu}\frac{\lambda_i}{\mu}\right)\\
    \lesssim&\frac{|a|}{\lambda_j}\mathbf d^2\ll \frac{\mathbf d^2}{\lambda_j}.
\end{align*}
Hence,
\begin{equation*}
    \left|\left\langle(\Lambda W)_{\underline{\lambda_j}},f(U+g)-f(\mathcal{W}+g)-f(U^a_\mu)+f(W_\mu)\right\rangle\right|\ll\frac{\mathbf d^2}{\lambda_j},
\end{equation*}
and using the boundedness of the operator $\underline{A}(\lambda_j)$, we have
\begin{equation*}
    \left|\left\langle\underline{A}(\lambda_j)g,f(U+g)-f(\mathcal{W}+g)-f(U^a_\mu)+f(W_\mu)\right\rangle\right|\ll \frac{\mathbf d^2}{\lambda_j}.
\end{equation*}
For the third-to-last term, using the boundedness of the operator $\underline{A}(\lambda_j)$ again, by Proposition \ref{Modulation} and Lemma \ref{properties of Ua}, we obtain
\begin{align*}
    &\left|\left\langle\underline{A}(\lambda_j)\left[\frac{\mu'}{\mu}\Lambda(U^a_\mu-W_\mu)-\left(a'+\frac{\nu}{\mu}a\right)\partial_a U^a_{\mu}\right],\dot g\right\rangle\right|\\
    \lesssim&\left\lVert\frac{\mu'}{\mu}\Lambda(U^a_\mu-W_\mu)-\left(a'+\frac{\nu}{\mu}a\right)\partial_a U^a_{\mu}\right\rVert_{\dot{H}^1}\lVert\vec g\rVert_\EE\\
    \lesssim&\left(\frac{\mathbf d}{\mu}|a|+\frac{\mathbf d^2}{\mu}\right)\cdot\lVert\vec g\rVert_\EE\ll \frac{\mathbf d^2}{\lambda_j}
\end{align*}
Combining these estimates with the bounds for the other terms in \cite[(5.68)]{JL2023a}, we obtain 
\begin{align*}
     \beta'_{j}(t)\geq \frac{\omega^2}{\lambda_{j}(t)}\left[\iota_j\iota_{j+1}\left(\frac{\lambda_{j}(t)}{\lambda_{j+1}(t)}\right)^\frac{3}{2}-\iota_j\iota_{j-1}\left(\frac{\lambda_{j-1}(t)}{\lambda_{j}(t)}\right)^\frac{3}{2}\right]\notag\\
          -\frac{c_{0}}{\lambda_j(t)}\mathbf d^2(t)-\frac{C_{0}}{\lambda_j(t)}\left((\tilde{a}^+_j(t))^2+(\tilde{a}^-_j(t))^2\right),
\end{align*}
here $c_0$ can be taken arbitrarily small by the choice of the parameters in the localized virial estimates and by taking $L$ and $T$ sufficiently large, $C_0$ is some fixed constant. This concludes the proof of \eqref{dervative of beta 5}.
  \end{proof}
  \subsection{Modifications in dimension four}
  We now consider the case $N=4$. Since $\Lambda W\notin L^2$, the refined modulation parameters need to be modified. Following \cite[Appendix B]{JL2023a}, for each $j\in\{1,\dots,K-1\}$, we define
  \begin{equation}
      \xi_{j}(t):=\lambda_{j}(t)-\frac{\iota_{j}}{32\log \left(\frac{\lambda_{j+1}(t)}{\lambda_{j}(t)}\right)}\left\langle\chi_{L\sqrt{\lambda_{j}(t)\lambda_{j+1}(t)}}(\Lambda W)_{\underline{\lambda_{j}(t)}},g(t)+\sum_{i<j}\iota_iW_{\lambda_i(t)}\right\rangle,
  \end{equation}
  Whenever $\xi_{j}(t)>0$, we also set
  \begin{equation}
      \beta_{j}(t):=-\iota_{j}\left\langle\chi_{L\sqrt{\xi_{j}(t)\lambda_{j+1}(t)}}(\Lambda W)_{\underline{\lambda_{j}(t)}},\dot{g}(t)\right\rangle-\left\langle\underline{A}(\lambda_{j}(t))g(t),\dot{g}(t)\right\rangle.
  \end{equation}
  We establish the following refined modulation estimates, following the general strategy of \cite[Proposition B.1]{JL2023a}.
  \begin{proposition}[Refined modulation, $N=4$]\label{refined modulation N=4}
  Let $c_0\in(0,1)$ and $c_1>0$. There exists $L_0=L_0(c_0,c_1)>0$, as well as $c=c(c_{0},c_{1})$
      and $R=R(c_0,c_1)>1$ as in Lemma \ref{q(x)}, a constant $C_0>0$ such that, for each $L>L_0$, there exists $T>0$ for which the following properties hold for $t>T$ and $j\in\{1,\dots,K-1\}$,
      \begin{equation}\label{xi,lam_j,lam_j+1}
          \left|\frac{\xi_{j}(t)}{\lambda_{j+1}(t)}-\frac{\lambda_{j}(t)}{\lambda_{j+1}(t)}\right|\leq C_{0}\frac{\mathbf d^2(t)}{\log(\lambda_{j+1}(t)/\lambda_{j}(t))}
      \end{equation}
      Moreover, let $j\in\mathcal{S}$ be such that there exists an interval $J\subset(T,\infty)$ for which
      \begin{equation}\label{additional assum on d}
          c_{1}\mathbf d(t)\leq \left(\frac{\lambda_j(t)}{\lambda_{j+1}(t)}\right)^\frac{1}{2},\qquad \text{for all }\ t\in J,
\end{equation}
where $\mathcal{S}:=\{j\in\{1,\dots,K-1\}\ |\ \iota_j=\iota_{j+1}\}$.

Then, for all $t\in J$, we have $\xi_{j}(t)>0$ and the following estimates:
\begin{equation}\label{xi lam N=4}
    \left|\frac{\xi_j(t)}{\lambda_j(t)}-1\right|\leq c_0,
\end{equation}
\begin{equation}\label{estimate for xi' N=4}
    \left|\xi'_{j}(t)\right|\left(\log \left(\frac{\lambda_{j+1}(t)}{\lambda_j(t)}\right)\right)^\frac{1}{2}\leq C_{0}\mathbf d(t),
\end{equation}
\begin{equation}\label{refined estimate for xi' N=4}
    \left|32\xi_{j}'(t)\log\frac{\lambda_{j+1}(t)}{\lambda_{j}(t)}-\beta_j(t)\right|\leq C_{0}\mathbf d(t),
\end{equation}
and,
\begin{align}\label{estimate for beta' N=4}
    \beta_{j}'(t)\geq&\frac{16}{\lambda_j(t)}\left(\iota_{j}\iota_{j+1}\frac{\lambda_j(t)}{\lambda_{j+1}(t)}-\iota_j\iota_{j-1}\frac{\lambda_{j-1}(t)}{\lambda_{j}(t)}\right)\notag\\
    &-\frac{c_{0}}{\lambda_{j}(t)}\mathbf d^2(t)-\frac{C_{0}}{\lambda_{j}(t)}\left((\tilde{a}^+_j(t))^2+(\tilde{a}^-_j(t))^2\right)
\end{align}
where, by convention, $\lambda_0(t)=0$ for all $t\in J$.
  \end{proposition}
  \begin{proof}
The estimate \eqref{xi,lam_j,lam_j+1} follows as in the proof of \cite[(B.4)]{JL2023a}. Under \eqref{additional assum on d}, we have
\begin{equation}\label{xi lam refine}
    \left|\frac{\xi_j}{\lambda_j}-1\right|\leq\frac{C_0\mathbf d(t)^2}{(\lambda_j/\lambda_{j+1})\log (\lambda_{j+1}/\lambda_j)}\lesssim\frac{1}{\log(\lambda_{j+1}/\lambda_j)}\ll 1,
\end{equation}
which proves \eqref{xi lam N=4}, and in particular, $\xi_j>0$ on $J\subset (T,\infty)$ after fixing $T $ sufficiently large.

Next, we compute $\xi_j'(t)$. From \eqref{expansion of equation for vec g}, we have
\begin{align}\label{expandsion of xi' N=4}
    \xi'_j=&\lambda_j'-\frac{\iota_j}{32(\log(\frac{\lambda_{j+1}}{\lambda_j}))^2}\left(\frac{\lambda_j'}{\lambda_j}-\frac{\lambda'_{j+1}}{\lambda_{j+1}}\right)\left\langle\chi\left(\cdot/L\sqrt{\lambda_j\lambda_{j+1}}\right)(\Lambda W)_{\underline{\lambda_j}},g+\sum_{i<j}\iota_i W_{\lambda_i}\right\rangle\notag\\
    &+\frac{\iota_j}{64\log(\frac{\lambda_{j+1}}{\lambda_j})}\left(\frac{\lambda_j'}{\lambda_j}+\frac{\lambda'_{j+1}}{\lambda_{j+1}}\right)\left\langle(r\partial_r\chi)\left(\cdot/L\sqrt{\lambda_j\lambda_{j+1}}\right)(\Lambda W)_{\underline{\lambda_j}},g+\sum_{i<j}\iota_i W_{\lambda_i}\right\rangle\notag\\
    &+\frac{\iota_j}{32\log (\frac{\lambda_{j+1}}{\lambda_j})}\frac{\lambda_j'}{\lambda_j}\left\langle\chi\left(\cdot/L\sqrt{\lambda_j\lambda_{j+1}}\right)(\underline{\Lambda}\Lambda W)_{\underline{\lambda_j}},g+\sum_{i<j}\iota_i W_{\lambda_i}\right\rangle\notag\\
    &+\frac{\iota_j}{32\log (\frac{\lambda_{j+1}}{\lambda_j})}\sum_{i<j}\iota_i\lambda_i'\left\langle\chi\left(\cdot/L\sqrt{\lambda_j\lambda_{j+1}}\right)(\Lambda W)_{\underline{\lambda_j}},(\Lambda W)_{\underline{\lambda_i}}\right\rangle\notag\\
    &-\frac{\iota_j}{32\log (\frac{\lambda_{j+1}}{\lambda_j})}\left\langle\chi\left(\cdot/L\sqrt{\lambda_j\lambda_{j+1}}\right)(\Lambda W)_{\underline{\lambda_j}},\dot{g}\right\rangle\notag\\
    &-\frac{\iota_j}{32\log (\frac{\lambda_{j+1}}{\lambda_j})}\sum_{i=1}^K\iota_i\lambda_{i}'\left\langle\chi\left(\cdot/L\sqrt{\lambda_j\lambda_{j+1}}\right)(\Lambda W)_{\underline{\lambda_j}},(\Lambda W)_{\underline{\lambda_i}}\right\rangle\notag\\
    &-\frac{\iota_j}{32\log (\frac{\lambda_{j+1}}{\lambda_j})}\left\langle\chi\left(\cdot/L\sqrt{\lambda_j\lambda_{j+1}}\right)(\Lambda W)_{\underline{\lambda_j}},\frac{\mu'}{\mu}\Lambda(U^a_\mu-W_\mu)-\left(a'+\frac{\nu}{\mu}a\right)\partial_a U^a_\mu\right\rangle
\end{align}
All but the last  term on the right side have already been estimated in the proof of \cite[(B.8)]{JL2023a}. For the last term, we use
\[\left\lVert\chi_{L\sqrt{\lambda_j\lambda_{j+1}}}(\Lambda W)_{\underline{\lambda_j}}\right\rVert_{L^1}\lesssim_{L}\lambda_j\lambda_{j+1}.
\]
Combining this  with \eqref{Ua 4}, \eqref{Ua 5} and Proposition \ref{Modulation}, we obtain
\begin{align*}
    &\left|\frac{1}{\log (\frac{\lambda_{j+1}}{\lambda_j})}\left\langle\chi\left(\cdot/L\sqrt{\lambda_j\lambda_{j+1}}\right)(\Lambda W)_{\underline{\lambda_j}},\frac{\mu'}{\mu}\Lambda(U^a_\mu-W_\mu)-\left(a'+\frac{\nu}{\mu}a\right)\partial_a U^a_\mu\right\rangle\right|\\
    \lesssim&\frac{1}{\log (\frac{\lambda_{j+1}}{\lambda_j})}\left\lVert\chi_{L\sqrt{\lambda_j\lambda_{j+1}}}(\Lambda W)_{\underline{\lambda_j}}\right\rVert_{L^1}\left(\frac{|\mu'|}{\mu}\left\lVert\Lambda(U^a_\mu-W_\mu)\right\rVert_{L^\infty}+\left|a'+\frac{\nu}{\mu}a\right|\left\lVert\partial_aU^a_\mu\right\rVert_{L^\infty}\right)\\
    \lesssim&_{L}\frac{\mathbf d}{\log(\frac{\lambda_{j+1}}{\lambda_j})}\frac{\lambda_j}{\mu}\frac{\lambda_{j+1}}{\mu}(|a|+\mathbf d)\ll \frac{\mathbf d}{\log (\frac{\lambda_{j+1}}{\lambda_j})}.
\end{align*}
Plugging  this with \eqref{additional assum on d} and the estimates following \cite[(B.12)]{JL2023a} into \eqref{expandsion of xi' N=4} gives
\begin{equation}\label{xi' expand}
    \left|\xi_j'+\frac{\iota_j}{32\log (\frac{\lambda_{j+1}}{\lambda_j})}\left\langle\chi\left(\cdot/L\sqrt{\lambda_j\lambda_{j+1}}\right)(\Lambda W)_{\underline{\lambda_j}},\dot g\right\rangle\right|\lesssim_{c_1,L}\frac{\mathbf d}{\log (\frac{\lambda_{j+1}}{\lambda_j})}.
\end{equation}
Using the fact that $\lVert\chi(\cdot/L\sqrt{\lambda_j\lambda_{j+1}})(\Lambda W)_{\underline{\lambda_j}}\rVert_{L^2}\lesssim_L (\log (\frac{\lambda_{j+1}}{\lambda_j}))^\frac{1}{2}$, we deduce the estimate,
\begin{align*}
    \left|\xi_j'\right|\lesssim\frac{1}{\log(\frac{\lambda_{j+1}}{\lambda_j})}\left\lVert\chi\left(\cdot/L\sqrt{\lambda_j\lambda_{j+1}}\right)(\Lambda W)_{\underline{\lambda_j}}\right\rVert_{L^2}\lVert\vec g\rVert_\EE+\frac{\mathbf d}{\log (\frac{\lambda_{j+1}}{\lambda_j})}\lesssim\frac{\mathbf d}{(\log (\frac{\lambda_{j+1}}{\lambda_j}))^\frac{1}{2}},
\end{align*}
which completes the proof of \eqref{estimate for xi' N=4}. Moreover, by \eqref{xi lam refine},
\begin{align*}
&\left|\left\langle\left(\chi_{L\sqrt{\xi_j\lambda_{j+1}}}-\chi_{L\sqrt{\lambda_j\lambda_{j+1}}}\right)(\Lambda W)_{\underline{\lambda_j}},\dot g\right\rangle\right|\\
\lesssim&
    \left\lVert\left(\chi_{L\sqrt{\xi_j\lambda_{j+1}}}-\chi_{L\sqrt{\lambda_j\lambda_{j+1}}}\right)(\Lambda W)_{\underline{\lambda_j}}\right\rVert_{L^2}\lVert\vec g\rVert_\EE \\
    \lesssim&\left|\log \frac{\xi_j}{\lambda_j}\right|\lVert\vec g\rVert_\EE\lesssim\frac{\mathbf d}{\log (\lambda_{j+1}/\lambda_j)},
\end{align*}
which together with $|\langle\underline{A}(\lambda_j)g,\dot g\rangle|\lesssim \mathbf{d}^2$  and \eqref{xi' expand} gives \eqref{refined estimate for xi' N=4}.

Finally, we turn to the estimate for $\beta_j'$. Arguing as in the proof of \eqref{dervative of beta 5}, we arrive at the formula,
\begin{align*}
    \beta_j'=&-\frac{\iota_j}{\lambda_j}\left\langle(\Lambda W)_{\lambda_j},f_{\mathbf{i}}(\vec \iota,\vec \lambda)\right\rangle+\left\langle\underline{A}(\lambda_j)g,-\Delta g\right\rangle\\
    &+\left\langle (A(\lambda_j)-\underline{A}(\lambda_j))g,\tilde{f}_{\mathbf q}(\vec \iota,\vec \lambda,g)\right\rangle\\
    &+\iota_j\left\langle\chi\left(\cdot/L\sqrt{\xi_j\lambda_{j+1}}\right)(\Lambda W)_{\underline{\lambda_j}},(\mathcal L_{\mathcal W}-\mathcal L_{\lambda_j})g\right\rangle\\
    &+\iota_j\frac{\lambda_j'}{\lambda_j}\left\langle\left(\frac{1}{\lambda_j}\underline{\Lambda}-\underline{A}(\lambda_j)\right)(\Lambda W)_{\lambda_j},\dot g\right\rangle\\
    &-\left\langle A(\lambda_j)g,\tilde{f}_\mathbf q(\vec \iota,\vec \lambda,g)\right\rangle-\left\langle A(\lambda_j)\sum_{i=1}^K\iota_i W_{\lambda_i},f_{\mathbf q}(\vec \iota,\vec \lambda, g)\right\rangle\\
    &+\iota_j\left\langle\left(A(\lambda_j)-\frac{1}{\lambda_j}\chi\left(\cdot/L\sqrt{\xi_j\lambda_{j+1}}\right)\Lambda\right)W_{\lambda_j},f_{\mathbf q}(\vec \iota,\vec \lambda,g)\right\rangle\\
    &-\frac{\lambda_j'}{\lambda_j}\left\langle\lambda_j\partial_{\lambda_j}\underline{A}(\lambda_j)g,\dot g\right\rangle-\left\langle\underline{A}(\lambda_j)g,f_{\mathbf i}(\vec \iota,\vec \lambda)\right\rangle\\
    &+\sum_{i\neq j}\iota_i\left\langle A(\lambda_j) W_{\lambda_i},f_{\mathbf q}(\vec \iota,\vec \lambda,g)\right\rangle-\sum_{i>j}\iota_i\lambda_i'\left\langle\underline{A}(\lambda_j)(\Lambda W)_{\underline{\lambda_i}},\dot g\right\rangle\\
    &+\frac{\iota_j}{\lambda_j}\left\langle\left(1-\chi\left(\cdot/L\sqrt{\xi_j\lambda_{j+1}}\right)\right)(\Lambda W)_{\lambda_j},f_{\mathbf i}(\vec \iota,\vec \lambda)\right\rangle\\
    &-\iota_j\frac{\lambda_j'}{\lambda_j}\left\langle\left(1-\chi\left(\cdot/L\sqrt{\xi_j\lambda_{j+1}}\right)\right)(\underline{\Lambda}\Lambda W)_{\underline{\lambda_j}},\dot g\right\rangle\\
    &+\iota_j\left\langle\mathcal L_{\lambda_j}\left(\chi\left(\cdot/L\sqrt{\xi_j\lambda_{j+1}}\right)(\Lambda W)_{\underline{\lambda_j}}\right),g\right\rangle\\
    &+\frac{\iota_j}{2}\left(\frac{\xi_j'}{\xi_j}+\frac{\lambda_{j+1}'}{\lambda_{j+1}}\right)\left\langle(r\partial_r\chi)\left(\cdot/L\sqrt{\xi_j\lambda_{j+1}}\right)(\Lambda W)_{\underline{\lambda_j}},\dot g\right\rangle\\
    &-\sum_{i<j}\iota_i\lambda_{i}'\left\langle\underline{A}(\lambda_j)(\Lambda W)_{\underline{\lambda_i}},\dot g\right\rangle\\
    &-\iota_j\left\langle\chi\left(\cdot/L\sqrt{\xi_j\lambda_{j+1}}\right)(\Lambda W)_{\underline{\lambda_j}},\frac{\mu'}{\mu}\underline{\Lambda}\dot U^a_{\underline{\mu}}-\left(a'+\frac{\nu}{\mu}a\right)\partial_a \dot U^a_{\underline{\mu}}\right\rangle\\
    &-\left\langle\underline{A}(\lambda_j)\left[\frac{\mu'}{\mu}\Lambda(U^a_\mu-W_\mu)-\left(a'+\frac{\nu}{\mu}a\right)\partial_a U^a_{\mu}\right],\dot g\right\rangle\\
    &-\left\langle\underline{A}(\lambda_j)g,\frac{\mu'}{\mu}\underline{\Lambda}\dot U^a_{\underline{\mu}}-\left(a'+\frac{\nu}{\mu}a\right)\partial_a\dot U^a_{\underline{\mu}}\right\rangle\\
    &-\iota_j\left\langle\chi\left(\cdot/L\sqrt{\xi_j\lambda_{j+1}}\right)(\Lambda W)_{\underline{\lambda_j}},f(U+g)-f(\mathcal{W}+g)-f(U^a_\mu)+f(W_\mu)\right\rangle\\
    &-\left\langle\underline{A}(\lambda_j)g,f(U+g)-f(\mathcal{W}+g)-f(U^a_\mu)+f(W_\mu)\right\rangle
\end{align*}
All the terms except the last six terms can be estimated exactly the same as in the proof of \cite[Proposition B.1]{JL2023a}. We now estimate the six additional terms.

For the sixth-to-last term, by \eqref{estimate for mu1} and \eqref{extra estimate},
\begin{align*}
    \left|\sum_{i<j}\iota_i\lambda_{i}'\left\langle\underline{A}(\lambda_j)(\Lambda W)_{\underline{\lambda_i}},\dot g\right\rangle\right|&\lesssim \sum_{i<j}|\lambda_i'|\left\lVert\underline{A}(\lambda_j)(\Lambda W)_{\underline{\lambda_i}}\right\rVert\lVert\vec g\rVert_\EE\\
    &\lesssim\frac{\mathbf d^2}{\lambda_j}\left(c_0+C_q\sum_{i<j}\left(\frac{\lambda_i}{\lambda_j}\right)^2\right)\lesssim c_0\frac{\mathbf d^2}{\lambda_j}
\end{align*}
For the fifth-to-last term, by \eqref{Ua 4}, \eqref{Ua 5} and Proposition \ref{Modulation}, 
\begin{align*}
    &\left|\left\langle\chi\left(\cdot/L\sqrt{\xi_j\lambda_{j+1}}\right)(\Lambda W)_{\underline{\lambda_j}},\frac{\mu'}{\mu}\underline{\Lambda}\dot U^a_{\underline{\mu}}-\left(a'+\frac{\nu}{\mu}a\right)\partial_a \dot U^a_{\underline{\mu}}\right\rangle\right|\\
    \leq& \left\lVert\chi\left(\cdot/L\sqrt{\xi_j\lambda_{j+1}}\right)(\Lambda W)_{\underline{\lambda_j}}\right\rVert_{L^1}\left(\frac{|\mu'|}{\mu}\left\lVert\underline{\Lambda}\dot U^a_{\underline{\mu}}\right\rVert_{L^\infty}+\left|a'+\frac{\nu}{\mu}a\right|\left\lVert\partial_a \dot U^a_{\underline{\mu}}\right\rVert_{L^\infty}\right)\\
    \lesssim&\lambda_j\lambda_{j+1}\frac{\mathbf d}{\mu^3}\ll \frac{\mathbf d^2}{\lambda_j}
\end{align*}
For the fourth and third-to-last term, same computations as in the proof of the corresponding estimate in Proposition \ref{refined modulation N=5}, we have
\begin{equation*}
    \left|\left\langle\underline{A}(\lambda_j)\left[\frac{\mu'}{\mu}\Lambda(U^a_\mu-W_\mu)-\left(a'+\frac{\nu}{\mu}a\right)\partial_a U^a_{\mu}\right],\dot g\right\rangle\right|\ll\frac{\mathbf d^2}{\lambda_j},
\end{equation*}
and 
\begin{equation*}
    \left|\left\langle\underline{A}(\lambda_j)g,\frac{\mu'}{\mu}\underline{\Lambda}\dot U^a_{\underline{\mu}}-\left(a'+\frac{\nu}{\mu}a\right)\partial_a\dot U^a_{\underline{\mu}}\right\rangle\right|\ll\frac{\mathbf d^2}{\lambda_j}.
\end{equation*}
For the second-to-last term,  the point-wise estimate \eqref{non4} gives
\begin{align}\label{U+g,W+g}
    &\left|f(U+g)-f(\mathcal{W}+g)-f(U^a_\mu)+f(W_\mu)\right|\notag\\
    \lesssim&|a| W_\mu\left(|g|^2+\sum_{i<K}W_{\lambda_i}^2+W_{\mu}|g|+\sum_{i<K}W_{\lambda_i}W_{\mu}\right).
\end{align}
Then, using the fact that $\left|(\Lambda W)_{\underline{\lambda_j}}\right|\lesssim r^{-2}$, $W_\mu\lesssim\mu^{-1}$ and Hardy's inequality, we obtain
\begin{align*}
    &\left|\left\langle\chi\left(\cdot/L\sqrt{\xi_j\lambda_{j+1}}\right)(\Lambda W)_{\underline{\lambda_j}},f(U+g)-f(\mathcal{W}+g)-f(U^a_\mu)+f(W_\mu)\right\rangle\right|\\
    \lesssim&\frac{|a|}{\mu}\int_0^\infty\left(\frac{|g|^2}{r^2}+\sum_{i<K}\frac{W_{\lambda_i}^2}{r^2}+\frac{W_\mu}{r}\frac{|g|}{r}+\sum_{i<K}\frac{W_{\lambda_i}}{r}\frac{W_\mu}{r}\right)r^3\ud r\\
    \lesssim&\frac{|a|}{\mu}=\frac{|a|}{\lambda_j}\frac{\lambda_j}{\mu}\lesssim\frac{\mathbf d^2}{\lambda_j}|a|\ll \frac{\mathbf d^2}{\lambda_j}.
\end{align*}
For the last term, by the boundedness of the operator $\underline{A}(\lambda_j)$ and \eqref{U+g,W+g}, we have
\begin{align*}
    &\left|\left\langle\underline{A}(\lambda_j)g,f(U+g)-f(\mathcal{W}+g)-f(U^a_\mu)+f(W_\mu)\right\rangle\right|\\
    \lesssim&|a|\lVert\vec g\rVert_\EE\left(\left\lVert W_\mu|g|^2\right\rVert_{L^2}+\sum_{i<K}\left\lVert W_\mu W_{\lambda_i}^2\right\rVert_{L^2}+\left\lVert W_\mu^2|g|\right\rVert_{L^2}+\sum_{i<K}\left\lVert W_{\lambda_i}W_\mu^2\right\rVert_{L^2}\right)\\
    \lesssim&|a|\mathbf d\bigg(\lVert g\rVert^2_{L^4}\lVert W_\mu\rVert_\infty+\sum_{i<K}\lVert W_\mu\rVert_{L^\infty}\lVert W_{\lambda_i}^2\rVert_{L^2}\\
    &+\lVert g\rVert_{L^4}\lVert W_\mu^2\rVert_{L^4}+\sum_{i<K}\lVert W_{\lambda_i}\rVert_{L^4}\lVert W_\mu^2\rVert_{L^4}\bigg)
    \lesssim\frac{\mathbf{d}}{\mu}|a|\ll \frac{\mathbf d^2}{\lambda_j}.
\end{align*}
Combining these estimates with  the bounds for  the remaining terms in the proof of \cite[(B.10)]{JL2023a} and arguing as in the five-dimensional case (see the proof of \eqref{dervative of beta 5}), we obtain \eqref{estimate for beta' N=4}, which completes the proof.
\end{proof}
  \section{Nonexistence of pure multi-bubbles in dimension five}
  Let $N=5$. We argue by contradiction and assume that there exists a pure $K$-bubble solution $\vec u(t)$ as $t\rightarrow+\infty$, for some $K\geq 2$. The results in Section 3 and Section 4 therefore apply. We retain the decomposition and notations introduced there.

  Let $C_1>0$ be a large constant chosen below and consider the auxiliary function
  \begin{align}\label{definition of phi}
      \phi(t):=\sum_{j\in\mathcal S}2^{-j}\xi_j(t)\beta_j(t)-C_1\sum_{j<K}\lambda_j(t)\left(\tilde{a}_j^-(t)\right)^2\notag\\
      +C_1\sum_{j<K}\lambda_j(t)\left(\tilde{a}^+_{j}(t)\right)^2+C_1 \mu(t)b(t)^2
  \end{align}
  We note  that a direct analog of this quantity was introduced in \cite{JL2023a}, inspired by a similar quantity appearing in \cite{DKM2023}.
  \begin{lemma}\label{properties of phi}
      Under the hypotheses of Proposition \ref{Modulation}, if $c_0>0$ in Proposition \ref{refined modulation N=5} is chosen sufficiently small and $C_1>0$ in \eqref{definition of phi} sufficiently large, then there exist some fixed constants $c>0$, $C>0$ such that, for all sufficiently large $t$,
      \begin{equation}\label{dervative for phi}
          \phi'(t)\geq c \mathbf d(t)^2-C|a(t)b(t)|,
      \end{equation}
      and 
      \begin{equation}\label{bounds for phi}
          |\phi (t)|\leq C\mu(t)\left(\mathbf d(t)^\frac{7}{3}+b(t)^2\right).
      \end{equation}
  \end{lemma}
  \begin{proof}
      It follows from \eqref{distance between a and tilde a}, \eqref{xi lammda}, \eqref{xi beta} and \eqref{dervative of xi} that
      \begin{align*}
          \frac{|\phi(t)|}{\mu(t)}\lesssim\sum_{j\in\mathcal{S}}\frac{\lambda_j(t)}{\mu(t)}\mathbf d(t)+\sum_{j<K}\frac{\lambda_j(t)}{\mu(t)}\mathbf d(t)^2+b(t)^2\lesssim \mathbf d(t)^\frac{7}{3}+b(t)^2.
      \end{align*}
      which is \eqref{bounds for phi}. 
      Using \eqref{estimate for mu1}, \eqref{equation for b}, \eqref{equation for tilde a}, \eqref{xi lammda} and \eqref{xi beta}, we obtain
      \begin{align}\label{lower bound for phi' N=5}
          \phi'(t)\geq& \sum_{j\in\mathcal S}2^{-j}\beta^2_j(t)+\sum_{j\in \mathcal{S}}2^{-j}\xi_{j}(t)\beta'_j(t)\notag\\
          &+2C_1\nu\sum_{j=1}^{K-1}\left((\tilde{a}^+_j(t))^2+(\tilde{a}^-_j(t))^2\right)
          +2C_1\nu b(t)^2-c_0 \mathbf{d}(t)^2
      \end{align}
      We focus on the second term of the right side. Applying \eqref{xi lammda} and \eqref{dervative of beta 5}, we have
      \begin{align*}
          \sum_{j\in \mathcal S}2^{-j}\xi_{j}(t)\beta_j'(t)\geq& \sum_{j\in \mathcal S}2^{-j}\frac{\xi_j(t)}{\lambda_{j}(t)}\Bigg\{\omega^2\left[\iota_j\iota_{j+1}\left(\frac{\lambda_{j}(t)}{\lambda_{j+1}(t)}\right)^\frac{3}{2}-\iota_j\iota_{j-1}\left(\frac{\lambda_{j-1}(t)}{\lambda_{j}(t)}\right)^\frac{3}{2}\right]\notag\\
          &-c_{0}\mathbf{d}(t)^2-C_{0}\left((\tilde{a}^+_j(t))^2+(\tilde{a}^-_j(t))^2\right)\Bigg\}\\
          \geq&\omega^2\sum_{j\in\mathcal S}2^{-j}\left(\iota_j\iota_{j+1}\left(\frac{\lambda_{j}(t)}{\lambda_{j+1}(t)}\right)^\frac{3}{2}-\iota_j\iota_{j-1}\left(\frac{\lambda_{j-1}(t)}{\lambda_{j}(t)}\right)^\frac{3}{2}\right)\\
          &-C_2\sum_{j=1}^{K-1}\left((\tilde{a}^+_j(t))^2+(\tilde{a}^-_j(t))^2\right)-c_0\mathbf{d}(t)^2.
      \end{align*}
     Same computations as \cite[(6.6)]{JL2023a} gives
     \begin{align*}
         \sum_{j\in\mathcal S}2^{-j}\left(\iota_j\iota_{j+1}\left(\frac{\lambda_{j}(t)}{\lambda_{j+1}(t)}\right)^\frac{3}{2}-\iota_j\iota_{j-1}\left(\frac{\lambda_{j-1}(t)}{\lambda_{j}(t)}\right)^\frac{3}{2}\right)\geq\sum_{j\in\mathcal S}2^{-j-1}\left(\frac{\lambda_j(t)}{\lambda_{j+1}(t)}\right)^\frac{3}{2}.
     \end{align*}
     Hence,
     \begin{align*}
         \sum_{j\in\mathcal{ S}}2^{-j}\xi_{j}(t)\beta'_j(t)\geq& 2^{-K-1}\omega^2\sum_{j\in\mathcal{S}}\left(\frac{\lambda_j(t)}{\lambda_{j+1}(t)}\right)^\frac{3}{2}\\
         &-C_2\sum_{j=1}^{K-1}\left((\tilde{a}^+_j(t))^2+(\tilde{a}^-_j(t))^2\right)-c_0\mathbf{d}(t)^2.
     \end{align*}
     Taking $C_1>C_2/2\nu$, $c_{0}>0$ small enough and using \eqref{lower bound for phi' N=5} together with \eqref{refined estimate for d}, we get \eqref{dervative for phi}.
  \end{proof}
  We next prove that $\mu(t)$ converges to some $\mu_\infty\in(0,\infty)$, using an integral estimate derived from Lemma \ref{properties of phi} and the equation for $a$.
  \begin{lemma}\label{convergence of mu}
      Under the hypotheses of Lemma \ref{properties of phi}, for all sufficiently large $t$,
      \begin{equation}\label{weighted integral estimate for d a}
          \int_t^\infty\frac{\sqrt{\mathbf d(s)^2+a(s)^2}}{\mu(s)}\ud s\lesssim\sqrt{\mathbf d(t)^2+a(t)^2}.
      \end{equation}
      \begin{equation}\label{integral estimate for d a}
          \int_t^\infty \sqrt{\mathbf d(s)^2+a(s)^2}\ud s\lesssim\mu(t)\sqrt{\mathbf d(t)^2+a(t)^2}
      \end{equation}
      Moreover, there exists $\mu_\infty\in(0,+\infty)$ such that
      \begin{equation}\label{conver of mu}
          \mu(t)\rightarrow \mu_\infty\quad \text{as}\quad t\rightarrow+\infty.
      \end{equation}
  \end{lemma}
  \begin{proof}
Let $C_2>0$  be a constant to be determined later, and set
\begin{equation*}
    \Phi(t):=C_2 a(t)^2-\frac{\phi(t)}{\mu(t)}.
\end{equation*}
By Proposition \ref{Modulation} and Lemma \ref{properties of phi}, we have
\begin{align*}
    -\mu(t)\Phi'(t)=&\phi'(t)+2C_2\nu a(t)^2-\frac{\mu'(t)}{\mu(t)}\phi(t)-2C_2a(t)\left(\mu(t)a'(t)+\nu a(t)\right)\\
    \geq& c\mathbf{d}(t)^2-C|a(t)|\mathbf d(t)+2C_2\nu a(t)^2\\
    &-C\mathbf d(t)^3-CC_2\left(a^2(t)\mathbf d(t)+|a(t)|\mathbf d(t)^2\right),
\end{align*}
where $c,C>0$ are some fixed constants independent of $C_2$. Using Young's inequality, choosing $C_2$ sufficiently large and then taking $t$ sufficiently large, we deduce that
\begin{equation}\label{Phi'}
    -\Phi'(t)\gtrsim\frac{\mathbf d(t)^2+a(t)^2}{\mu(t)}.
\end{equation}
On the other hand, from \eqref{bounds for phi} and using the fact that $|b(t)|\lesssim\mathbf d(t)$,
\begin{equation}\label{bounds for Phi}
    \left|\Phi(t)\right|\lesssim \mathbf d(t)^2+a(t)^2\rightarrow0,\quad \text{as}\quad t\rightarrow\infty.
\end{equation}
Consequently, from \eqref{Phi'} and \eqref{bounds for Phi}, $\Phi(t)$ is non-increasing and $\Phi(t)\geq 0$ for all sufficiently large $t$. Since $K\geq 2$, we have $\mathbf d(t)>0$. It follows from \eqref{Phi'} that
\begin{equation*}
    \Phi(t)\geq \Phi(t+1)+C\int_t^{t+1}\frac{\mathbf d(s)^2+a(s)^2}{\mu(s)}\ud s>0,
\end{equation*}
for all $t$ sufficiently large. Using \eqref{Phi'} and \eqref{bounds for Phi} again, we have
\begin{equation}
    -\frac{\ud}{\ud t}\sqrt{\Phi(t)}=\frac{-\Phi'(t)}{2\sqrt{\Phi(t)}}\gtrsim\frac{\mathbf d(t)^2+a(t)^2}{\mu(t)\sqrt{\mathbf d(t)^2+a(t)^2}}= \frac{\sqrt{\mathbf d(t)^2+a(t)^2}}{\mu(t)}.
\end{equation}
Integrating over $[t,t_2]$, with $t_2>t$ and $t$ sufficiently large, we obtain
\begin{equation*}
    \int_t^{t_2}\frac{\sqrt{\mathbf d(s)^2+a(s)^2}}{\mu(s)}\ud s\lesssim\sqrt{\Phi (t)}-\sqrt{\Phi(t_2)}
\end{equation*}
Setting $t_2\rightarrow\infty$ and using \eqref{bounds for Phi} gives
\begin{equation*}
    \int_t^\infty\frac{\sqrt{\mathbf d(s)^2+a(s)^2}}{\mu(s)}\ud s\lesssim\sqrt{\Phi(t)}\lesssim\sqrt{\mathbf d(t)^2+a(t)^2},
\end{equation*}
which is \eqref{weighted integral estimate for d a}. Then from \eqref{estimate for mu1} and \eqref{weighted integral estimate for d a}, for all $t_2\geq t$ sufficiently large,
\begin{equation}
    \int^{t_2}_t\left|\frac{\mu'(s)}{\mu(s)}\right|\ud s\lesssim\int_t^{t_2}\frac{\mathbf d(s)}{\mu(s)}\ud s\lesssim\sqrt{\mathbf d(t)^2+a(t)^2}.
\end{equation}
In particular, setting $t_2\rightarrow\infty$, we obtain $\left(\log \mu\right)'\in L^1(T,\infty)$ for some $T$ sufficiently large. Thus, $\log \mu(t)$ converges to a finite number as $t\rightarrow\infty$, which implies 
\begin{equation*}
    \mu(t)\rightarrow \mu_\infty\in(0,+\infty),
\end{equation*}
 which is \eqref{conver of mu}. Finally, for all sufficiently large $T$, by the convergence of $\mu(t)$, we have
 \begin{equation*}
     \frac{1}{2}\mu_\infty\leq \mu(t)\leq 2\mu_\infty,\quad \text{for all}\quad t\geq T,
 \end{equation*}
 which combining with \eqref{weighted integral estimate for d a} gives
 \begin{equation*}
      \int_t^\infty \sqrt{\mathbf d(s)^2+a(s)^2}\ud s\leq 4\mu(t)\int_t^\infty\frac{\sqrt{\mathbf d(s)^2+a(s)^2}}{\mu(s)}\ud s\lesssim\mu(t)\sqrt{\mathbf d(t)^2+a(t)^2},
 \end{equation*}
 which is \eqref{integral estimate for d a}.
  \end{proof}
  \begin{proof}[Proof of Theorem \ref{Main theorem} in dimension five] Fix $T>0$ sufficiently large so that the estimates of Section 3, Section 4 and Section 5 hold for all $t\geq T$ and 
  \begin{equation}\label{mu muinfty}
      \frac{1}{2}\mu_\infty\leq \mu(t)\leq 2\mu_\infty.
  \end{equation}
Set
\begin{equation}\label{definition of H}
    H(t):=\int_t^\infty \mathbf d(s)^2 \ud s.
\end{equation}
By \eqref{integral estimate for d a} and the fact that $\mathbf d(t)\rightarrow 0$, we have
\begin{equation}\label{H tends to 0}
    0<H(t)\lesssim\int_t^\infty \mathbf d(s)\ud s\lesssim \mu_\infty\sqrt{\mathbf d(t)^2+a(t)^2}\rightarrow 0\quad \text{as}\quad t\rightarrow\infty.
\end{equation}
\textbf{Step 1:} We first estimate $b(t)$. By direct computation, for $t_2>t\geq T$,
\begin{equation}\label{explict formula for b}
    b(t)=e^{-\nu \int^{t_2}_t\frac{1}{\mu(\tau)}\ud \tau}b(t_2)-\int_t^{t_2}e^{-\nu\int^s_t\frac{1}{\mu(\tau)}\ud \tau}\left(b'(s)-\frac{\nu}{\mu(s)}b(s)\right)\ud s.
\end{equation}
Since $\left|b(t_{2})\right|\lesssim \mathbf d(t_2)\rightarrow 0$ and from \eqref{mu muinfty},
\begin{equation*}
    e^{-\nu\int^s_t\frac{1}{\mu(\tau)}\ud \tau}\leq e^{-\frac{\nu}{2\mu_\infty}(s-t)}\quad \text{for all}\quad s\geq t\geq T,
\end{equation*}
setting $t_{2}\rightarrow\infty$ in \eqref{explict formula for b} and using \eqref{equation for b}, we have
\begin{equation}\label{bounds for b}
    \left|b(t)\right|\lesssim\int_t^\infty e^{-\nu\int^s_t\frac{1}{\mu(\tau)}\ud \tau}\frac{\mathbf d(s)^2}{\mu(s)}\ud s\lesssim\frac{1}{\mu_\infty}\int_t^\infty e^{-\frac{\nu}{2\mu_\infty}(s-t)}\mathbf d(s)^2\ud s\lesssim\frac{H(t)}{\mu_\infty}.
\end{equation}
Integrating the above inequality and applying the Tonelli's theorem gives
\begin{align*}
    \int^\infty_t\left|b(s)\right|\ud s&\lesssim\frac{1}{\mu_\infty}\int_t^\infty\int_s^\infty e^{-\frac{\nu}{2\mu_\infty}(\tau-s)}\mathbf d(\tau)^2\ud \tau \ud s\\
    &=\frac{1}{\mu_\infty}\int_t^\infty \mathbf d(\tau)^2\left(\int_t^\tau e^{-\frac{\nu}{2\mu_\infty}(\tau-s)}\ud s\right)\ud \tau\\
    &\lesssim\int_t^\infty\mathbf d(\tau)^2\ud \tau=H(t).
\end{align*}
Consequently, from \eqref{estimate for d a}, 
\begin{equation}\label{bounds for integral of ab}
    \int_t^\infty\left|a(s)b(s)\right|\ud s\leq\sup_{s\geq t}|a(s)|\int_t^\infty|b(s)|\ud s\lesssim\sup_{s\geq t}|a(s)|H(t)=o(H(t)).
\end{equation}
\textbf{Step 2:} We now prove the main conclusion.  By \eqref{estimate for d a} and \eqref{bounds for phi}, $\phi(t)\rightarrow 0$ as $t\rightarrow\infty$. Using \eqref{bounds for integral of ab} and  integrating \eqref{dervative for phi} from $t$ to $\infty$, we obtain
\begin{equation}
    -\phi(t)\geq c H(t)-C\int_t^\infty \left|a(s)b(s)\right|\ud s\geq \frac{c}{2}H(t),\quad t\geq T,
\end{equation}
provided $T>0$ is chosen sufficiently large. Hence, from \eqref{bounds for phi}, \eqref{bounds for b} and \eqref{mu muinfty}, we deduce that
\begin{equation}
    H(t)\lesssim-\phi(t)\lesssim \mu(t)\left(\mathbf d(t)^\frac{7}{3}+b(t)^2\right)\lesssim\mu_\infty\mathbf d(t)^{\frac{7}{3}}+\frac{H(t)^2}{\mu_\infty}.
\end{equation}
Using \eqref{H tends to 0} and taking $T>0$ sufficiently large, we have
\begin{equation}\label{bounds for H}
    H(t)\lesssim\mu_\infty \mathbf d(t)^\frac{7}{3},\quad t\geq T.
\end{equation}
Since $H(t)>0$, if follows from its definition \eqref{definition of H} and the bounds \eqref{bounds for H} that
\begin{equation*}
    H'(t)=-\mathbf d(t)^2\leq -C\mu^{-\frac{6}{7}}_\infty H(t)^\frac{6}{7},\quad t\geq T,
\end{equation*}
where $C>0$ is some fixed constant. Hence,
\begin{equation*}
    \frac{\ud}{\ud t}H(t)^\frac{1}{7}=\frac{1}{7}H(t)^{-\frac{6}{7}}H'(t)\leq -\frac{C}{7}\mu_\infty^{-\frac{6}{7}}.
\end{equation*}
Integrating from $T$ to $t$ yields
\begin{equation*}
    0<H(t)^\frac{1}{7}\leq H(T)^\frac{1}{7}-\frac{C}{7}\mu^{-\frac{6}{7}}_\infty(t-T),\quad t\geq T.
\end{equation*}
For $t$ sufficiently large, this leads to a contradiction and completes the proof in dimension five.
  \end{proof}
  \section{Nonexistence of pure multi-bubbles in dimension four}
  We now turn to the case $N=4$. Suppose that there exists a pure $K$-bubble solution $\vec u(t)$ as $t\rightarrow +\infty$, for some $K\geq 2$. Throughout this section, we use the decomposition and estimates established in Section 3 and Section 4.

 Due to the fact that some of the estimates in Proposition \ref{refined modulation N=4} hold only under the additional assumption \eqref{additional assum on d}, we were not able to adapt to the current setting the proof for $N=5$ given in the previous section. We will provide a different proof, using some of the ideas in \cite[B.2]{JL2023a} and \cite[Section 5]{JL2025}.

  \begin{lemma}\label{properties of zeta}
      Let $\alpha>0$ be a constant to be fixed later. For all sufficiently large $t$, the function
      \begin{equation}\label{definition of zeta}
\zeta(t):=\alpha\int_t^\infty\exp\left(-\nu\int_t^s\frac{\ud \tau}{\mu(\tau)}\right)\frac{\mathbf{d}(s)^2}{\mu(s)}\ud s,
      \end{equation}
  is well-defined  and strictly positive. Moreover,
  \begin{equation}\label{equation for zeta}
      \zeta(t)\rightarrow 0,\quad \zeta'(t)=\frac{\nu}{\mu(t)}\zeta(t)-\frac{\alpha}{\mu(t)}\mathbf d(t)^2,
  \end{equation}
  and for $t$ large enough,
  \begin{equation}\label{a,b,zeta}
      \left|a(t)b(t)\right|+b(t)^2\leq \zeta(t).
  \end{equation}
   \end{lemma}
  \begin{proof}
      From \eqref{estimate for d a}, we have
      \begin{equation*}
          0<\frac{\mu(t)}{t}\rightarrow 0,\qquad \text{as}\ t\rightarrow\infty,
      \end{equation*}
      this implies
    \begin{equation*}
        \int_t^\infty\frac{\ud s}{\mu(s)}=+\infty.
    \end{equation*}
    Consequently, 
    \begin{align*}
        \int_t^\infty \exp\left(-\nu\int_t^s\frac{\ud \tau}{\mu(\tau)}\right)\frac{\ud s}{\mu(s)}=&\int_t^\infty \exp \left(-\nu\int_t^s\frac{\ud \tau}{\mu(\tau)}\right)\ud \left(\int_t^s\frac{\ud \tau}{\mu(\tau)}\right)\\
        =&\int_0^\infty \exp(-\nu s)\ud s=\frac{1}{\nu}.
    \end{align*}
 Since $\mathbf d(t)>0$ and $\mathbf d(t)\rightarrow 0$, it follows that
    \begin{equation*}
        0<\zeta(t)\leq \sup_{s\geq t}\mathbf d(s)^2\cdot\alpha \int_t^\infty \exp\left(-\nu\int_t^s\frac{\ud \tau}{\mu(\tau)}\right)\frac{\ud s}{\mu(s)}\leq \frac{\alpha}{\nu}\sup_{s\geq t}\mathbf d(s)^2\rightarrow 0.
    \end{equation*}
  
 Differentiating \eqref{definition of zeta} yields \eqref{equation for zeta}.

 Next, using the fact that $b(t)\rightarrow 0$, we have
 \begin{equation*}
     b(t)=-\int_t^\infty \exp\left(-\nu\int_t^s\frac{\ud \tau}{\mu(\tau)}\right)\left(b'(s)-\frac{\nu}{\mu(s)}b(s)\right)\ud s,
 \end{equation*}
 Hence, by \eqref{equation for b},
 \begin{equation*}
     \left|b(t)\right|\leq C\int_t^\infty\exp\left(-\nu\int_t^s\frac{\ud \tau}{\mu(\tau)}\right)\frac{\mathbf{d}(s)^2}{\mu(s)}\ud s\leq \frac{C}{\alpha}\zeta(t).
 \end{equation*}
 As $a(t),b(t)\rightarrow 0$, we deduce that
 \begin{equation*}
     |a(t)b(t)|+b(t)^2\leq\frac{C}{\alpha}\left(|a(t)|+|b(t)|\right)\zeta(t)\leq\zeta(t),
 \end{equation*}
 for $t$ sufficiently large, which proves \eqref{a,b,zeta}.
 \end{proof}
  Set
  \begin{equation}
      \mathbf {d}_{\mathrm{par}}(t):=\sqrt{\sum_{j\in\mathcal S}\frac{\lambda_j(t)}{\lambda_{j+1}(t)}+\sum_{j<K}\left((\tilde{a}_{j}^-(t))^2+(\tilde{a}_{j}^+(t))^2\right)+\zeta(t)}
  \end{equation}
  By \eqref{refined estimate for d} and Lemma \eqref{properties of zeta}, we have
  \begin{equation}\label{d and dpar}
      \mathbf d(t)^2\leq C_{E}\mathbf d_{\mathrm{par}}(t)^2,\quad \mathbf d_{\mathrm{par}}(t)>0,\quad \mathbf d_{\mathrm{par}}(t)\rightarrow0.
  \end{equation}
  Let $C_1\geq 2$ be a constant to be chosen sufficiently large below.
 For $j<K$, define
  \begin{equation*}
      \mathcal U_{2j-1}(t):=C_1^{-(2j-1)}\left((\tilde{a}_{j}^-(t))^2+(\tilde{a}_{j}^+(t))^2\right),
  \end{equation*}
  and
  \begin{equation*}
      \mathcal U_{2j}(t):=\left\{
      \begin{aligned}
          &C_1^{-2j}\frac{\xi_j(t)}{\lambda_{j+1}(t)},\quad j\in \mathcal S,\\
          &0,\qquad\qquad\quad j\notin \mathcal S.
      \end{aligned}
      \right.
  \end{equation*}
  Finally, set
  \begin{equation*}
      \mathcal U_{2K-1}(t):=C_{1}^{-(2K-1)}\zeta(t),\quad \mathcal U(t):=\max_{1\leq \ell\leq 2K-1}\mathcal U_{\ell}(t).
  \end{equation*}
  We have the following lemma.
  \begin{lemma}
      For all sufficiently large $t$,
      \begin{equation}\label{u simeq dpar}
          \mathcal U(t)\simeq \mathbf d_{\mathrm{par}}(t)^2,
      \end{equation}
      with constants depending only on $C_1$ and $K$. In particular, 
      \begin{equation}\label{U to 0}
          \mathcal U(t)>0\quad \text{and}\quad \mathcal U(t)\rightarrow 0\quad \text{as}\quad t\rightarrow+\infty.
      \end{equation}
      Moreover, if $0<\alpha\leq \nu/8C_E$, then
      \begin{equation}\label{U2K-1=U}
          \mathcal U_{2K-1}(t)=\mathcal U(t)\quad \implies\quad \zeta'(t)\geq\frac{\nu}{2\mu(t)}\zeta(t)>0.
      \end{equation}
  \end{lemma}
  \begin{proof}
      By \eqref{estimate for d a} and \eqref{xi,lam_j,lam_j+1}, we have
      \begin{equation*}
          \left|\frac{\xi_j(t)}{\lambda_{j+1}(t)}-\frac{\lambda_j(t)}{\lambda_{j+1}(t)}\right|=o\left(\mathbf d_{\mathrm{par}}(t)^2\right),
      \end{equation*}
      uniformly for $j<K$. It then follows from the definition that 
      \[
      \mathcal U(t)\leq 2\mathbf d_{\mathrm{par}}(t)^2,
      \]
      for all  sufficiently large $t$. 

      Conversely, using \eqref{xi,lam_j,lam_j+1} again,  we obtain
      \begin{align*}
           \mathbf {d}_{\mathrm{par}}(t)^2&=\sum_{j\in\mathcal S}\frac{\xi_j(t)}{\lambda_{j+1}(t)}+\sum_{j<K}\left((\tilde{a}_{j}^-(t))^2+(\tilde{a}_{j}^+(t))^2\right)+\zeta(t)+o\left(\mathbf d_{\mathrm{par}}(t)^2\right)\\
           &\leq \left(\sum_{\ell=1}^{2K-1}C_{1}^\ell\right)\mathcal{U}(t)+o\left(\mathbf d_{\mathrm{par}}(t)^2\right).
      \end{align*}
    Absorbing the error term gives
      \begin{equation*}
          \mathbf d_{\mathrm{par}}(t)^2\leq 2\left(\sum_{\ell=1}^{2K-1}C_{1}^\ell\right)\mathcal{U}(t)
      \end{equation*}
      for all sufficiently large $t$. This proves \eqref{u simeq dpar}, and  \eqref{U to 0} follows from \eqref{d and dpar}. 

      Suppose now that $\mathcal U_{2K-1}(t)=\mathcal{U}(t)$, arguing as above, we obtain
      \begin{align*}
          \mathbf d_{\mathrm{par}}(t)^2&\leq \left(1+\sum_{\ell=1}^{2K-2}C_1^{-\ell}\right)\zeta(t)+o\left(\mathbf d_{\mathrm{par}}(t)^2\right)\\
          &\leq \left(1+\frac{1}{C_1-1}\right)\zeta(t)+o\left(\mathbf d_{\mathrm{par}}(t)^2\right),
      \end{align*}
      Since $C_1\geq 2$, absorbing the error term yields
      \[
      \mathbf d_{\mathrm{par}}(t)^2\leq 4\zeta(t),
      \]
      for all sufficiently large $t$. Combining this with \eqref{d and dpar}, we deduce that
      \[
      \mathbf d(t)^2\leq 4C_{E}\zeta(t).
      \]
    Hence, if $0<\alpha\leq \nu/8C_E$, \eqref{equation for zeta} gives
      \begin{equation*}
          \zeta'(t)\geq \frac{\nu}{\mu(t)}\zeta(t)-\frac{4\alpha C_E}{\mu(t)}\zeta(t)\geq \frac{\nu}{2\mu(t)}\zeta(t)>0,
      \end{equation*}
    which proves \eqref{U2K-1=U}.
  \end{proof}
  \begin{remark}
      In the sequel, we fix $0<\alpha\leq \nu/8C_E$.
  \end{remark}
  Following the terminology of \cite[Appendix B.2]{JL2023a}, we introduce two $ignition\ conditions$ adapted to the present setting, distinguishing between the cases where a spectral component or a same-sign interaction is dominant.
\begin{definition}[Ignition conditions]\label{definition of ignition conditions}
Let $t_0$ belong to the modulation interval.
    \begin{itemize}[leftmargin=1.5em]
        \item \textbf{Spectral ignition:} For $j<K$, we say that the spectral ignition condition holds at $t_0$ if 
        \begin{equation}\label{spectral ignition}
            \left(\tilde{a}^-_j(t_0)\right)^2\geq \frac{1}{3}\left(\left(\tilde{a}^+_j(t_0)\right)^2+\left(\tilde{a}^-_j(t_0)\right)^2\right).
        \end{equation}
        \item \textbf{Interaction ignition:} For $j\in \mathcal S$, we say that the interaction ignition condition holds at $t_0$ if $0<\xi_j(t_0)<\lambda_{j+1}(t_0)$ and 
        \begin{equation}\label{interaction ignition}
            \beta_j(t_0)\leq c_{2}\sqrt{\frac{\xi_j(t_0)}{\lambda_{j+1}(t_0)}\log\frac{\lambda_{j+1}(t_0)}{\xi_{j}(t_0)}}
        \end{equation}
    \end{itemize}
    here $c_2>0$ is a constant to be chosen below.
\end{definition}
\begin{lemma}[Spectral ignition for $j>1$]\label{spectral ignition lemma}
If $\eta>0$ is sufficiently small, then the following is true. 
 Let $1<j<K$, $1\leq B\leq 4^{2K}$, and let $[s,t_0]$ be a time interval such that
 $\mathbf d_{\mathrm{par}}(t)\leq \eta$ for all $t\in[s,t_0]$. Assume the spectral ignition condition \eqref{spectral ignition} holds at $t_0$, together with 
 \begin{equation}\label{initial assumption on U_2j-1}
     \mathcal{U}_{2j-1}(t_0)>0,\qquad \mathcal U(t_0)\leq B\mathcal U_{2j-1}(t_0),
 \end{equation}
 and 
 \begin{equation}\label{initial UiU2j-1}
     \mathcal U_i(t)\leq \mathcal U_{2j-1}(t),\quad\forall\ i<2j-1,\ t\in[s,t_0] .
 \end{equation}
 Then for all $t\in[s,t_0]$,
 \begin{equation}\label{U(t)leq 4BU2j-1}
     \mathcal{U}(t)\leq 4B \mathcal U_{2j-1}(t),
 \end{equation}
 \begin{equation}\label{U2j-1 t 1/3 t_0}
     \mathcal{U}_{2j-1}(t)\geq \frac{1}{3}\mathcal U_{2j-1}(t_0),
 \end{equation}
 and
 \begin{equation}\label{lammdak t t_0}
     \frac{3}{4}\lambda_k(t_0)\leq \lambda_k(t)\leq\frac{4}{3}\lambda_k(t_0),\quad \forall\ j\leq k\leq K.
 \end{equation}
 Moreover,
 \begin{equation}\label{length of interval}
     t_0-s\lesssim \mu(t_0)\eta^2,
 \end{equation}
 where the constant depends only on $K$, $C_1$, $\alpha$, $C_E$, $C_0$ and $B$.
\end{lemma}
\begin{proof}
    By \eqref{spectral ignition}, \eqref{initial assumption on U_2j-1} and continuity, there exists  $s\leq\tau<t_0$ such that the following estimates hold for all $t\in[\tau,t_0]$:
    \begin{equation}\label{bootstrap assumption 1 for odd}
        \mathcal U(t)\leq 8 B\mathcal U_{2j-1}(t),
    \end{equation}
    \begin{equation}\label{bootstrap assumption 2 for odd}
        \left(\tilde{a}_j^-(t)\right)^2\geq \frac{1}{8}\left(\left(\tilde{a}_j^+(t)\right)^2+\left(\tilde{a}^-_j(t)\right)^2\right),
    \end{equation}
    \begin{equation}\label{bootstrap assumption 3 for odd}
        \frac{1}{2}\lambda_k(t_0)\leq \lambda_k(t)\leq 2\lambda_k(t_0),\quad \forall\ j\leq k\leq K.
    \end{equation}
    Set
    \begin{equation*}
        t_*:=\min\left\{\tau\in[s,t_0]\ |\ \eqref{bootstrap assumption 1 for odd},\ \eqref{bootstrap assumption 2 for odd},\ \eqref{bootstrap assumption 3 for odd}\ \mathrm{hold}\ \mathrm{on}\ [\tau,t_0]\right\}.
    \end{equation*}
    By continuity, the bootstrap estimates hold on $[t_*,t_0]$. We shall prove that $t_*=s$ by improving these estimates.

 \textbf{Step 1.}   By \eqref{u simeq dpar}, \eqref{bootstrap assumption 1 for odd} and \eqref{bootstrap assumption 2 for odd},
    \begin{align}\label{dpar aj-}
        \mathbf d_{\mathrm{par}}(t)\lesssim\sqrt{\mathcal U(t)}\lesssim\sqrt{\mathcal U_{2j-1}(t)}\lesssim\left|\tilde{a}_j^-(t)\right|,
    \end{align}
    where the constants depend only on $C_1$, $B$ and $K$. In particular, since $\mathbf d_{\mathrm{par}}(t)>0$, $\tilde{a}_j^-(t)$ does not vanish on $[t_*,t_0]$.  Using \eqref{equation for tilde a}, \eqref{d and dpar} and \eqref{dpar aj-}, we obtain
    \begin{align}\label{equation for |a-|}
        \frac{\ud}{\ud t}\left|\tilde{a}_j^-(t)\right|&\leq-\frac{\nu}{\lambda_j(t)}\left|\tilde{a}_j^-(t)\right|+\frac{C}{\lambda_j(t)}\mathbf d(t)^2\notag\\
        &\leq -\frac{\nu}{\lambda_j(t)}\left|\tilde{a}_j^-(t)\right|+\frac{C}{\lambda_{j}(t)}\left|\tilde{a}^-_j(t)\right|^2\\
        &\leq-\frac{\nu}{2\lambda_j(t)}\left|\tilde{a}_j^-(t)\right|,\notag
    \end{align}
    where the last inequality follows from $\left|\tilde{a}^-_j\right|\leq \mathbf d_{\mathrm{par}}\leq \eta$ provided that $\eta>0$ is small enough. Consequently,
\begin{equation}
    \frac{\ud }{\ud t}\left|\tilde{a}^-_j(t)\right|^2\leq-\frac{\nu}{\lambda_j(t)}\left|\tilde{a}_{j}^-(t)\right|^2.
\end{equation}
Integrating \eqref{equation for |a-|} from $t$ to $t_0$ and using \eqref{dpar aj-}, we obtain
\begin{equation*}
    \int_t^{t_0}\frac{\mathbf d_{\mathrm{par}}(\sigma)}{\lambda_j(\sigma)}\ud \sigma\lesssim\int_t^{t_0}\frac{\left|\tilde{a}_j^-(\sigma)\right|}{\lambda_j(\sigma)}\ud \sigma\leq\frac{2}{\nu}\left(\left|\tilde{a}^-_j(t)\right|-\left|\tilde{a}_j^-(t_0)\right|\right)\lesssim\left|\tilde{a}^-_j(t)\right|.
\end{equation*}
Same computation yields
\begin{equation}\label{dpar lamj}
    \int_t^{t_0}\frac{\mathbf d_{\mathrm{par}}(\sigma)^2}{\lambda_j(\sigma)}\ud \sigma\lesssim\left|\tilde{a}_j^-(t)\right|^2.
\end{equation}
In view of \eqref{bootstrap assumption 3 for odd}, we have
\begin{equation}\label{integral estimate for dpar}
    \int_t^{t_0}\mathbf d_{\mathrm{par}}(\sigma)\ud \sigma\lesssim\lambda_j(t_0)\mathbf d_{\mathrm{par}}(t),
\end{equation}
and
\begin{equation}\label{dpar2 lamj}
     \int_t^{t_0}\mathbf d_{\mathrm{par}}(\sigma)^2\ud \sigma\lesssim\lambda_j(t_0)\mathbf d_{\mathrm{par}}(t)^2.
\end{equation}
Integrating the equation for $\tilde{ a}^+_j(t)$ (see \eqref{equation for tilde a}) from $t$ to $t_0$, we obtain
\begin{align}\label{estimate for aj+}
    \left|\tilde{a}^+_j(t)\right|&\leq e^{-\nu\int_t^{t_0}\frac{\ud \sigma}{\lambda_j(\sigma)}}\left|\tilde{a}^+_j(t_0)\right|+C\int_t^{t_0}e^{-\nu\int_t^\sigma\frac{\ud s}{\lambda_j(s)}}\frac{\mathbf d(\sigma)^2}{\lambda_j(\sigma)}\ud \sigma\notag\\
    &\leq \left|\tilde{a}^+_j(t_0)\right|+C\int_t^{t_0}\frac{\mathbf d_{\mathrm{par}}(\sigma)^2}{\lambda_j(\sigma)}\ud \sigma\\
    &\leq \left|\tilde{a}^+_j(t_0)\right|+C\left|\tilde{a}_j^-(t)\right|^2,\notag
\end{align}
where the last inequality follows from \eqref{dpar lamj}. By the spectral ignition \eqref{spectral ignition},
\begin{equation*}
    \left|\tilde{a}^+_j(t_0)\right|\leq \sqrt{2}\left|\tilde{a}_j^-(t_0)\right|.
\end{equation*}
On the other hand, \eqref{equation for |a-|} implies that
\begin{equation*}
    \left|\tilde{a}_j^-(t)\right|\geq \left|\tilde{a}^-_j(t_0)\right|,\quad \forall\ t\in[t_*,t_0].
\end{equation*}
Combining these two estimates with \eqref{estimate for aj+}, we deduce that
\begin{equation*}
    \left|\tilde{a}^+_j(t)\right|\leq \sqrt{2}\left|\tilde{a}^-_j(t)\right|+C\left|\tilde{a}_j^-(t)\right|^2.
\end{equation*}
Taking $\eta>0$ sufficiently small, we obtain
\[
\left|\tilde{a}_j^+(t)\right|\leq \sqrt{3}\left|\tilde{a}^-_j(t)\right|,
\]
and hence
\[
\left(\tilde{a}_j^-(t)\right)^2\geq \frac{1}{4}\left(\left(\tilde{a}_j^+(t)\right)^2+\left(\tilde{a}^-_j(t)\right)^2\right),
\] 
which improves \eqref{bootstrap assumption 2 for odd}. In addition,
\begin{align*}
    \left(\tilde{a}_j^+(t)\right)^2+\left(\tilde{a}^-_j(t)\right)^2\geq \left(\tilde{a}^-_j(t)\right)^2\geq \left(\tilde{a}^-_j(t_0)\right)^2\geq \frac{1}{3}\left(\left(\tilde{a}^+_j(t_0)\right)^2+\left(\tilde{a}^-_j(t_0)\right)^2\right),
\end{align*}
which proves \eqref{U2j-1 t 1/3 t_0} on $[t_*,t_0]$.

\textbf{Step 2.} For any $j\leq k\leq K$, from \eqref{estimate for mu1}, \eqref{d and dpar} and \eqref{integral estimate for dpar}, we have
\begin{align}\label{lamdak-sim-lamdat0}
    \frac{\left|\lambda_k(t)-\lambda_k(t_0)\right|}{\lambda_k(t_0)}&\lesssim\frac{1}{\lambda_k(t_0)}\int_t^{t_0}\mathbf d_{\mathrm{par}}(s)\ud s\notag\\
    &\lesssim\frac{\lambda_j(t_0)}{\lambda_k(t_0)}\mathbf d_{\mathrm{par}}(t)\lesssim\eta.
\end{align}
Thus, for $\eta>0$ sufficiently small,  \eqref{bootstrap assumption 3 for odd} improves to \eqref{lammdak t t_0} on $[t_*,t_0]$.

We next estimate $\mathcal U_\ell(t)$ for $\ell>2j-1$. Note that \eqref{initial assumption on U_2j-1} and \eqref{U2j-1 t 1/3 t_0} yield
\begin{equation*}
    \mathcal U(t_0)\leq B\mathcal U_{2j-1}(t_0)\leq 3B\mathcal U_{2j-1}(t).
\end{equation*}
In particular, by \eqref{u simeq dpar} and \eqref{bootstrap assumption 1 for odd},
\begin{equation*}
    \mathbf d_{\mathrm{par}}(t_0)^2+\mathbf d_{\mathrm{par}}(t)^2\lesssim B\mathcal U_{2j-1}(t).
\end{equation*}
For all $k<K$, it follows from \eqref{equation for tilde a} and \eqref{d and dpar} that
\begin{equation}\label{estimate of derivative of ak+ ak-}
    \left|\frac{\ud}{\ud t}\left(\left(\tilde{a}^+_k(t)\right)^2+\left(\tilde{a}^-_{k}(t)\right)^2\right)\right|\lesssim\frac{\mathbf d_{\mathrm{par}}(t)^2}{\lambda_k(t)}.
\end{equation}
Thus, for $j<k<K$, by \eqref{bootstrap assumption 3 for odd} and \eqref{dpar2 lamj}
\begin{align*}
    \left|\mathcal U_{2k-1}(t)-\mathcal U_{2k-1}(t_0)\right|&\lesssim\int_t^{t_0}\frac{\mathbf d_{\mathrm{par}}(\tau)^2}{\lambda_k(\tau)}\ud \tau\\
    &\lesssim\frac{1}{\lambda_k(t_0)}\int_t^{t_0}\mathbf d_{\mathrm{par}}(\tau)^2\ud \tau\notag\\
    &\lesssim\frac{\lambda_j(t_0)}{\lambda_k(t_0)}\mathbf d_{\mathrm{par}}(t)^2\lesssim\eta^2\mathbf d_{\mathrm{par}}(t)^2,
\end{align*}
where we have used
\[
\frac{\lambda_j(t_0)}{\lambda_{k}(t_0)}\leq\frac{\lambda_j(t_0)}{\lambda_{j+1}(t_0)}\lesssim\mathbf d(t_0)^2\lesssim\eta^2.
\]
It follows that, for $j<k<K$,
\begin{align}\label{U2k-1u2j-1}
    \mathcal U_{2k-1}(t)\leq \mathcal U_{2k-1}(t_0)+C\eta^2\mathbf d_{\mathrm{par}}(t)^2
    \leq B(3+C\eta^2)\mathcal U_{2j-1}(t).
\end{align}
For $j\leq k<K$ with $k\in\mathcal S$,  \eqref{bootstrap assumption 3 for odd} and \eqref{lamdak-sim-lamdat0} imply that
\begin{equation*}
    \left|
\frac{\lambda_k(t)}{\lambda_{k+1}(t)}-\frac{\lambda_k(t_0)}{\lambda_{k+1}(t_0)}\right|\lesssim\eta \frac{\lambda_k(t_0)}{\lambda_{k+1}(t_0)}.
\end{equation*}
Recall also that, by \eqref{xi,lam_j,lam_j+1} and \eqref{d and dpar},
\begin{equation*}
    \left|\frac{\xi_k(t)}{\lambda_{k+1}(t)}-\frac{\lambda_k(t)}{\lambda_{k+1}(t)}\right|\lesssim\frac{\mathbf d(t)^2}{\log(\lambda_{k+1}(t)/\lambda_{k}(t))}\lesssim\frac{\mathbf d_{\mathrm{par}}(t)^2}{\log(1/\eta)}.
\end{equation*}
Combining these estimates, we obtain for all $j\leq k< K$ with $k\in \mathcal S$,
\begin{align}\label{U2kU2j-1}
    \mathcal U_{2k}(t)=C_{1}^{-2k}\frac{\xi_k(t)}{\lambda_{k+1}(t)}&\leq C_1^{-2k}\frac{\lambda_k(t)}{\lambda_{k+1}(t)}+\frac{C}{\log(1/\eta)}\mathbf d_{\mathrm{par}}(t)^2\notag\\
    &\leq C_1^{-2k}(1+C\eta)\frac{\xi_k(t_0)}{\lambda_{k+1}(t_0)}+\frac{C}{\log(1/\eta)}\left(\mathbf d_{\mathrm{par}}(t_{0})^2+\mathbf d_{\mathrm{par}}(t)^2\right)\notag\\
    &\leq (1+C\eta)\mathcal U(t_0)+\frac{C}{\log(1/\eta)}\left(\mathbf d_{\mathrm{par}}(t_0)^2+\mathbf d_{\mathrm{par}}(t)^2\right)\notag\\
    &\leq B\left(3+\frac{C}{\log (1/\eta)}\right)\mathcal U_{2j-1}(t).
\end{align}

Finally, by Lemma \ref{properties of zeta} and \eqref{dpar2 lamj}, we have
\begin{align*}
    \zeta(t)-\zeta(t_0)&=-\int_t^{t_0}\left(\frac{\nu}{\mu(\tau)}\zeta(\tau)-\frac{\alpha}{\mu(\tau)}\mathbf d(\tau)^2\right)\ud \tau\\
    &\leq \alpha\int_t^{t_0}\frac{\mathbf d(\tau)^2}{\mu(\tau)}\ud \tau\\
    &=\alpha\int_t^{t_0}\frac{\lambda_j(\tau)}{\mu(\tau)}\frac{\mathbf d(\tau)^2}{\lambda_j(\tau)}\ud \tau\\
    &\lesssim\eta^2\int_t^{t_0}\frac{\mathbf d_{\mathrm{par}}(\tau)^2}{\lambda_j(\tau)}\ud \tau\lesssim\eta^2\mathbf d_{\mathrm{par}}(t)^2,
\end{align*}
where we have used $\lambda_j/\mu\lesssim\mathbf d^2\lesssim\eta^2$. It follows that
\begin{equation}\label{U2K-1u2j-1}
    \mathcal U_{2K-1}(t)\leq \mathcal U_{2K-1}(t_0)+C\eta^2\mathbf d_{\mathrm{par}}(t)^2\leq B(3+C\eta^2)\mathcal U_{2j-1}(t).
\end{equation}
Using \eqref{initial UiU2j-1}, \eqref{U2k-1u2j-1}, \eqref{U2kU2j-1} and \eqref{U2K-1u2j-1}, and recalling  that $\mathcal U_{2k}(t)=0$ for $k\notin \mathcal S$, we obtain
\begin{equation*}
    \mathcal U(t)\leq B\left(3+C\eta^2+\frac{C}{\log (1/\eta)}\right)\mathcal U_{2j-1}(t)\leq 4B\mathcal U_{2j-1}(t),
\end{equation*}
provided that $\eta$ is sufficiently small.  This improves \eqref{bootstrap assumption 1 for odd} to \eqref{U(t)leq 4BU2j-1}.

Thus, all three bootstrap estimates have been strictly improved on $[t_*,t_0]$. By continuity and the definition of $t_*$, we conclude that $t_*=s$. In particular, \eqref{U(t)leq 4BU2j-1}, \eqref{U2j-1 t 1/3 t_0} and \eqref{lammdak t t_0} hold on $[s,t_0]$.

\textbf{Step 3.} It remains to prove \eqref{length of interval}.  Integrating \eqref{equation for |a-|}   from $t$ to $t_0$, we obtain
\begin{equation*}
  \left|\tilde{a}^-_j(t)\right|\geq \left|\tilde{a}_j^-(t_0)\right|\exp \left(\frac{\nu}{2}\int_t^{t_0}\frac{\ud \sigma}{\lambda_j(\sigma)}\right).
\end{equation*}
By \eqref{lammdak t t_0},
\begin{equation}
    \left|\tilde{a}_j^-(t)\right|\geq \left|\tilde{a}_j^-(t_0)\right|\exp\left(\frac{\nu}{2}\int_t^{t_0}\frac{\ud \sigma}{\frac{4}{3}\lambda_j(t_0)}\right)\geq\left|\tilde{a}_j^-(t_0)\right|\exp \left(\frac{\nu}{4}\frac{(t_0-t)}{\lambda_j(t_0)}\right).
\end{equation}
Since $\left|\tilde{a}_j^-(t)\right|\leq \mathbf d_{\mathrm{par}}(t)\leq\eta$, taking $t=s$ yields
\begin{equation*}
    t_0-s\lesssim\lambda_j(t_0)\log\frac{2\eta}{\left|\tilde{a}^-_j(t_0)\right|}.
\end{equation*}
On the other hand, by \eqref{d(t)}, \eqref{estimate for d a}, \eqref{d and dpar} and \eqref{dpar aj-}, 
\begin{equation*}
    \lambda_j(t_0)\leq\lambda_{K-1}(t_0)\leq\mu(t_0)\mathbf{d}(t_0)^2\lesssim\mu(t_0)\left|\tilde{a}_j^-(t_0)\right|^2.
\end{equation*}
Hence,
\begin{equation*}
    t_0-s\lesssim\mu(t_0)\left|\tilde{a}^-_j(t_0)\right|^2\log\frac{2\eta}{\left|\tilde{a}^-_j(t_0)\right|}\lesssim\mu(t_0)\eta^2,
\end{equation*}
where the last inequality follows from 
\[
x^2\log\left(\frac{2\eta}{x}\right)\leq \frac{2}{e}\eta^2,\qquad \mathrm{for}\ 0<x\leq \eta.
\]
This proves \eqref{length of interval} and completes the proof.
\end{proof}
When $j=1$, there are no components with indices smaller than $2j-1$. In this case, the preceding argument gives control on the entire interval $[T,t_0]$, without the assumption \eqref{initial UiU2j-1}.
\begin{lemma}[Spectral ignition for $j=1$]\label{spectral ignition for j=1}
    If $\eta>0$ is sufficiently small, then the following is true. Let $1\leq B\leq 4^{2K}$ and let $[T,t_0]$, with $T<t_0$, be an interval on which the modulation estimates hold and $\mathbf d_\mathrm{par}(t)\leq \eta$ for all $t\in[T,t_0]$. Assume the spectral ignition condition \eqref{spectral ignition} holds at $t_0$ with $j=1$, together with
    \begin{equation*}
        \mathcal U_1(t_0)>0,\qquad \mathcal U(t_0)\leq B\mathcal U_1(t_0).
    \end{equation*}
    Then for all $t\in[T,t_0]$,
    \begin{equation*}
        \mathcal U(t)\leq 4B\mathcal U_1(t),
    \end{equation*}
    \begin{equation*}
        \mathcal U_1(t)\geq\frac{1}{3}\mathcal U_1(t_0),
    \end{equation*}
    and 
    \begin{equation*}
        \frac{3}{4}\lambda_k(t_0)\leq \lambda_k(t)\leq\frac{4}{3}\lambda_k(t_0),\qquad \forall\ 1\leq k\leq K.
    \end{equation*}
    Moreover,
    \begin{equation}\label{t0-Tles mu(t0)}
        t_0-T\lesssim\mu(t_0)\eta^2,
    \end{equation}
     where the constant depends only on $K$, $C_1$, $\alpha$, $C_E$, $C_0$ and $B$.
\end{lemma}
\begin{proof}
    We only sketch the proof, since the argument is very similar to that of Lemma \ref{spectral ignition lemma}. Let $[t_*,t_0]\subset [T,t_0]$ be the maximal interval on which \eqref{bootstrap assumption 1 for odd}, \eqref{bootstrap assumption 2 for odd} and \eqref{bootstrap assumption 3 for odd} hold with $j=1$. The assumptions at $t_0$ and continuity ensure that $t_*<t_0$. All the estimates in Step 1 of the proof of Lemma \ref{spectral ignition lemma} apply with $j=1$. In particular, on $[t_*,t_0]$,
    \begin{equation*}
        \left(\tilde{a}_1^-(t)\right)^2\geq \frac{1}{4}\left(\left(\tilde{a}_1^+(t)\right)^2+\left(\tilde{a}^-_1(t)\right)^2\right),
    \end{equation*}
    and 
    \[
    \mathcal U_1(t)\geq \frac{1}{3}\mathcal U_1(t_0)>0.
    \]
    Moreover, \eqref{lamdak-sim-lamdat0} with $j=1$ yields
\[
\frac{3}{4}\lambda_k(t_0)\leq \lambda_k(t)\leq \frac{4}{3}\lambda_k(t_0),\quad \text{for all}\ 1\leq k\leq K.
\]
In Step 2 of the proof of the preceding lemma, the assumption \eqref{initial UiU2j-1} was used only to control the components with indices smaller than $2j-1$. The estimates \eqref{U2k-1u2j-1}, \eqref{U2kU2j-1} and \eqref{U2K-1u2j-1} therefore hold with $j=1$, namely,
\begin{equation*}
    \mathcal U_{2k-1}(t)\leq B(3+C\eta^2)\mathcal U_1(t),\qquad 2\leq k<K,
\end{equation*}
\begin{equation*}
    \mathcal U_{2k}(t)\leq B\left(3+\frac{C}{\log (1/\eta)}\right)\mathcal U_1(t),\qquad 1\leq k<K,\ k\in\mathcal S,
\end{equation*}
\begin{equation*}
    \mathcal U_{2K-1}(t)\leq B(3+C\eta^2)\mathcal U_1(t).
\end{equation*}
Together with $\mathcal U_{2k}(t)=0$ for $k\notin \mathcal S$, these estimates give control for all components $\mathcal U_\ell(t)$ with $\ell>1$. Hence, for $\eta>0$ sufficiently small,
\begin{equation*}
     \mathcal U(t)\leq B\left(3+C\eta^2+\frac{C}{\log (1/\eta)}\right)\mathcal U_1(t)\leq 4B\mathcal U_1(t).
\end{equation*}
All three bootstrap estimates are thus strictly improved on $[t_*,t_0]$, so that $t_*=T$ by continuity. This proves the asserted estimates on $[T,t_0]$.

Finally, Step 3 of the proof of the preceding lemma applies with $j=1$ and $s=T$, then we obtain
\begin{equation*}
    t_0-T\lesssim\mu(t_0)\left|\tilde{a}^-_1(t_0)\right|^2\log \frac{2\eta}{\left|\tilde{a}^-_1(t_0)\right|}\lesssim\mu(t_0)\eta^2,
\end{equation*}
which is \eqref{t0-Tles mu(t0)}.
\end{proof}
\begin{lemma}[Interaction ignition]\label{interaction ignition lemma}
    If $\eta>0$ is sufficiently small, then the following is true. Let $j\in\mathcal{S}$, $1\leq B\leq 4^{2K}$, and let $[s,t_0]$ be a time interval such that $\mathbf d_{\mathrm{par}}(t)\leq \eta$ for all $t\in[s,t_0]$. Assume the interaction ignition \eqref{interaction ignition} holds at $t_0$, together with
    \begin{equation}\label{initial assumption on U2j}
       \mathcal U_{2j}(t_0)>0,\qquad \mathcal U(t_0)\leq B\mathcal U_{2j}(t_0),
    \end{equation}
    and 
    \begin{equation}\label{UiU2j}
        \mathcal U_i(t)\leq \mathcal U_{2j}(t),\quad \forall\ i<2j,\ t\in[s,t_0].
    \end{equation}
    Then for all $t\in[s,t_0]$,
    \begin{equation}\label{U(t)leq 4BU2j}
        \mathcal{U}(t)\leq 4B\mathcal U_{2j}(t),
    \end{equation}
    \begin{equation}\label{U2jgeq 1/2 U2jt0}
        \mathcal U_{2j}(t)\geq \frac{1}{2}\mathcal{U}_{2j}(t_0),
    \end{equation}
    and
    \begin{equation}\label{lamda t t_0 odd}
        \frac{3}{4}\lambda_k(t_0)\leq \lambda_k(t)\leq \frac{4}{3}\lambda_k(t_0),\quad \forall\ j+1\leq k\leq K.
    \end{equation}
    Moreover,
    \begin{equation}\label{estimate of the length of interval interaction}
        t_0-s\lesssim\mu(t_0)\eta\sqrt{-\log\eta}
    \end{equation}
     where the constant depends only on $K$, $C_1$, $\alpha$, $C_E$, $C_0$ and $B$.
\end{lemma}
\begin{proof}
    By \eqref{initial assumption on U2j}, the positivity of $\xi_j(t_0)$ and continuity, there exists $\tau\in[s,t_0)$ such that the following estimates hold for all $t\in[\tau,t_0]$:
    \begin{equation}\label{bootstrap1}
        \mathcal U(t)\leq8B\mathcal U_{2j}(t),
    \end{equation}
    \begin{equation}\label{bootstrap2}
        \xi_j(t)\geq\frac{1}{2}\xi_j(t_0),
    \end{equation}
    \begin{equation}\label{bootstrap3}
        \frac{1}{2}\lambda_k(t_0)\leq \lambda_k(t)\leq 2\lambda_k(t_0),\quad \forall\ j+1\leq k\leq K.
    \end{equation}
    Set
    \begin{equation*}
        t_*:=\min\left\{\tau\in[s,t_0]\ |\ \eqref{bootstrap1},\ \eqref{bootstrap2},\ \eqref{bootstrap3}\ \mathrm{hold}\ \mathrm{on}\ [\tau,t_0] \right\}.
    \end{equation*}
    By continuity, the bootstrap estimates hold on $[t_*,t_0]$. We shall prove that $t_*=s$ by improving these estimates.

    \textbf{Step 1.} We first derive a lower bound for $\beta_j'(t)$. By \eqref{d and dpar}, \eqref{u simeq dpar} and \eqref{bootstrap1}, 
    \begin{equation}\label{dpar xijlamj+1}
        \mathbf d_{\mathrm{par}}(t)^2\lesssim \mathcal U(t)\lesssim\mathcal U_{2j}(t)\lesssim\frac{\xi_j(t)}{\lambda_{j+1}(t)},
    \end{equation}
    with constants depending only on $K$, $C_1$ and $B$. From \eqref{d and dpar} and \eqref{xi,lam_j,lam_j+1}, for all $k<K$,
    \begin{equation}\label{xi k lam k, lam k+1}
        \left|\frac{\xi_k(t)}{\lambda_{k+1}(t)}-\frac{\lambda_k(t)}{\lambda_{k+1}(t)}\right|\lesssim\frac{\mathbf d(t)^2}{\log (\lambda_{k+1}(t)/\lambda_k(t))}\lesssim\frac{\mathbf d_{\mathrm{par}}(t)^2}{\log(1/\eta)}.
    \end{equation}
    Combining the above estimate with \eqref{dpar xijlamj+1}, and using $\lambda_j(t)/\lambda_{j+1}(t)\leq \mathbf d(t)^2$, we obtain
   \begin{equation}\label{add assump on d}
       \frac{\lambda_j(t)}{\lambda_{j+1}(t)}\simeq\frac{\xi_j(t)}{\lambda_{j+1}(t)}\gtrsim\mathbf d_{\mathrm{par}}(t)^2\gtrsim\mathbf d(t)^2,
   \end{equation}
   provided $\eta>0$ is taken sufficiently small. Thus \eqref{additional assum on d} holds for some fixed $c_1>0$ depending only on $C_1$, $K$, $B$ and $C_E$ on $[t_*,t_0]$. It follows that all the estimates in proposition \ref{refined modulation N=4} apply on $[t_*,t_0]$.

   Taking $i=2j-1$ in \eqref{UiU2j}, we obtain 
   \begin{equation}
       \left(\tilde{a}^+_j(t)\right)^2+\left(\tilde{a}^-_j(t)\right)^2\leq C_1^{-1}\frac{\xi_j(t)}{\lambda_{j+1}(t)}.
   \end{equation}
   If $j>1$ and $j-1\in\mathcal S$, taking $i=2j-2$ in the same inequality gives
   \begin{equation*}
       \frac{\xi_{j-1}(t)}{\lambda_j(t)}\leq C_1^{-2}\frac{\xi_j(t)}{\lambda_{j+1}(t)},
   \end{equation*}
   which together with \eqref{xi k lam k, lam k+1} and \eqref{add assump on d}  yields
   \begin{align*}
       \frac{\lambda_{j-1}(t)}{\lambda_j(t)}&\leq \frac{\xi_{j-1}(t)}{\lambda_j(t)}+\frac{C}{\log (1/\eta)}\mathbf d_{\mathrm{par}}(t)^2\\
       &\leq \left(C_1^{-2}+\frac{C}{\log (1/\eta)}\right)\frac{\xi_j(t)}{\lambda_{j+1}(t)}.
   \end{align*}
   If $j>1$ and $j-1\notin \mathcal S$, the term involving $\lambda_{j-1}(t)/\lambda_{j}(t)$ in \eqref{estimate for beta' N=4} is nonnegative, while for $j=1$ it is absent. Since $j\in\mathcal S$, we deduce from \eqref{estimate for beta' N=4}, \eqref{add assump on d} and the preceding estimates that
   \begin{align}
      \lambda_j(t)\beta_j'(t)\geq &16\frac{\lambda_j(t)}{\lambda_{j+1}(t)}-16\iota_j\iota_{j-1}\frac{\lambda_{j-1}(t)}{\lambda_j(t)}-c_0\mathbf d(t)^2-C_0 \left(\left(\tilde{a}^+_j(t)\right)^2+\left(\tilde{a}^-_j(t)\right)^2\right)\notag\\
      \geq &16\frac{\lambda_j(t)}{\lambda_{j+1}(t)}-16\left(C_1^{-2}+\frac{C}{\log(1/\eta)}\right)\frac{\xi_j(t)}{\lambda_{j+1}(t)}\notag\\
      &-Cc_{0}\frac{\xi_j(t)}{\lambda_{j+1}(t)}-\frac{C_0}{C_1}\frac{\xi_j(t)}{\lambda_{j+1}(t)}\notag\\
      \geq&\left(16-\frac{16}{C_1^2}-\frac{C_0}{C_1}-Cc_0-\frac{C}{\log (1/\eta)}\right)\frac{\xi_j(t)}{\lambda_{j+1}(t)}
   \end{align}
   Taking $C_1\geq 2$ sufficiently large and $c_0>0$ sufficiently small, and then  $\eta>0$ sufficiently small, we obtain, using \eqref{xi lam N=4}, 
   \begin{equation}\label{lower bound for betaj'}
       \beta_j'(t)\geq \frac{8}{\lambda_{j+1}(t)}.
   \end{equation}
   \textbf{Step 2.} Next, we improve \eqref{bootstrap2}. Set 
   \begin{equation*}
       x(t):=\frac{\xi_j(t)}{\lambda_{j+1}(t_0)},
   \end{equation*}
 
   By \eqref{bootstrap1}, \eqref{bootstrap3} and \eqref{add assump on d},
   \begin{equation}\label{properties of x(t)}
       0<x(t)\simeq \mathbf d_{\mathrm{par}}(t)^2\lesssim\eta^2,\qquad \log\frac{\lambda_{j+1}(t)}{\lambda_j(t)}\simeq\log \frac{1}{x(t)}.
   \end{equation}
   Recall from \eqref{estimate for xi' N=4} and \eqref{refined estimate for xi' N=4} that
   \begin{equation*}
    \left|\xi'_{j}(t)\right|\left(\log \left(\frac{\lambda_{j+1}(t)}{\lambda_j(t)}\right)\right)^\frac{1}{2}\leq C_{0}\mathbf d(t),
\end{equation*}
\begin{equation*}
    \left|32\xi_{j}'(t)\log\frac{\lambda_{j+1}(t)}{\lambda_{j}(t)}-\beta_j(t)\right|\leq C_{0}\mathbf d(t).
\end{equation*}
Thus, in view of \eqref{d and dpar} and \eqref{properties of x(t)},
\begin{equation}\label{x'(t)}
    \left|x'(t)\right|=\frac{|\xi_j'(t)|}{\lambda_{j+1}(t_0)}\lesssim\frac{1}{\lambda_{j+1}(t_0)}\frac{\sqrt{x(t)}}{\sqrt{\log(1/x(t))}},
\end{equation}
and 
\begin{align}\label{upper bound for betaj}
    \left|\beta_j(t)\right|\lesssim\left|\xi_j'(t)\right|\log\frac{\lambda_{j+1}(t)}{\lambda_j(t)}+\mathbf d_{\mathrm{par}}(t)\lesssim\sqrt{x(t)\log(1/x(t))}.
\end{align}
For $0<x<e^{-1}$, set
\[
\Phi(x):=\sqrt{-x\log x}.
\]
Since
\[
\Phi'(x)=\frac{\log(1/x)-1}{2\sqrt{x\log (1/x)}},
\]
it follows from \eqref{x'(t)} that
\begin{align}\label{Phi(x(t))'}
    \left|\frac{\ud }{\ud t}\Phi(x(t))\right|\lesssim\frac{\log(1/x(t))-1}{\sqrt{x(t)\log(1/x(t))}}\frac{\sqrt{x(t)}}{\lambda_{j+1}(t_0)\sqrt{\log(1/x(t))}}\lesssim\frac{1}{\lambda_{j+1}(t_0)}.
\end{align}
Set
\[
\phi(t):=\beta_j(t)-4c_2\Phi(x(t)).
\]
By \eqref{bootstrap3} and \eqref{lower bound for betaj'},
\begin{equation}\label{lower bound for beta' 4}
    \beta_j'(t)\geq \frac{4}{\lambda_{j+1}(t_0)}.
\end{equation}
Combining this with \eqref{Phi(x(t))'} and taking $c_2>0$ sufficiently small, we have
\begin{equation}\label{lower bound for phi'}
    \phi'(t)\geq \frac{2}{\lambda_{j+1}(t_0)},
    \end{equation}
    and
    \begin{equation}\label{lower bound for pert phi'}
    \frac{\ud}{\ud t}\left(\beta_j(t)-2c_2\Phi(x(t))\right)\geq \frac{2}{\lambda_{j+1}(t_0)}.
\end{equation}
By the interaction ignition condition \eqref{interaction ignition},
\begin{equation*}
    \beta_j(t_0)-2c_2\Phi(x(t_0))\leq-c_2\Phi(x(t_0))<0.
\end{equation*}
Integrating \eqref{lower bound for pert phi'} from $t$ to $t_0$, we deduce that
\begin{equation*}
    \beta_j(t)-2c_2\Phi(x(t))\leq \beta_j(t_0)-2c_{2}\Phi(x(t_0))<0.
\end{equation*}
Hence, by \eqref{upper bound for betaj},
\begin{equation}\label{phi sim -Phi}
    -C\Phi(x(t))\leq \phi(t)\leq -2c_2\Phi(x(t))<0.
\end{equation}
Integrating \eqref{lower bound for phi'} from $t$ to $t_0$ yields
\begin{align*}
    \frac{2(t_0-t)}{\lambda_{j+1}(t_0)}\leq \phi(t_0)-\phi(t)\leq -\phi(t)\lesssim \Phi(x(t)).
\end{align*}
By \eqref{properties of x(t)} and the monotonicity of $\Phi$ near zero, we have
\begin{equation}\label{length of interval interaction}
    t_0-t\lesssim\lambda_{j+1}(t_0)\eta\sqrt{-\log\eta}.
\end{equation}
For any $t\leq \sigma\leq t_0$, from \eqref{lower bound for phi'} and \eqref{phi sim -Phi}, we have
\begin{equation*}
    \Phi(x(\sigma))\lesssim-\phi(\sigma)\leq -\phi(t)\lesssim \Phi(x(t)).
\end{equation*}
As $x(t)$ and $x(\sigma)$ is sufficiently small, this implies that
\begin{equation*}
    x(\sigma)\lesssim x(t).
\end{equation*}
Indeed, for any fixed $C>1$ and $x$ sufficiently small,
\[
\frac{\Phi(4C^2x)}{\Phi(x)}=2C\sqrt{1-\frac{\log(4C^2)}{\log(1/x)}}\geq \sqrt{2}C.
\]
Since $\Phi$ is increasing on $(0,e^{-1})$, it follows that $\Phi(y)\leq C \Phi(x)$ implies  $y\leq 4C^2x$ for $x,y$ sufficiently small. In view of \eqref{properties of x(t)}, we obtain
\begin{equation}\label{dparsigmaleq dpart}
    \sup_{t\leq \sigma\leq t_0}\mathbf d_{\mathrm{par}}(\sigma)\lesssim \mathbf d_{\mathrm{par}}(t).
\end{equation}
Combining \eqref{length of interval interaction} and \eqref{dparsigmaleq dpart} gives
\begin{align}\label{integral estimate for dpar2 interaction}
    \int_t^{t_0}\mathbf d_{\mathrm{par}}(\sigma)^2\ud \sigma&\leq (t_0-t)\sup_{t\leq \sigma \leq t_0}\mathbf d_{\mathrm{par}}(\sigma)^2\notag\\
    &\lesssim\lambda_{j+1}(t_0)\eta\sqrt{-\log \eta}\mathbf d_{\mathrm{par}}(t)^2.
\end{align}
Similarly, since $\mathbf d_{\mathrm{par}}\leq \eta$,
\begin{equation}\label{integral estimate for dpar inter}
    \int_t^{t_0}\mathbf d_{\mathrm{par}}(\sigma)\ud \sigma\lesssim\lambda_{j+1}(t_0)\eta^2\sqrt{-\log \eta}.
\end{equation}
We claim that for all $t\in[t_*,t_0]$,
\begin{equation}\label{xtgeq 3/4xt0}
    x(t)\geq \frac{3}{4}x(t_0).
\end{equation}
Suppose otherwise. Let $t_1$ be the largest time in $[t_*,t_0)$ such that 
\[
x(t_1)=\frac{3}{4}x(t_0),
\]
and let $t_2$ be the smallest time in $(t_1,t_0]$ such that 
\[
x(t_2)=x(t_0).
\]
By continuity, for all $t\in[t_1,t_2]$,
\begin{equation}\label{x(t0)simeq x(t)}
    \frac{3}{4}x(t_0)\leq x(t)\leq x(t_0).
\end{equation}
On this interval, \eqref{x'(t)} yields
\begin{equation*}
    \left|x'(t)\right|\lesssim\frac{1}{\lambda_{j+1}(t_0)}\frac{\sqrt{x(t_0)}}{\sqrt{\log (1/x(t_0))}}.
\end{equation*}
On the other hand, integrating \eqref{lower bound for beta' 4} from $t$ to $t_0$ and using \eqref{interaction ignition}, we obtain
\begin{align}\label{estimate of beta on t1t2}
    \beta_j(t)&\leq \beta_j(t_0)-\frac{4(t_0-t)}{\lambda_{j+1}(t_0)}\notag\\
    &\leq c_2 \Phi(x(t_0))-\frac{4(t_0-t)}{\lambda_{j+1}(t_0)}.
\end{align}
On the interval $[t_1,t_2]$, \eqref{refined estimate for xi' N=4}, \eqref{properties of x(t)} and \eqref{x(t0)simeq x(t)} imply that
\begin{equation}
     \left|32\xi_{j}'(t)\log\frac{\lambda_{j+1}(t)}{\lambda_{j}(t)}-\beta_j(t)\right|\leq C_{0}\mathbf d(t)\leq M\sqrt{x(t_0)},
\end{equation}
where $M>0$ is some fixed constant independent of $c_2$. Combining this with \eqref{estimate of beta on t1t2} gives
\begin{equation*}
    32\xi_{j}'(t)\log\frac{\lambda_{j+1}(t)}{\lambda_{j}(t)}\leq c_2\Phi(x(t_0))+M\sqrt{x(t_0)}-\frac{4(t_0-t)}{\lambda_{j+1}(t_0)}.
\end{equation*}
Consequently, for $t\in[t_1,t_2]$ such that
\begin{equation}\label{length such that positive holds}
t_0-t\geq \frac{\lambda_{j+1}(t_0)}{4}\left[c_2\Phi(x(t_0))+(M+1)\sqrt{x(t_0)}\right],
\end{equation}
we have
\begin{equation*}
    32\xi_j'(t)\log\frac{\lambda_{j+1}(t)}{\lambda_j(t)}\leq -\sqrt{x(t_0)}<0.
\end{equation*}
Since $\log(\lambda_{j+1}(t)/\lambda_{j}(t))>0$, it then follows that $x'(t)<0$ for  $t\in[t_1,t_2]$ with \eqref{length such that positive holds}. The part of $[t_1,t_2]$ on which $x'(t)$ is positive is therefore of length at most the right side of \eqref{length such that positive holds}. It follows that
\begin{align*}
    \frac{1}{4}x(t_0)&=x(t_2)-x(t_1)
    =\int_{t_1}^{t_{2}}x'(t)\ud t\\
    &\leq C\lambda_{j+1}(t_0)\left[c_2\Phi(x(t_0))+(M+1)\sqrt{x(t_0)}\right]\frac{1}{\lambda_{j+1}(t_0)}\frac{\sqrt{x(t_0)}}{\sqrt{\log (1/x(t_0))}}\\
    &\leq C\left(c_2+\frac{M+1}{\sqrt{\log(1/x(t_0))}}\right)x(t_0).
\end{align*}
Since  $C$ and $M$ are independent of $c_2$, taking $c_2$ and then $\eta$ sufficiently small yields a contradiction. This proves \eqref{xtgeq 3/4xt0}, and hence improves \eqref{bootstrap2}.

\textbf{Step 3.} We now improve the remaining bootstrap estimates. For $j+1\leq k\leq K$, by \eqref{estimate for mu1}, \eqref{d and dpar} and \eqref{integral estimate for dpar inter},
\begin{align}\label{lamkt lamkt0 interaction}
    \frac{\left|\lambda_k(t)-\lambda_k(t_0)\right|}{\lambda_k(t_0)}&\lesssim\frac{1}{\lambda_k(t_0)}\int_t^{t_0}\mathbf d_{\mathrm{par}}(\sigma)\ud \sigma\notag\\
    &\lesssim\frac{\lambda_{j+1}(t_0)}{\lambda_k(t_0)}\eta^2\sqrt{-\log \eta}\notag\\
    &\lesssim\eta^2\sqrt{-\log \eta}.
\end{align}
For $\eta>0$ sufficiently small, this improves \eqref{bootstrap3} to \eqref{lamda t t_0 odd} on $[t_*,t_0]$. It follows from \eqref{xtgeq 3/4xt0} that
\begin{align*}
    \mathcal U_{2j}(t)=C_1^{-2j}\frac{\xi_j(t)}{\lambda_{j+1}(t)}\geq \frac{3}{4}C_1^{-2j}x(t)\geq\frac{9}{16}C_1^{-2j}x(t_0)>\frac{1}{2}\mathcal U_{2j}(t_0),
\end{align*}
which proves \eqref{U2jgeq 1/2 U2jt0} on $[t_*,t_0]$. By \eqref{initial assumption on U2j}, we thus have
\begin{equation*}
    \mathcal U(t_0)\leq 2B\mathcal U_{2j}(t).
\end{equation*}
In particular, by \eqref{u simeq dpar} and \eqref{bootstrap1},
\begin{equation*}
    \mathbf d_{\mathrm{par}}(t_0)^2+\mathbf d_{\mathrm{par}}(t)^2\lesssim B\mathcal U_{2j}(t).
\end{equation*}
Using \eqref{integral estimate for dpar2 interaction} and \eqref{lamkt lamkt0 interaction}, and arguing as in the proofs of  \eqref{U2k-1u2j-1}, \eqref{U2kU2j-1} and \eqref{U2K-1u2j-1}, we obtain
\begin{equation*}
    \mathcal U_{2k-1}(t)\leq B\left(2+C\eta\sqrt{-\log \eta}\right)\mathcal U_{2j}(t),\qquad j+1\leq k<K,
\end{equation*}
\begin{equation*}
    \mathcal U_{2k}(t)\leq B\left(2+C\eta^2\sqrt{-\log \eta}+\frac{C}{\log(1/\eta)}\right)\mathcal U_{2j}(t),\qquad j+1\leq k<K,\quad k\in\mathcal S,
\end{equation*}
and 
\begin{equation*}
    \mathcal U_{2K-1}(t)\leq B\left(2+C\eta\sqrt{-\log \eta}\right)\mathcal U_{2j}(t).
\end{equation*}
Combining these estimates with \eqref{UiU2j}, and recalling that $\mathcal U_{2k}(t)=0$ for $k\notin \mathcal S$, we deduce that
\begin{align*}
    \mathcal U(t)&\leq B\left(2+C\eta \sqrt{-\log \eta}+C\eta^2\sqrt{-\log \eta}+\frac{C}{\log (1/\eta)}\right)\mathcal U_{2j}(t)\leq 3B\mathcal U_{2j}(t).
\end{align*}
provided that $\eta $ is sufficiently small. This improves \eqref{bootstrap1} to \eqref{U(t)leq 4BU2j}.

Hence, all three bootstrap estimates have now been strictly improved on $[t_*,t_0]$. By continuity and the definition of $t_*$, we conclude that $t_*=s$. In particular, \eqref{U(t)leq 4BU2j}, \eqref{U2jgeq 1/2 U2jt0} and \eqref{lamda t t_0 odd} hold on $[s,t_0]$. Finally, taking $t=s$ in \eqref{length of interval interaction} and using $\lambda_{j+1}(t_0)\leq \mu(t_0) $, we obtain
\begin{equation*}
    t_0-s\lesssim\mu(t_0)\eta\sqrt{-\log \eta},
\end{equation*}
which proves \eqref{estimate of the length of interval interaction} and completes the proof.
\end{proof} 
We next consider the case where two components meet while extending an interval to the left. At each contact we select a small index. The next lemma shows that the new component satisfies the required ignition condition.
\begin{lemma}[Contact lemma]\label{contact lemma}
    For $\eta>0$ sufficiently small, the following holds. Let $s>T$, $1\leq i<\ell\leq 2K-2$, and $1\leq B\leq 4^{2K}$. Assume that $\mathbf d_{\mathrm{par}}(s)\leq \eta$,
    \begin{equation}\label{initial assumption of contact 1}
         0<\mathcal{U}_i(s)=\mathcal U_\ell(s),\qquad
        \mathcal U(s)\leq B\mathcal U_i(s),
    \end{equation}
    and,
    \begin{equation}\label{initial assumption of contact 2}
        \mathcal U'_i(s)\leq \mathcal U'_\ell(s).
    \end{equation}
Then the corresponding ignition condition holds at $s$. More precisely, the spectral ignition condition \eqref{spectral ignition} holds if $i=2j-1$, while the interaction ignition condition \eqref{interaction ignition} holds if $i=2j$.
\end{lemma}
\begin{proof}
    For simplicity, set
    \[
    y:=\mathcal{ U}_i(s)=\mathcal U_\ell(s)>0.
    \]
    By \eqref{d and dpar}, \eqref{u simeq dpar} and \eqref{initial assumption of contact 1},
    \begin{equation}
        \mathbf d_{\mathrm{par}}(s)^2\simeq y,\qquad  \mathbf d(s)^2\lesssim y\lesssim\eta^2,
    \end{equation}
   with constants  uniform for $1\leq B\leq 4^{2K}$.  It follows  by the definition of $\mathbf d(s)$ (see \eqref{d(t)}),
    \begin{equation}\label{lamp lamq}
        \frac{\lambda_p(s)}{\lambda_q(s)}\leq \mathbf d(s)^2\lesssim y,\qquad 1\leq p<q\leq K.
    \end{equation}
    \textbf{Step 1.} We first derive estimates for the derivatives of the components $\mathcal U_j(s)$. By \eqref{equation for tilde a} and the definition of $\mathcal{U}_{2k-1}(s)$, for $1\leq k<K$, we have
\begin{equation}\label{expand U2k-1'}
    \mathcal U_{2k-1}'(s)=\frac{2\nu C_1^{-(2k-1)}}{\lambda_k(s)}\left(\left(\tilde{a}_k^+(s)\right)^2-\left(\tilde{a}_k^-(s)\right)^2\right)+O\left(\frac{\mathbf d_{\mathrm{par}}(s)^3}{\lambda_{k}(s)}\right)
\end{equation}
where we have used  $|\tilde{a}^\pm_k(s)|\leq \mathbf d_{\mathrm{par}}(s)$ and \eqref{d and dpar}. It follows that
\begin{equation}\label{estimate for U2k-1'}
    \left|\mathcal U'_{2k-1}(s)\right|\lesssim\frac{y}{\lambda_k(s)},\qquad 1\leq k<K.
\end{equation}
Suppose now that $\mathcal U_{2k}(s)=y$. By definition,
\[
k\in\mathcal S\quad \text{and}\quad \frac{\xi_k(s)}{\lambda_{k+1}(s)}=C_1^{2k}y.
\]
In view of \eqref{xi,lam_j,lam_j+1},
\begin{equation*}
    \left|\frac{\lambda_k(s)}{\lambda_{k+1}(s)}-C_1^{2k}y\right|\lesssim\frac{y}{\log(1/\eta)}.
\end{equation*}
Thus, for $\eta>0$ sufficiently small,
\begin{equation*}
    \frac{\lambda_k(s)}{\lambda_{k+1}(s)}\simeq \frac{\xi_k(s)}{\lambda_{k+1}(s)}\simeq y,\qquad \log\frac{\lambda_{k+1}(s)}{\lambda_k(s)}\simeq \log \frac{1}{y}.
\end{equation*}
Since $\mathcal U(s)\leq B\mathcal U_{2k}(s)$, the choice of $c_1$ made in the proof of the interaction ignition lemma ensures that \eqref{additional assum on d} holds strictly at $s$ and hence, by continuity, in a neighborhood of $s$.
 It follows that all the estimates in proposition \ref{refined modulation N=4} apply uniformly on such neighborhood of $s$. Thus, by \eqref{estimate for xi' N=4},
\begin{equation*}
    \left|\xi_k'(s)\right|\lesssim\frac{\sqrt{y}}{\sqrt{\log(1/y)}},
\end{equation*}
and from \eqref{estimate for mu1},
\begin{equation*}
    \left|\lambda_{k+1}'(s)\right|\lesssim\mathbf d(s)\lesssim\sqrt{y}.
\end{equation*}
Differentiating $\mathcal U_{2k}(s)$, we obtain
\begin{align}\label{estimate for U2k'}
    \left|\mathcal U_{2k}'(s)\right|&\leq C_1^{-2k}\left(\frac{|\xi_k'(s)|}{\lambda_{k+1}(s)}+\frac{|\xi_k(s)||\lambda_{k+1}'(s)|}{\lambda_{k+1}(s)^2}\right)\notag\\
    &\lesssim\frac{1}{\lambda_{k+1}(s)}\frac{\sqrt{y}}{\sqrt{\log(1/y)}}+\frac{y^\frac{3}{2}}{\lambda_{k+1}(s)}\notag\\
    &\lesssim\frac{1}{\lambda_{k+1}(s)}\frac{\sqrt{y}}{\sqrt{\log(1/y)}}.
\end{align}
\textbf{Step 2.} Suppose that $i=2j-1$. If $\ell=2k-1$, then $j<k$, and it follows from \eqref{lamp lamq} and \eqref{estimate for U2k-1'} that
\begin{equation*}
    \mathcal U'_\ell(s)\leq \left|\mathcal U_\ell'(s)\right|\lesssim\frac{y}{\lambda_k(s)}\lesssim\frac{y^2}{\lambda_{j}(s)}.
\end{equation*}
If $\ell=2k$, then $k\geq j$. By \eqref{lamp lamq} and \eqref{estimate for U2k'},
\begin{equation*}
    \mathcal U_\ell'(s)\leq\left|\mathcal U_\ell'(s)\right|\lesssim\frac{1}{\lambda_{k+1}(s)}\frac{\sqrt{y}}{\sqrt{\log (1/y)}}\lesssim\frac{1}{\lambda_j(s)}\frac{y^\frac{3}{2}}{\sqrt{\log(1/y)}}.
\end{equation*}
In either case, \eqref{initial assumption of contact 2} yields
\begin{equation}
    \mathcal U_{2j-1}'(s)\leq\mathcal U_\ell'(s)\leq C\frac{y^\frac{3}{2}}{\lambda_j(s)}.
\end{equation}
Combining this with \eqref{expand U2k-1'}, we obtain
\begin{equation}
    \left(\tilde{a}_j^+(s)\right)^2-\left(\tilde{a}_j^-(s)\right)^2\leq Cy^\frac{3}{2}.
\end{equation}
On the other hand, by the definition of $y$,
\begin{equation*}
    \left(\tilde{a}^+_{j}(s)\right)^2+\left(\tilde{a}^-_j(s)\right)^2=C_1^{2j-1}y.
\end{equation*}
Hence, 
\begin{equation*}
    \left(\tilde{a}_j^+(s)\right)^2-\left(\tilde{a}_j^-(s)\right)^2\leq C\sqrt{y} \left(\left(\tilde{a}^+_{j}(s)\right)^2+\left(\tilde{a}^-_j(s)\right)^2\right),
\end{equation*}
and thus, taking $\eta>0$ sufficiently small,
\begin{align*}
    \left(\tilde{a}^-_j(s)\right)^2&\geq\left(\frac{1}{2}-C\sqrt{y}\right)\left(\left(\tilde{a}^+_{j}(s)\right)^2+\left(\tilde{a}^-_j(s)\right)^2\right)\\
    &\geq\frac{1}{3}\left(\left(\tilde{a}^+_{j}(s)\right)^2+\left(\tilde{a}^-_j(s)\right)^2\right).
\end{align*}
This proves the spectral ignition condition \eqref{spectral ignition} at $s$.

\textbf{Step 3.} Suppose that $i=2j$. In this case, $j\in\mathcal S$ and $\xi_j(s)>0$. If $\ell=2k-1$, then $k\geq j+1$, and \eqref{estimate for U2k-1'} gives
\begin{equation*}
    \mathcal U_\ell'(s)\lesssim\frac{y}{\lambda_k(s)}\leq C\frac{y}{\lambda_{j+1}(s)}.
\end{equation*}
If $\ell=2k$, then $k>j$. Using \eqref{lamp lamq} and \eqref{estimate for U2k'}, we obtain
\begin{equation*}
    \mathcal U'_\ell(s)\lesssim\frac{1}{\lambda_{k+1}(s)}\frac{\sqrt{y}}{\sqrt{\log (1/y)}}\lesssim\frac{y}{\lambda_{j+1}(s)}.
\end{equation*}
Thus, in both cases, \eqref{initial assumption of contact 2} implies that
\begin{equation}\label{U2j'leq Uell'}
    \mathcal U_{2j}'(s)\leq \mathcal U_\ell'(s)\leq C\frac{y}{\lambda_{j+1}(s)}.
\end{equation}
Differentiating $\mathcal U_{2j}$ and using  $\xi_{j}(s)/\lambda_{j+1}(s)=C_1^{2j}y$, we have
\begin{align*}
    \xi_{j}'(s)&=C_1^{2j}\lambda_{j+1}(s)\mathcal U_{2j}'(s)+\frac{\xi_{j}(s)}{\lambda_{j+1}(s)}\lambda_{j+1}'(s)\\
    &=C_1^{2j}\lambda_{j+1}(s)\mathcal U_{2j}'(s)+C_1^{2j}y\lambda_{j+1}'(s),
\end{align*}
Combining this with  \eqref{U2j'leq Uell'} and $|\lambda_{j+1}'(s)|\lesssim\sqrt{y}$, we deduce that
\begin{equation*}
    \xi_j'(s)\leq C\left(\lambda_{j+1}(s)\frac{y}{\lambda_{j+1}(s)}+y^\frac{3}{2}\right)\leq C' y.
\end{equation*}
It follows from \eqref{refined estimate for xi' N=4} that
\begin{align*}
    \beta_j(s)&\leq 32\xi_j'(s)\log \frac{\lambda_{j+1}(s)}{\lambda_j(s)}+C\mathbf d(s)\\
    &\leq C\left(y\log (1/y)+\sqrt{y}\right)\\
    &\leq C\left(\sqrt{y\log (1/y)}+\frac{1}{\sqrt{\log (1/y)}}\right)\sqrt{y\log(1/y)}.
\end{align*}
Since $\xi_j(s)/\lambda_{j+1}(s)=C_1^{2j}y\lesssim \eta^2$, for $\eta>0$ sufficiently small, we have
\[
0<\xi_j(s)<\lambda_{j+1}(s),
\]
 and 
 \[
 \frac{\xi_j(s)}{\lambda_{j+1}(s)}\log\frac{\lambda_{j+1}(s)}{\xi_{j}(s)}\geq \frac{1}{2}y\log \frac{1}{y}.
 \]
 Therefore, with $c_2>0$ fixed as above, taking $\eta>0$ sufficiently small, we obtain
 \begin{equation*}
     \beta_j(s)\leq c_2\sqrt{\frac{\xi_j(s)}{\lambda_{j+1}(s)}\log \frac{\lambda_{j+1}(s)}{\xi_j(s)}}.
 \end{equation*}
 This proves the interaction ignition condition \eqref{interaction ignition} at $s$ and completes the proof.
\end{proof}
Recall the following notation from Real Analysis. If $X\subset \RR$, $U: X\rightarrow\RR$ and $t_0\in X$, we say that $t_0$ is a \emph{lcoal minimal point from the left} if there exists $t_1<t_0$ such that $U(t_0)\leq U(t)$ for all $t\in(t_1,t_0)\cap X$.

The preceding lemmas yield the following proposition.

\begin{proposition}\label{main proposition}
    If $T>0$ is sufficiently large, then there exists a constant $C_*>0$ such that, for any lcoal minimal point $t_*>T$ from the left of $\mathcal U$,
    \begin{equation}\label{t*-Tleq Cmu(t*)}
        t_*-T\leq C_*\mu(t_*).
    \end{equation}
\end{proposition}
\begin{proof}
    We first fix $\eta>0$ sufficiently small so that  the preceding lemmas apply uniformly for $1\leq B\leq 4^{2K} $. We then take $T>0$ sufficiently large so that  the  modulation estimates established in the previous sections hold and $\mathbf d_\mathrm{par}(t)\leq \eta$ for all $t\geq T$. Let $t_*>T$ be a local minimal point from the left of $\mathcal U$.

    \textbf{Step 1.} We first show that there exists an index $1\leq\ell\leq 2K-1$, such that
    \begin{equation}\label{U ell= U}
        \mathcal U_\ell(t_*)=\mathcal U(t_*),\qquad \mathcal U_\ell'(t_*)\leq 0.
    \end{equation}
     Since $t_*>T$ is  a local minimal point from the left of $\mathcal U$, there exists $0<\delta<t_*-T$, such that
   \begin{equation}\label{definition of t_* a local min}
       \mathcal U(t)\geq \mathcal U(t_*),\qquad \text{for all}\ t\in[t_*-\delta,t_*].
   \end{equation}
   Suppose, by contradiction, that $\mathcal U_\ell'(t_*)>0$ for every index $\ell$ such that $ \mathcal U_\ell(t_*)=\mathcal U(t_*)$.
   For each such $\ell$, there exists some $h_\ell>0$ such that, for all $0<h<h_\ell$, 
   \[
   \mathcal U_\ell(t_*-h)<\mathcal U(t_*).
   \]
   For the remaining indices, by the definition of $\mathcal U(t_*)$,
   \[
   \mathcal U_\ell(t_*)<\mathcal U(t_*).
   \]
   By continuity, for some $h_\ell>0$, we still have
   \[
   \mathcal U_\ell(t_*-h)<\mathcal U(t_*),\qquad \text{for all }\ h\in(0,h_\ell).
   \]
   Setting $\displaystyle h_*:=\min\left\{\delta, h_1,\cdots,h_{2K-1}\right\}>0$, we obtain, for all $h\in(0,h_*)$,
   \[
   \mathcal U(t_*-h)=\max_{1\leq \ell\leq 2K-1}\mathcal U_\ell(t_*-h)<\mathcal U(t_*).
   \]
This contradicts \eqref{definition of t_* a local min} and proves \eqref{U ell= U}.

   \textbf{Step 2.} We now select an index at $t_*$ for which the corresponding ignition condition holds.   By Step 1, the set
   \[
   \left\{\ell:1\leq \ell\leq 2K-1,\ \mathcal U_\ell(t_*)=\mathcal U(t_*),\ \mathcal U_\ell'(t_*)\leq 0\right\}
   \]
   is non-empty. Set
   \begin{equation}
       \ell_0:=\min\left\{\ell:1\leq \ell\leq 2K-1,\ \mathcal U_\ell(t_*)=\mathcal U(t_*),\ \mathcal U_\ell'(t_*)\leq 0\right\}.
   \end{equation}
   By \eqref{U2K-1=U} and the definition of $\mathcal U_{2K-1}$, we have $1\leq \ell_0\leq 2K-2$. For simplicity, set
   \[
   z:=\mathcal U(t_*)=\mathcal U_{\ell_0}(t_*)>0.
   \]
   By \eqref{d and dpar} and \eqref{u simeq dpar},
   \begin{equation}
       \mathbf d_\mathrm{par}(t_*)^2\simeq z,\qquad \mathbf d(t_*)^2\lesssim z\lesssim\eta^2.
   \end{equation}
   Suppose first that $\ell_0=2j-1$. Recall from \eqref{expand U2k-1'},
   \begin{equation*}
       \left|\mathcal U_{2j-1}'(t_*)-\frac{2\nu C_1^{-(2j-1)}}{\lambda_j(t_*)}\left(\left(\tilde{a}_j^+(t_*)\right)^2-\left(\tilde{a}_j^-(t_*)\right)^2\right)\right|\leq C\frac{z^{\frac{3}{2}}}{\lambda_j(t_*)}.
   \end{equation*}
   Since $\mathcal U_{2j-1}'(t_*)\leq 0$, we have
   \begin{equation*}
       C_1^{-(2j-1)}\left(\left(\tilde{a}_j^+(t_*)\right)^2-\left(\tilde{a}_j^-(t_*)\right)^2\right)\leq Cz^\frac{3}{2}.
   \end{equation*}
   On the other hand,  by the definition of $\mathcal U_{2j-1}$,
   \[
   z= C_1^{-(2j-1)}\left(\left(\tilde{a}_j^+(t_*)\right)^2+\left(\tilde{a}_j^-(t_*)\right)^2\right).
   \]
   It follows that
   \begin{align*}
        \left(\tilde{a}^-_j(t_*)\right)^2&\geq\left(\frac{1}{2}-C\sqrt{z}\right)\left(\left(\tilde{a}^+_{j}(t_*)\right)^2+\left(\tilde{a}^-_j(t_*)\right)^2\right)\\
    &\geq\frac{1}{3}\left(\left(\tilde{a}^+_{j}(t_*)\right)^2+\left(\tilde{a}^-_j(t_*)\right)^2\right),
   \end{align*}
   provided that $\eta$ is sufficiently small. Thus the spectral ignition condition \eqref{spectral ignition} holds at $t_*$.

   Suppose now that $\ell_0=2j$. By the definition of $\mathcal U_{2j}$, we have $j\in\mathcal S$ and
   \begin{equation*}
       \frac{\xi_j(t_*)}{\lambda_{j+1}(t_*)}=C_1^{2j}z>0.
   \end{equation*}
   Arguing as in the proof of the contact lemma \ref{contact lemma}, we obtain
   \begin{equation*}
       \frac{\lambda_j(t_*)}{\lambda_{j+1}(t_*)}\simeq z,\qquad \log\frac{\lambda_{j+1}(t_*)}{\lambda_j(t_*)}\simeq \log \frac{1}{z}.
   \end{equation*}
   In particular, since $\mathcal U(t_*)=\mathcal U_{2j}(t_*)$, the refined modulation estimates of Proposition \ref{refined modulation N=4} apply in a neighborhood of $t_*$ with the choice of $c_1$ made in the proof of the interaction ignition lemma. Differentiating $\mathcal U_{2j}$, we have
   \begin{equation*}
       \xi_j'(t_*)=C_1^{2j}\lambda_{j+1}(t_*)\mathcal U_{2j}'(t_*)+C_1^{2j}z\lambda_{j+1}'(t_*),
   \end{equation*}
   Using \eqref{estimate for mu1}, $\mathbf d(t_*)\lesssim\sqrt{z}$ and the fact that $\mathcal U_{2j}'(t_*)\leq 0$, we deduce that
   \begin{equation*}
       \xi_j'(t_*)\leq C_1^{2j}z\left|\lambda_{j+1}'(t_*)\right|\lesssim z\mathbf d(t_*)\lesssim z^\frac{3}{2}.
   \end{equation*}
  It follows from \eqref{refined estimate for xi' N=4} that
  \begin{align*}
      \beta_j(t_*)&\leq 32\xi_j'(t_*)\log\frac{\lambda_{j+1}(t_*)}{\lambda_j(t_*)}+C\mathbf d(t_*)\\
      &\leq C\left(z^\frac{3}{2}\log (1/z)+\sqrt{z}\right).
  \end{align*}
  Since $\xi_j(t_*)/\lambda_{j+1}(t_*)=C_1^{2j}z\lesssim \eta^2$, for $\eta>0$ sufficiently small, we have
\[
0<\xi_j(t_*)<\lambda_{j+1}(t_*),
\]
 and 
 \[
 \frac{\xi_j(t_*)}{\lambda_{j+1}(t_*)}\log\frac{\lambda_{j+1}(t_*)}{\xi_{j}(t_*)}\geq \frac{1}{2}z\log \frac{1}{z}.
 \]
 It follows that, with the fixed $c_2>0$ and for $\eta>0$ sufficiently small,
 \begin{equation*}
     \beta_j(t_*)\leq c_2\sqrt{\frac{\xi_j(t_*)}{\lambda_{j+1}(t_*)}\log\frac{\lambda_{j+1}(t_*)}{\xi_j(t_*)}}.
 \end{equation*}
 Hence the interaction ignition condition \eqref{interaction ignition} holds at $t_*$.

 \textbf{Step 3.} We claim that there exists  $0<\delta<t_*-T$ such that 
\begin{equation}\label{Ui<Uell0}
    \mathcal U_i(t)<\mathcal U_{\ell_0}(t),\quad \text{for all}\ 1\leq i<\ell_0\ \text{and}\ t\in(t_*-\delta,t_*).
\end{equation}
If $\ell_0=1$, there is nothing to prove. Assume that $\ell_0>1$.
For any $i<\ell_0$ such that
$
\mathcal U_i(t_*)<\mathcal U_{\ell_0}(t_*),
$
 by continuity, there exists  $0<\delta_i<t_*-T$, such that
\[
\mathcal U_i(t)<\mathcal U_{\ell_0}(t),\quad \text{for}\ t\in(t_*-\delta_i,t_*).
\]
If $\mathcal U_i(t_*)=\mathcal U_{\ell_0}(t_*)$,  the definition of $\ell_0$ implies that
\begin{equation*}
    \mathcal U_{\ell_0}'(t_*)\leq 0\quad \text{and}\quad \mathcal U_i'(t_*)>0.
\end{equation*}
Hence, in this case, there exists  $0<\delta_i<t_*-T$, such that
\[
\mathcal U_i(t)<\mathcal U_{\ell_0}(t),\quad \text{for}\ t\in(t_*-\delta_i,t_*).
\]
Taking $\displaystyle \delta=\min_{1\leq i<\ell_0}\delta_i$ proves \eqref{Ui<Uell0}.

\textbf{Step 4.} We  construct by induction a strictly decreasing sequence of times and a strictly decreasing sequence of indices.  Set 
\[
s_0:=t_*.
\]
Suppose that $s_r>T$ and $1\leq \ell_r\leq \ell_0-r$ have been defined, that the ignition condition corresponding to $\ell_r$ holds at $s_r$, and that
\begin{equation}\label{Usrleq 4rUellr}
    \mathcal U_{\ell_r}(s_r)>0,\qquad \mathcal U(s_r)\leq 4^r\mathcal U_{\ell_r}(s_r),
\end{equation}
Suppose moreover that there exists $0<\delta_r<s_r-T$ such that
\begin{equation}\label{Ui<Uellr}
    \mathcal U_i(t)<\mathcal U_{\ell_r}(t),\qquad \text{for all}\ i<\ell_r\ \text{and}\ t\in(s_r-\delta_r,s_r).
\end{equation}
By Step 2 and Step 3, these properties hold for $r=0$.

If $\ell_r=1$, the spectral ignition lemma for $j=1$ \ref{spectral ignition for j=1}, applied with $t_0=s_r$ and $B=4^r$, gives for all $t\in [T,s_r]$,
\begin{equation}\label{mu(sr)sim mu(t) ell=1}
    \frac{3}{4}\mu(s_r)\leq \mu(t)\leq \frac{4}{3}\mu(s_r).
\end{equation}
Moreover, 
\begin{equation}\label{sr-Tleq Cmu(sr)eta2}
    s_r-T\leq C\mu(s_r)\eta^2,
\end{equation}
for some fixed constant $C>0$. In this case, we set $s_{r+1}=T$ and stop the construction.

Suppose now that $\ell_r>1$ and set
\begin{equation}\label{definition of sr+1}
    s_{r+1}:=\inf \left\{a\in[T,s_r):\mathcal U_i(t)<\mathcal U_{\ell_r}(t)\quad \text{for all}\ 1\leq i<\ell_r\ \text{and}\ t\in(a,s_r)\right\}.
\end{equation}
By \eqref{Ui<Uellr}, the set in \eqref{definition of sr+1} is non-empty and $T\leq s_{r+1}<s_r$. By the definition of $s_{r+1}$ and continuity, we have
\begin{equation}\label{Uileq Uellr}
    \mathcal U_i(t)\leq \mathcal U_{\ell_r}(t),\quad \text{for all }\ 1\leq i<\ell_r\ \text{and}\ t\in[s_{r+1},s_r],
\end{equation}
with strict inequality for $t\in(s_{r+1},s_r)$. In view of  \eqref{Usrleq 4rUellr}, \eqref{Uileq Uellr} and the ignition condition  at $s_r$, we may apply  the spectral ignition lemma \ref{spectral ignition lemma} or the interaction ignition lemma \ref{interaction ignition lemma} with the index $\ell_r$ and  $B=4^r$. In either case, for all $t\in [s_{r+1},s_r]$, we have
\begin{equation}\label{U(t)leq 4r+1Uellr}
    \mathcal U(t)\leq 4^{r+1}\mathcal U_{\ell_r}(t),
\end{equation}
\begin{equation}\label{Uellr geq 1/3Uellr sr}
    \mathcal U_{\ell_r}(t)\geq \frac{1}{3}\mathcal U_{\ell_r}(s_r)>0,
\end{equation}
\begin{equation}\label{mu(sr)sim mu(t)}
    \frac{3}{4}\mu(s_r)\leq \mu(t)\leq \frac{4}{3}\mu(s_r),
\end{equation}
and 
\begin{equation}\label{sr-sr+1leq Cmu(sr)eta}
    s_r-s_{r+1}\leq C\mu(s_r)\eta\sqrt{-\log\eta},
\end{equation}
for some fixed constant $C>0$.

If $s_{r+1}=T$, we stop the construction. Suppose that $s_{r+1}>T$. Then at least one of the inequalities in \eqref{Uileq Uellr} is an equality at $s_{r+1}$. Indeed, if all were strict inequalities, by continuity there would exist  $\delta'>0$ with $s_{r+1}-\delta'>T$, such that
\begin{equation*}
    \mathcal U_i(s)<\mathcal U_{\ell_r}(s),\qquad \text{for all}\ 1\leq i<\ell_r\ \text{and}\ s\in[s_{r+1}-\delta',s_{r+1}],
\end{equation*}
which contradicts the definition of $s_{r+1}$ (see \eqref{definition of sr+1}).

Set
\begin{equation}\label{definition of ellr+1}
    \ell_{r+1}:=\min\left\{i:1\leq i<\ell_r,\quad \mathcal U_i(s_{r+1})=\mathcal U_{\ell_r}(s_{r+1})\right\}.
\end{equation}
Obviously,
\begin{equation*}
    \ell_{r+1}<\ell_r.
\end{equation*}
By \eqref{U(t)leq 4r+1Uellr}, 
\begin{equation*}
    \mathcal U(s_{r+1})\leq 4^{r+1}\mathcal U_{\ell_r}(s_{r+1})=4^{r+1}\mathcal U_{\ell_{r+1}}(s_{r+1}),
\end{equation*}
and by \eqref{Uellr geq 1/3Uellr sr},
\begin{equation*}
    \mathcal U_{\ell_{r+1}}(s_{r+1})=\mathcal U_{\ell_r}(s_{r+1})>0.
\end{equation*}
Combining this with \eqref{Uileq Uellr} and then taking the right derivative at $s_{r+1}$ yields
\begin{equation}
    \mathcal U_{\ell_{r+1}}'(s_{r+1})\leq \mathcal U_{\ell_r}'(s_{r+1}).
\end{equation}
Using the contact lemma with $B=4^{r+1}$, we obtain the ignition condition corresonding to $\ell_{r+1}$ at $s_{r+1}$. By the definition of $\ell_{r+1}$ (see \eqref{definition of ellr+1}), we obtain for all $1\leq i<\ell_{r+1}$,
\begin{equation*}
    \mathcal U_i(s_{r+1})<\mathcal U_{\ell_{r+1}}(s_{r+1}).
\end{equation*}
By continuity, there exists  $0<\delta_{r+1}<s_{r+1}-T$, such that
\begin{equation*}
    \mathcal U_i(s)<\mathcal U_{\ell_{r+1}}(s),\quad \text{for all}\ 1\leq i<\ell_{r+1}\ \text{and}\ s\in(s_{r+1}-\delta_{r+1},s_{r+1}].
\end{equation*}
Thus \eqref{Usrleq 4rUellr} and \eqref{Ui<Uellr} hold with $r$ replaced by $r+1$, and we can continue the construction.

At each step, either $s_{r+1}=T$ or $\ell_{r+1}<\ell_r$. Since the construction stops whenever $\ell_r=1$, it yields at most $\ell_0\leq 2K-2$ intervals. We have thus constructed sequences
\begin{equation}\label{sequences}
    T=s_m<s_{m-1}<\cdots<s_0=t_*,\qquad \ell_{m-1}<\cdots<\ell_1<\ell_0,\qquad 1\leq m\leq 2K-2.
\end{equation}
\textbf{Step 5.} It remains to prove \eqref{t*-Tleq Cmu(t*)}. By \eqref{mu(sr)sim mu(t) ell=1} and \eqref{mu(sr)sim mu(t)}, on each of the intervals constructed above, including the last one,  
\begin{equation*}
    \frac{3}{4}\mu(s_r)\leq \mu(t)\leq \frac{4}{3}\mu(s_r),\qquad \text{for all}\ t\in[s_{r+1},s_r]\ \text{and}\ 0\leq r<m.
\end{equation*}
In particular, for $0\leq r<m$,
\begin{equation}\label{mu(sr)leq 4/3r}
    \mu(s_r)\leq \left(\frac{4}{3}\right)^r\mu(t_*).
\end{equation}
By \eqref{sr-Tleq Cmu(sr)eta2} and \eqref{sr-sr+1leq Cmu(sr)eta}, we have, for $0\leq r<m$,
\begin{equation}\label{sr-sr+1 for all r}
    s_r-s_{r+1}\leq C\mu(s_r)\eta\sqrt{-\log \eta},
\end{equation}
where we have used $\eta^2\leq \eta\sqrt{-\log\eta}$ for $\eta>0$ sufficiently small. Hence, by \eqref{sequences}, \eqref{mu(sr)leq 4/3r} and \eqref{sr-sr+1 for all r}, we obtain
\begin{align*}
    t_*-T&=\sum_{r=0}^{m-1}\left(s_r-s_{r+1}\right)\\
    &\leq C\eta\sqrt{-\log \eta}\sum_{r=0}^{m-1}\mu(s_r)\\
    &\leq C\eta\sqrt{-\log \eta}\sum_{r=0}^{m-1}\left(\frac{4}{3}\right)^r\mu(t_*)\\
    &\leq C_* \mu(t_*)
\end{align*}
where $C_*>0$ is independent of $t_*$. This proves \eqref{t*-Tleq Cmu(t*)}.
\end{proof}
\begin{proof}[Proof of Theorem \ref{Main theorem} in dimension four]
    Recall from \eqref{U to 0}, we have
    \begin{equation*}
          \mathcal U(t)>0\quad \text{and}\quad \mathcal U(t)\rightarrow 0\quad \text{as}\quad t\rightarrow+\infty.
    \end{equation*}
   Take $T>0$ sufficiently large so that Proposition \eqref{main proposition} applies. For $n\geq 1$, set
    \begin{equation}
        t_n:=\inf\left\{t\geq T:\mathcal U(t)\leq 2^{-n}\mathcal U(T)\right\}.
    \end{equation}
    By continuity, we have $T<t_n<+\infty$ and  
    \begin{equation*}
        \mathcal U(t_n)=2^{-n}\mathcal U(T),\qquad \mathcal U(t)>\mathcal U(t_n),\quad \text{for all}\ T\leq t<t_n.
    \end{equation*}
    Thus each $t_n$ is a local minimal point from the left of $\mathcal U$. Moreover, note that $t_n\rightarrow+\infty$, since otherwise, by continuity, $\mathcal U$ would vanish at some finite point of $[T,+\infty)$. Applying Proposition \ref{main proposition} at $t_n$, we obtain
    \begin{equation*}
        t_n-T\leq C_*\mu(t_n).
    \end{equation*}
    Recall from  \eqref{estimate for d a} that $\mu(t)=o(t)$ as $t\rightarrow+\infty$. On the other hand, dividing the above inequality by $t_n$ and letting $n\rightarrow+\infty$, we obtain a contradiction. This completes the proof in dimension four.
\end{proof}
\appendix
\section{Construction and properties of the localized virial operators}\label{addtional properties of q and A}
The construction of the function $q$ in Lemma \ref{q(x)} follows closely that in \cite[Lemma 4.13]{JL2025} (see also \cite[Lemma 5.14]{JL2023a}). We give the details of the construction  to verify the additional property $\mathrm{(P7)}$, which we then use  to establish the additional estimate \eqref{extra estimate}.

\begin{proof}[Proof of Lemma \ref{q(x)}]
    set
    \begin{equation*}
        \psi_i(r):=\frac{1}{2}r^2\log r+\tilde{\psi}_i(r),\qquad \psi_o(r):=\frac{1}{2}r^2\log r+\tilde{\psi}_o(r),
    \end{equation*}
    where the smooth functions $\tilde{\psi}_i(r)$ and $\tilde{\psi}_o(r)$ are chosen so that
    \begin{equation}\label{psi i= psi o =0}
        \psi_i^{(k)}(1)=\psi_o^{(k)}(1)=0,\qquad 0\leq k\leq 4,
    \end{equation}
    and for $0\leq k\leq 4$,
    \begin{equation}\label{psi rles r^2-k}
    \begin{aligned}
        &\left|\tilde{\psi}^{(k)}_i(r)\right|\lesssim r^{2-k},\qquad 0<r\leq 1,\\
        &\left|\tilde{\psi}^{(k)}_o(r)\right|\lesssim r^{2-k},\qquad r\geq 1.
        \end{aligned}
    \end{equation}
    For instance, we can take
    \begin{align*}
        &\tilde{\psi}_i(r)=\frac{25}{24}r^2-2r^3+\frac{3}{2}r^4-\frac{2}{3}r^5+\frac{1}{8}r^6,\\
        &\tilde{\psi}_o(r)=-\frac{57}{8}+\frac{67}{3r}-\frac{27}{r^2}+\frac{15}{r^3}-\frac{77}{24 r^4}.
    \end{align*}
    Indeed, $r^{-2}\tilde{\psi}_i(r)$ and $\tilde{\psi}_o(1/r)$ are the Taylor polynomials of order four at $r=1$ of $\displaystyle -\frac{1}{2}\log r$ and $\displaystyle\frac{1}{2r^2}\log r$, respectively. This gives \eqref{psi i= psi o =0}, while \eqref{psi rles r^2-k} follows  by direct differentiation.

    Let $0<c_1<1$ be small, to be chosen later, and set $R_0:=\exp(1/c_1)$. Define
    \begin{equation}
        \begin{aligned}
            &q_i(r):=\frac{1}{2}r^2+c_1\psi_i(r),\qquad \frac{1}{R_0}\leq r\leq 1,\\
            &q_o(r):=\frac{1}{2}r^2-c_1\psi_o(r),\qquad 1\leq r\leq R_0.
        \end{aligned}
    \end{equation}
    It follows from \eqref{psi i= psi o =0} that $q_i(r)$ and $q_o(r)$ agree with $\displaystyle\frac{1}{2}r^2$ to order four at $r=1$. By \eqref{psi rles r^2-k},
    \begin{equation}\label{one and two dervivative of q}
        \begin{aligned}
            &q_i'(r)=r(1+c_1\log r)+O(c_1 r),\quad q_i''(r)=1+c_1\log r+O(c_1),\\
            &q_o'(r)=r(1-c_1\log r)+O(c_1 r),\quad q_o''(r)=1-c_1\log r+O(c_1).
        \end{aligned}
    \end{equation}
    By the definition of $R_0$, we have $0\leq 1+c_1\log r\leq 1$ on $[R_0^{-1},1]$ and $0\leq 1-c_1\log r\leq 1$ on $[1,R_0]$. Then,  for $\ell=i,o$, we have,
    \begin{equation}\label{one and two derivative of qell}
        \left|q_\ell'(r)\right|\lesssim r,\qquad \left|q_\ell''(r)\right|\lesssim 1,
    \end{equation}
    and 
    \begin{equation}\label{lower bound of Delta qell}
        \Delta q_\ell(r)=q''_\ell(r)+\frac{N-1}{r}q_\ell'(r)\geq -Cc_1,
    \end{equation}
    on the respective intervals. By direct computations,
            \begin{equation*}
            \Delta^2\left(\frac{1}{2}r^2\log r\right)=N(N-2)r^{-2},\qquad \Delta^2(r^2)=0.
    \end{equation*}
    Hence, by \eqref{psi rles r^2-k},
    \begin{equation}\label{esitimate of Delta^2}
         \left| \Delta ^2 q_\ell(r)\right|\lesssim c_1 r^{-2},\qquad \text{for}\ \ell=i,o.
    \end{equation}
    Also,
    \begin{equation*}
        \left(\frac{q_i'(r)}{r}\right)'=\frac{c_1}{r}+c_1\left(\frac{\tilde{\psi}_i'(r)}{r}\right)',\qquad 
        \left(\frac{q_o'(r)}{r}\right)'=-\frac{c_1}{r}-c_1\left(\frac{\tilde{\psi}'_o(r)}{r}\right)'.
    \end{equation*}
    Using \eqref{psi rles r^2-k} again, we obtain
    \begin{equation}\label{(qell'(r)/r)'}
    \left|\left(\frac{q_\ell'(r)}{r}\right)'\right|\lesssim c_1 r^{-1},\qquad \text{for}\ \ell=i,o.
    \end{equation}
    We now truncate at $R_0^{-1}$ and $R_0$ respectively. By \eqref{psi rles r^2-k}, \eqref{one and two dervivative of q} and the definition of $R_0$, we have
    \begin{equation}\label{estimates at R_0^-1 and R_0}
        \left|q_i^{(k)}\left(R_0^{-1}\right)\right|\lesssim c_1 R_0^{k-2},\qquad \left|q_o^{(k)}\left(R_0\right)\right|\lesssim c_1 R_0^{2-k},\qquad \text{for}\ 1\leq k\leq 4.
    \end{equation}
    Set $\displaystyle e_j(r):=\frac{1}{j!}r^j\chi(r)$ for $j=1,\cdots,4$ and define,
   \begin{equation}\label{definition of Q_i}
       Q_i(r):=\left\{\begin{aligned}
           &q_i(R_0^{-1})+\sum_{j=1}^{4}q_i^{(j)}(R_0^{-1})\left(-\frac{1}{3R_0}\right)^je_j(3-3R_0 r),\quad \text{if}\ r\leq R_0^{-1},\\
           &q_i(r),\quad \text{if}\ R_0^{-1}<r\leq 1,
       \end{aligned}\right.
   \end{equation}
   \begin{equation}\label{definition of Q_o}
       Q_o(r):=\left\{\begin{aligned}
           &q_{o}(r),\quad  \text{if}\ 1\leq r\leq R_0,\\
           &q_o(R_0)+\sum_{j=1}^4 q_o^{(j)}(R_0)R_0^je_j(r/R_0-1),\quad \text{if}\ r>R_0.
       \end{aligned}\right.
   \end{equation}
   By Taylor's formula and the choice of $\chi(r)$, the derivatives  of orders $0,\cdots,4$ match at $R_0^{-1}$ and $R_0$ respectively. Thus, both $Q_i(r)$ and $Q_o(r)$ are of class $C^4$. Moreover,  $Q_i(r)$ is constant for $r\leq (3R_0)^{-1}$ and $ Q_o(r)$ is constant for $r\geq 3 R_0$. Differentiating \eqref{definition of Q_i} and \eqref{definition of Q_o} and using \eqref{estimates at R_0^-1 and R_0}, we obtain, for $1\leq k\leq 4$,
   \begin{equation}\label{estimate for Q_i(k)}
       \left|Q_i^{(k)}(r)\right|\lesssim\sum_{j=1}^4\left|q_i^{(j)}(R_0^{-1})\right|R_0^{k-j}\lesssim c_1 r^{2-k},\qquad (3R_0)^{-1}\leq r\leq R_0^{-1},
   \end{equation}
   \begin{equation}\label{estimate for Q_o(k)}
       \left|Q_o^{(k)}(r)\right|\lesssim\sum_{j=1}^4\left|q_o^{(j)}(R_0)\right|R_0^{j-k}\lesssim c_1 r^{2-k},\qquad R_0\leq r\leq 3R_0.
   \end{equation}
   In particular, on the respective intervals, for $\ell=i,o$,
   \begin{equation}\label{estimate for different dervatives of Qell}
       \left|\Delta Q_\ell(r)\right|\lesssim c_1,\quad \left|\Delta^2 Q_\ell(r)\right|\lesssim c_1 r^{-2},\quad \left|\left(\frac{Q_\ell'(r)}{r}\right)'\right|\lesssim c_1 r^{-1}.
   \end{equation}
   Then for any $R>1$, we set
   \begin{equation}
       q(r):=\left\{\begin{aligned}
           &R^{-2} Q_i(Rr),\quad 0\leq r\leq R^{-1},\\
           &\frac{1}{2}r^2,\quad R^{-1}<r<R,\\
           &R^2 Q_o(r/R),\quad  r\geq R.
       \end{aligned}\right.
   \end{equation}
   By \eqref{psi i= psi o =0} and the construction of $Q_i(r)$ and $Q_o(r)$, $q(r)\in C^4((0,+\infty))$. Properties $\mathrm{(P1)}$ and $\mathrm{(P2)}$ follow from the definition, with $\tilde{R}=3RR_0$. Combining \eqref{one and two derivative of qell}, \eqref{lower bound of Delta qell}, \eqref{(qell'(r)/r)'}, \eqref{estimate for Q_i(k)}, \eqref{estimate for Q_o(k)} and \eqref{estimate for different dervatives of Qell}, and using the invariance of these estimates under the rescaling $Q(r)\mapsto R^2 Q(r/R)$, we have
   \begin{equation*}
       \left|q'(r)\right|\lesssim r,\qquad \left|q''(r)\right|\lesssim1,\qquad \Delta q(r)\geq -Cc_1,
   \end{equation*}
   and
   \begin{equation}\label{estimate for Delta^2 q and q'/r'}
       \left|\Delta^2q(r)\right|\lesssim c_1 r^{-2},\qquad \left|\left(\frac{q'(r)}{r}\right)'\right|\lesssim c_1 r^{-1}
   \end{equation}
   with constants independent of $c_1$ and $R$. This proves $\mathrm{(P3)-(P6)}$ for $c_1>0$ sufficiently small.

   It remains to prove $\mathrm{(P7)}$. Note that $\left(q'(r)/r\right)'$ vanishes outside $[\tilde{R}^{-1},R^{-1}]\cup [R,\tilde{ R]}$. Thus, using
   \eqref{estimate for Delta^2 q and q'/r'} and the fact that $\tilde{R}=3RR_0$ with $R_0=\exp(1/c_1)$, we obtain
 \begin{align*}
     \int_0^\infty r\left|\left(\frac{q'(r)}{r}\right)'\right|^2\ud r&\lesssim c_1^2\left(\int_{\tilde{R}^{-1}}^{R^{-1}}\frac{\ud r}{r}+\int_R^{\tilde{R}}\frac{\ud r}{r}\right)\\
     &\lesssim c_1^2\log(3R_0)\lesssim c_1.
 \end{align*}
 Taking $c_1>0$ sufficiently small completes the proof.
\end{proof}
\begin{proof}[Proof of {\rm{(vi)}} in Lemma \ref{localized virial estimates}]. Let $N=4$ and set $\rho:=\mu/\lambda$. By scaling,
\begin{equation}\label{scaling rho}
    \lambda\left\lVert\underline{A}(\lambda)(\Lambda W)_{\underline{\mu}}\right\rVert_{L^2}=\left\lVert\underline{A}(1)(\Lambda W)_{\underline{\rho}}\right\rVert_{L^2}.
\end{equation}
    Recall that $W(r)=8/(8+r^2)$. It follows that
    \begin{equation*}
        (\Lambda W)_{\underline{\rho}}(r)=\frac{8(8\rho^2-r^2)}{(r^2+8\rho^2)^2}=-\frac{8}{r^2}+e_\rho(r),
    \end{equation*}
    where
    \begin{equation*}
        e_\rho:=\frac{64\rho^2(3r^2+8\rho^2)}{r^2(r^2+8\rho^2)^2}.
    \end{equation*}
    Moreover, by direct computations, we have
    \begin{equation}\label{estimate for e_rho}
        \left|e_\rho(r)\right|\lesssim\rho^2 r^{-4},\qquad \left|e_\rho'(r)\right|\lesssim\rho^2 r^{-5}.
    \end{equation}
    By the definition of $\underline{A}(1)$,
    \begin{align*}
        \underline{A}(1)(r^{-2})&=q'(r)\left(-\frac{2}{r^3}\right)+\frac{1}{2}\left(q''(r)+\frac{3}{r}q'(r)\right)r^{-2}\\
        &=\frac{1}{2r}\left(\frac{q'(r)}{r}\right)'.
    \end{align*}
    Hence, by property  $\mathrm{(P7)}$ of Lemma \ref{q(x)},
    \begin{equation}\label{estimate of A(1) r-2}
        \left\lVert\underline{A}(1)\left(r^{-2}\right)\right\rVert_{L^2}^2=\frac{1}{4}\int_0^\infty r\left|\left(\frac{q'(r)}{r}\right)'\right|^2\ud r\leq \frac{c}{4}.
    \end{equation}
    To estimate the contribution of  $e_\rho(r)$, we  note that the operator $\underline{A}(1)$ is supported in $[\tilde{R}^{-1},\tilde{R}]$. Thus, by property $\mathrm{(P3)}$ of Lemma \ref{q(x)}  and  \eqref{estimate for e_rho}, we obtain
    \begin{align*}
        \left|\underline{A}(1)e_\rho(r)\right|&\lesssim\left(\left|q'(r)\right|\left|e_\rho'(r)\right|+\left|\Delta q(r)\right|\left|e_\rho(r)\right|\right)\mathbf1_{\left\{\tilde{R}^{-1}\leq r\leq \tilde{R}\right\}}\\
        &\lesssim\rho^2 r^{-4}\mathbf1_{\left\{\tilde{R}^{-1}\leq r\leq \tilde{R}\right\}}.
    \end{align*}
    It follows that
   \begin{equation}\label{estimate for intergral of erho}
       \left\lVert\underline{A}(1)e_\rho(r)\right\rVert_{L^2}\lesssim\rho^2\left(\int_{\tilde{R}^{-1}}^{\tilde{R}}r^{-5}\ud r\right)^\frac{1}{2}\lesssim\tilde{R}^2\rho^2.
   \end{equation}
   Combining \eqref{scaling rho}, \eqref{estimate of A(1) r-2} and \eqref{estimate for intergral of erho}, we deduce that
  \begin{equation*}
      \lambda\left\lVert\underline{A}(\lambda)(\Lambda W)_{\underline{\mu}}\right\rVert_{L^2}\leq 4\sqrt{c}+C\tilde{R}^2\left(\frac{\mu}{\lambda}\right)^2
  \end{equation*}
  For any give $c_0>0$, taking $c>0$ sufficiently small yields the desired estimate.
\end{proof}
\section{Proof of Lemma \ref{estimates on integrals in the spave variable}}\label{integrals}
\begin{proof}
    We have
    \begin{equation}\label{pointwise estimate on W and varphi}
        W(x)\lesssim\min \left\{1,\frac{1}{|x|^{N-2}}\right\},\qquad \left|\varphi(x)\right|\lesssim\min \left\{1,\frac{1}{|x|^{N+1}}\right\}.
    \end{equation}
    In view of these bounds, we use the following inequality. If $a,b>0$, $a+b>N$ and $a\neq N$, then
    \begin{equation}\label{basic integral estimate}
        \int_{\RR^N}\min\left\{1,\left(\frac{\lambda}{|x|}\right)^a\right\}\min\left\{1,\left(\frac{\mu}{|x|}\right)^b\right\}\ud x\lesssim \left\{\begin{aligned}
            &\lambda^a\mu^{N-a}\ \text{if}\ a<N,\\
            &\lambda^N\qquad\ \text{if}\ a>N.
        \end{aligned}\right.
    \end{equation}
    Indeed,  integrating separately on $\{|x|\leq \lambda\}$, $\{\lambda<|x|\leq \mu\}$ and $\{|x|>\mu\}$, we obtain, 
    \begin{align*}
        &\int_0^\lambda r^{N-1}\ud r+\lambda^a\int_\lambda^\mu r^{N-a-1}\ud r+\lambda^a\mu^b\int_\mu^\infty r^{N-a-b-1}\ud r\\
        =&\frac{\lambda^N}{N}+\frac{\lambda^a(\mu^{N-a}-\lambda^{N-a})}{N-a}+\frac{\lambda^a\mu^{N-a}}{a+b-N}\\
        \lesssim&\left\{\begin{aligned}
             &\lambda^a\mu^{N-a}\ \text{if}\ a<N,\\
            &\lambda^N\qquad\ \text{if}\ a>N.
        \end{aligned}\right.
    \end{align*}
    This proves \eqref{basic integral estimate}.

    By \eqref{pointwise estimate on W and varphi} and using \eqref{basic integral estimate} with $a=N+1,\ b=N-2$ and $a=N-2,\ b=N+1$ respectively,
    \begin{equation*}
        \frac{1}{\lambda}\int\left|\varphi_{\underline{\lambda}}\right|W_\mu\ud x\lesssim\lambda^{-\frac{N}{2}-1}\mu^{-\frac{N-2}{2}}\lambda^N=\left(\frac{\lambda}{\mu}\right)^\frac{N-2}{2},
    \end{equation*}
    \begin{equation*}
        \frac{1}{\mu}\int\left|\varphi_{\underline{\mu}}\right|W_\lambda \ud x\lesssim \mu^{-\frac{N}{2}-1}\lambda^{-\frac{N-2}{2}}\lambda^{N-2}\mu^2=\left(\frac{\lambda}{\mu}\right)^{\frac{N-2}{2}}.
    \end{equation*}
    This proves \eqref{interaction estimate 1}.

    We next prove \eqref{interaction estimate 2}. Since $N\in\{4,5\}$, we have
    \begin{equation*}
        \frac{2N(N-2)}{N+2}<N<\frac{8N}{N+2}.
    \end{equation*}
    By \eqref{pointwise estimate on W and varphi} and \eqref{basic integral estimate} with $a=\frac{8N}{N+2},\ b=\frac{2N(N-2)}{N+2}$, we obtain
    \begin{equation*}
        \left\lVert W_\lambda^\frac{4}{N-2}W_\mu\right\rVert^\frac{2N}{N+2}_{L^\frac{2N}{N+2}}\lesssim \lambda^{-\frac{4N}{N+2}}\mu^{-\frac{N(N-2)}{N+2}}\lambda^N=\left(\frac{\lambda}{\mu}\right)^\frac{N(N-2)}{N+2}.
    \end{equation*}
    Similarly, applying \eqref{basic integral estimate} with $a=\frac{2N(N-2)}{N+2},\ b=\frac{8N}{N+2}$, we have
    \begin{equation*}
        \left\lVert W_\lambda W_\mu^\frac{4}{N-2}\right\rVert_{L^\frac{2N}{N+2}}^\frac{2N}{N+2}\lesssim\lambda^{-\frac{N(N-2)}{N+2}}\mu^{-\frac{4N}{N+2}}\lambda^\frac{2N(N-2)}{N+2}\mu^{N-\frac{2N(N-2)}{N+2}}\lesssim \left(\frac{\lambda}{\mu}\right)^{\frac{N(N-2)}{N+2}}.
    \end{equation*}
    This proves \eqref{interaction estimate 2}. Finally, by H\"{o}lder's inequality and \eqref{interaction estimate 2},
    \begin{align*}
         &\int \left(W_\mu^{\frac{4}{N-2}}W_\lambda^2+W_\mu W_\lambda^{\frac{N+2}{N-2}}\right)\ud x\\
         \leq& \left(\left\lVert W_\mu^{\frac{4}{N-2}}W_\lambda\right\rVert_{L^\frac{2N}{N+2}}+\left\lVert W_\mu W_\lambda^\frac{4}{N-2}\right\rVert_{L^\frac{2N}{N+2}}\right)\left\lVert W_\lambda\right\rVert_{L^\frac{2N}{N-2}}\lesssim\left(\frac{\lambda}{\mu}\right)^\frac{N-2}{2}.
    \end{align*}
    This gives \eqref{interaction estimate 3}.
\end{proof}
\section{Proof of Lemma \ref{properties of Ua}}\label{proof of lemma properties of Ua}
\begin{proof}
 By \eqref{rescaled stable manifold}, \eqref{defintion of beta mu a} and using the fact that $J^2=-\mathrm{Id}$ and $J^*=-J$, we have
\begin{equation*}
    \mathrm{D}E\left(\vec U^a_\mu\right)=\frac{\nu a}{\mu}J\partial_a\vec U^a_\mu=-2a\beta_\mu^a,
\end{equation*}
and 
\begin{equation*}
     \langle\beta_{\mu}^a,\partial_a \vec U^a_{\mu}\rangle=-\frac{\nu}{2\mu}\left\langle J\partial_a\vec U^a_\mu,\partial_a\vec U^a_\mu\right\rangle=0.
\end{equation*}
It follows that
\[
\partial_a E\left(\vec U^a_\mu\right)=\left\langle\mathrm{D}E\left(\vec U^a_\mu\right),\partial_a\vec U^a_\mu\right\rangle=-2a\left\langle\beta_\mu^a,\partial_a\vec U^a_\mu\right\rangle=0.
\]
Thus,
\[
E\left(\vec U^a_\mu\right)=E\left(\vec U^0_\mu\right)=E\left(\vec W\right),
\]
which proves \eqref{Ua 1}. By the scaling invariance of $E$,
\begin{equation*}
    2a\left\langle\beta_\mu^a,\Lambda_\EE \vec U^a_\mu\right\rangle=-\left\langle\mathrm{D} E\left(\vec U^a_\mu\right),\Lambda_\EE\vec U^a_\mu\right\rangle=\mu\partial_\mu E\left(\vec U^a_\mu\right)=0.
\end{equation*}
This proves \eqref{Ua 2} for $a\neq 0$ and hence also  for $a=0$ by continuity.

Differentiating the second identity in \eqref{Ua 1} with respect to $a$, we obtain
\begin{equation*}
    \mathrm{D}^2E\left(\vec U^a_\mu\right)\partial_a\vec U^a_\mu=-2\beta_\mu^a-2a\partial_a\beta_\mu^a.
\end{equation*}
Hence, by \eqref{defintion of beta mu a} and the symmetry of $\mathrm{D}^2 E\left(\vec U^a_\mu\right)$,
\begin{align*}
    \left(J\circ{{\rm{D}}^2}E\left(\vec U^a_\mu\right)\right)^*\beta^a_\mu&=-\mathrm{D}^2E\left(\vec U^a_\mu\right)J\beta_\mu^a\\
    &=-\frac{\nu}{2\mu}\mathrm{D}^2E\left(\vec U^a_\mu\right)\partial_a\vec U^a_\mu\\
    &=\frac{\nu}{\mu}\beta_\mu^a+\frac{\nu a}{\mu}\partial_a\beta^a_\mu,
\end{align*}
which proves \eqref{Ua 3}.

By Proposition \ref{construction of stable manifold}, after shrinking $a_*>0$ if necessary, the function $a\mapsto\vec U^a-\vec W$ is analytic with values in $Y^{101}\times Y^{100}$ in a neighborhood of $[-a_*,a_*]$. In particular,
\begin{equation}\label{weighted estimate for partialb^m U^b}
    \sup_{|b|\leq a_*}\sum_{m=1}^2\left\lVert\partial_b^m\vec U^b\right\rVert_{Y^{101}\times Y^{100}}\lesssim 1.
\end{equation}
By \eqref{stable manifold} and  the fundamental theorem of calculus, for all $|a|<a_*$,
\begin{align}\label{weighted estimate of U^a-W}
    &\left\lVert\vec U^a-\vec W\right\rVert_{Y^{101}\times Y^{100}}+\left\lVert\partial_a\vec U^a-\mathcal Y^-\right\rVert_{Y^{101}\times Y^{100}}\notag\\
    \leq& \left|a\right|\sup_{|b|\leq a_*}\sum_{m=1}^2\left\lVert\partial_b^m\vec U^b\right\rVert_{Y^{101}\times Y^{100}}\lesssim|a|.
\end{align}
For $\ell\in\{100,101\}$, direct computation gives
\begin{equation*}
\sum_{j=0}^3\left|\nabla^j\left[\left(1+|x|^\ell\right)^{-1}\right]\right|\lesssim \left(1+|x|\right)^{-100}.
\end{equation*}
Thus,  by the product rule and the Sobolev embedding $H^\ell\hookrightarrow W^{3,\infty}$, we have, for any $f\in Y^\ell$ and $0\leq k\leq 3$,
\begin{equation*}
    \sup_{x\in\RR^N}\left(1+|x|\right)^{100}\left|\nabla^k f(x)\right|\lesssim\left\lVert\left(1+|x|^\ell\right)f\right\rVert_{W^{3,\infty}}\lesssim \left\lVert\left(1+|x|^\ell\right)f\right\rVert_{H^\ell}=\left\lVert f\right\rVert_{Y^\ell}.
\end{equation*}
Applying this estimate to \eqref{weighted estimate for partialb^m U^b} and \eqref{weighted estimate of U^a-W}, we obtain \eqref{Ua 4} and \eqref{Ua 5}.
\end{proof}
        
\end{document}